%% file: bostrom_aliasing_oversampling.tex
\documentclass[a4paper,10pt]{article}
\usepackage[margin=1.2in]{geometry}
\usepackage{bm}
\usepackage{enumitem}
\usepackage{algorithm}
\usepackage{algpseudocode}
\usepackage{placeins}
\algrenewcommand\algorithmicrequire{\textbf{Input:}}
\algrenewcommand\algorithmicensure{\textbf{Output:}}
\algnewcommand\Precompute{\item[\textbf{Precomputation:}]}
\usepackage{tikz}
\usepackage{booktabs}
\usepackage{array}
\usepackage{rotating}
\usepackage{pdflscape}
\usepackage{amsmath,amssymb,amsthm}
\usepackage{graphicx}
\usepackage[font=small,textfont=it]{caption}
\usepackage[hidelinks]{hyperref}
\usepackage{cite}
\usepackage{pgfplots}
\usepgfplotslibrary{groupplots}
\pgfplotsset{compat=1.18}

\usepackage{xcolor}
\definecolor{aliasR}{HTML}{DD5400}\definecolor{aliasB}{HTML}{1171BE}   %

\definecolor{pendC}{gray}{0.6}   %
\definecolor{chgB}{HTML}{C2185B}   %
\definecolor{chgC}{HTML}{2E7D32}   %
\definecolor{chgD}{HTML}{1565C0}   %
\definecolor{chgE}{HTML}{6A1B9A}   %
\definecolor{chgF}{HTML}{E65100}   %
\definecolor{chgG}{HTML}{8D5524}   %
\definecolor{chgH}{HTML}{00838F}   %

\hypersetup{
    colorlinks=true,
    linkcolor=blue,
    filecolor=blue,
    urlcolor=blue,
    citecolor=blue,
    pdfpagemode=UseNone,
    pdftitle={Oversampling and aliasing errors in fast Ewald summation for periodic and free-space potentials},
    pdfauthor={Erik Bostr\"om},
    }

\newcommand{\papertitle}{Oversampling and aliasing errors in fast Ewald summation for periodic and free-space potentials}
\newcommand{\authorname}{Erik Bostr\"om}
\newcommand{\authororg}{Department of Business and Mathematics, M\"alardalen University}
\newcommand{\authorstreet}{Box 883}
\newcommand{\authorpostcode}{721 23}
\newcommand{\authorcity}{V\"aster\aa s}
\newcommand{\authorcountry}{Sweden}
\newcommand{\authoremail}{erik.bostrom@mdu.se}
\title{\texorpdfstring{\papertitle}{Oversampling and aliasing errors in fast Ewald summation for periodic and free-space potentials}}
\author{\authorname\thanks{\authororg, \authorstreet, \authorpostcode{} \authorcity, \authorcountry{} (\em \authoremail)}}
\date{}

\newcommand{\R}{\mathbb{R}}
\newcommand{\Z}{\mathbb{Z}}
\newcommand{\bx}{\bm{x}}
\newcommand{\bk}{\bm{k}}
\newcommand{\br}{\bm{r}}

\newcommand{\bomega}{\bm{\omega}}
\renewcommand{\i}{\mathrm{i}}

\newif\ifshowdeclarations \showdeclarationsfalse
\DeclareMathOperator{\erfc}{erfc}

\numberwithin{equation}{section}
\numberwithin{figure}{section}
\numberwithin{table}{section}
\newtheorem{theorem}{Theorem}[section]

\theoremstyle{definition}
\newtheorem{remark}[theorem]{Remark}

\input{results_summary}
\input{oversampling_rows}

\input{time_rows}
\input{summary_rows}
\input{plateau_rows}
\input{validation_counts}
\begin{document}
\maketitle

\begin{abstract}
Oversampling in fast Ewald summation trades larger fast Fourier transforms (FFTs) for smaller window support sizes. We analyze and test when this tradeoff pays off and how to choose the window shape, support size, and grid. We consider the Laplace and Yukawa potentials, the Stokeslet, rotlet, stresslet, and Brinkmanlet with Gaussian and prolate spheroidal wave function (PSWF) mollifiers of the Ewald split, and Gaussian, B-spline, and PSWF window functions, including the recent construction of Jiang et al., optimized for the potential. For uniformly distributed particles, the mean-square aliasing error is an exact weighted sum of mode errors, which separates the window function and grid from the kernel and mollifier. Oversampling reduces the aliasing near the Fourier cutoff but not the error floor of the lowest modes, so kernels with less weight on these modes gain more. We identify this aliasing as the error pollution of spectral Ewald methods. For periodic potentials at sufficiently high particle densities, oversampling with the window shape adapted to each grid makes the Fourier part several times faster for PSWF window functions and nearly an order of magnitude faster for B-spline window functions with PSWF mollifiers. Window functions without an error floor are the fastest, three to six times faster than the conventional PSWF choice at tight tolerances. In free space, where zero-padded FFTs take a larger share, similar gains require higher densities. Furthermore, a faster real-space part moves the balance to higher densities, where oversampling gains more.
\end{abstract}

\medskip

\textbf{Keywords:} Ewald summation, oversampling, aliasing error, error pollution, window functions, prolate spheroidal wave functions, Stokes flow

\section{Introduction}
\label{sec:intro}

We consider fast Ewald summation for periodic and free-space potentials generated by point sources. Such potentials are needed, for instance, in boundary integral methods for Stokes flow, where layer potentials of the Stokeslet and the stresslet are evaluated \cite{afklintebergFastIntegralEquation2016,pozrikidisBoundaryIntegralSingularity1992}, in Brinkman flow \cite{bostromAcceleratingBrinkmanFlow2026} and screened electrostatics \cite{boschitschFastAdaptiveMultipole1999}, and in Stokesian dynamics \cite{fioreFastStokesianDynamics2019}. In fast Ewald methods, the cost of the Fourier-space computation is shared between spreading and interpolation with a window function and fast Fourier transforms (FFTs). This paper studies when oversampling---a finer FFT grid for the same Fourier modes---reduces this cost, how this depends on the kernel and the particle density, and how to choose the support size and shape parameter of a given window function together with the grid.

For $n$ sources $\rho_j$ at positions $\bm y_j$, $j=1,\ldots,n$, in the periodic cell $\Omega=[0,L)^3$ and a kernel $G$, the potential at the targets $\bm x_i\in\Omega$, $i=1,\ldots,N$, is given by
\begin{align}\label{eq:basicsum}
 \phi_i=\sum_{j=1}^n\sideset{}{'}\sum_{\br\in\Z^3}G(\bm x_i-\bm y_j+L\br)\,\rho_j,\qquad i=1,\ldots,N,
\end{align}
where the prime excludes the terms with $\bm x_i=\bm y_j-L\br$. In free space, only the term $\br=\bm0$ in \eqref{eq:basicsum} is considered, and the sources and targets lie in $[0,L)^3$ (Remark~\ref{rem:free}). The potential at the sources is the case $N=n$, $\bm x_i=\bm y_i$. For the Laplace kernel $G(\bx)=1/|\bx|$, the source strengths satisfy $\sum_{j=1}^n\rho_j=0$, and the lattice sum, which converges only conditionally, is defined without its zero Fourier mode. For matrix-valued kernels such as the Stokeslet, $\rho_j$ and $\phi_i$ are vectors.

Ewald summation splits the kernel $G$ into mollified and residual parts, $G=M+R$ with $M:=G*\gamma$. The \emph{mollifier} $\gamma$---sometimes also called a screening function \cite{ewaldBerechnungOptischerUnd1921}---is a localized, radially symmetric function with unit integral. The \emph{real-space part} with the residual kernel $R$ is summed directly over near neighbors in $\mathcal O(n+N)$ work. The \emph{Fourier part} with the smooth kernel $M$ is summed in the Fourier domain, where $\widehat M$ decays rapidly. Poisson summation gives, apart from a self term, the Fourier representation \cite{bostromFastEwaldSummation2026}
\begin{align}\label{eq:farfield}
 \phi^{\mathrm{far}}(\bx):=\frac1V\sum_{\bk\ne\bm0}\widehat M_{\bk}e^{-2\pi\i\bk\cdot\bx/L}\sum_{j=1}^n\rho_je^{2\pi\i\bk\cdot\bm y_j/L},
\end{align}
where $V:=L^3$, $\widehat M_{\bk}:=\widehat M(2\pi\bk/L)$, $\hat f(\bomega):=\int_{\R^3}f(\bx)e^{-\i\bomega\cdot\bx}d\bx$, and $\widehat M_{\bm0}:=0$ \cite{liangAcceleratingMolecularDynamics2026,nestlerParameterTuningNFFT2016}. For mollifiers based on prolate spheroidal wave functions (PSWFs) \cite{liangAcceleratingMolecularDynamics2026,bostromFastEwaldSummation2026}, $R$ has compact support and all errors arise in the Fourier part \cite{jiangDualspaceMultilevelKernelsplitting2025,bostromFastEwaldSummation2026,afklintebergFastSummationStokes2026,bostromAcceleratingBrinkmanFlow2026}.

We consider an oversampled version of the fast Ewald algorithm \cite{liangAcceleratingMolecularDynamics2026,bostromFastEwaldSummation2026}. It approximates the Fourier part \eqref{eq:farfield} restricted to the modes $\bk\in\mathcal I_{\bm m}:=\{-\lfloor m/2\rfloor,\ldots,\lceil m/2\rceil-1\}^3$, $m$ odd, on the grid points $h\bm\ell$, $\bm\ell\in\mathcal I_{\bm m_o}$, with $m_o\ge m$ and $h:=L/m_o$. It has the following five steps, with FFTs between the grid and the Fourier modes
\begin{align}
 a_{\bm\ell}&:=\sum_{j=1}^n\rho_j\tilde\varphi_{t}(\bm y_j-h\bm\ell),\quad\bm\ell\in\mathcal I_{\bm m_o} &&\text{(spreading)},\nonumber\\
 \hat a_{\bk}&:=h^3\sum_{\bm\ell\in\mathcal I_{\bm m_o}}a_{\bm\ell}e^{2\pi\i\bk\cdot\bm\ell/m_o} &&\text{(FFT)},\nonumber\\
 \hat b_{\bk}&:=\begin{cases}\dfrac1V\,\dfrac{\widehat M_{\bk}}{\hat\varphi_{\bk}^2}\,\hat a_{\bk}, & \bk\in\mathcal I_{\bm m}\setminus\{\bm0\},\\[1ex] 0, & \bk=\bm0,\end{cases} &&\text{(scaling)},\label{eq:algorithm}\\
 b_{\bm\ell}&:=\sum_{\bk\in\mathcal I_{\bm m}}\hat b_{\bk}e^{-2\pi\i\bk\cdot\bm\ell/m_o} &&\text{(inverse FFT)},\nonumber\\
 \tilde\phi^{\mathrm{far}}_{t}(\bx)&:=h^3\sum_{\bm\ell\in\mathcal I_{\bm m_o}}b_{\bm\ell}\tilde\varphi_{t}(\bx-h\bm\ell) &&\text{(interpolation)}.\nonumber
\end{align}
The output $\tilde\phi^{\mathrm{far}}_t$ approximates the truncated sum \eqref{eq:farfield}, which we denote by $\phi^{\mathrm{far}}_t$. A \emph{window function} $\varphi$ spreads the sources onto the FFT grid and interpolates the potential from it back to the targets. We assume that $\varphi$ is bounded, piecewise continuous, and even, with $\hat\varphi_{\bk}:=\hat\varphi(2\pi\bk/L)\ne0$. In \eqref{eq:algorithm}, $\tilde\varphi_t$ is the periodization of the truncated window function $\varphi_t:=\varphi\,\mathbf 1_{[-\alpha,\alpha]^3}$, whose support covers $P:=2\alpha/h$ grid points per direction, the \emph{support size}. Since spreading and interpolation are convolutions with the window function, which multiply each mode by $\hat\varphi_{\bk}$, the scaling step divides by $\hat\varphi_{\bk}^2$ to undo them. We call this division the \emph{deconvolution}. Particle mesh Ewald (PME), smooth PME (SPME), particle--particle particle--mesh (P$^3$M), spectral Ewald, nonequispaced FFT (NFFT)-based, and PSWF-based methods follow this pattern and differ mainly in the window function \cite{dardenParticleMeshEwald1993,essmannSmoothParticleMesh1995,hockneyComputerSimulationUsing2021,desernoHowMeshEwald1998a,lindboSpectralAccuracyFast2011,afklintebergFastEwaldSummation2017,nestlerFastEwaldSummation2015,bostromFastEwaldSummation2026,liangAcceleratingMolecularDynamics2026}.

As noted, the fast Ewald algorithm presented in \eqref{eq:algorithm} allows \emph{oversampling}, $\sigma:=m_o/m>1$, using a finer grid while retaining the same Fourier modes. Spreading and interpolation alias the modes $\bk+m_o\br$, $\br\in\Z^3\setminus\{\bm0\}$, into each retained mode $\bk\in\mathcal I_{\bm m}$, since on the FFT grid they cannot be distinguished from $\bk$. Oversampling moves these aliases away from the retained modes at the price of larger FFTs. The cost of the algorithm \eqref{eq:algorithm} is $\mathcal O(P^3(n+N)+m_o^3\log m_o)$, with $\mathcal O(P^3n)$ for spreading, $\mathcal O(P^3N)$ for interpolation, and $\mathcal O(m_o^3\log m_o)$ for the FFTs.

For window-based nonuniform fast Fourier transforms (NUFFTs), oversampling is standard and controls aliasing uniformly over the retained band \cite{duttFastFourierTransforms1993a,beylkinFastFourierTransform1995,steidlNoteFastFourier1998,barnettParallelNonuniformFast2019a,pottsUniformErrorEstimates2021}. Fast Ewald methods, such as the ones mentioned above, are nevertheless commonly run without oversampling, relying on the damping of high modes by the transform $\widehat M$ of the mollified kernel.

When the grid and support size are chosen from separate estimates of the Fourier truncation error and of the spreading and interpolation error (which we call the aliasing error), the error of spectral Ewald methods can exceed the estimates. Shamshirgar et al.\ called this effect \emph{error pollution} and accounted for it by an empirical rule \cite[Section~V.B]{shamshirgarFastEwaldSummation2021}. Bagge and Tornberg related it to aliasing and gave a similar rule \cite[Section~4.4]{baggeFastEwaldSummation2023}. They also proposed a closer study of the error pollution and the aliasing error, to find a refined rule from analytical formulas for adjusting the grid spacing and the window support size \cite{baggeFastEwaldSummation2023}. This paper takes up that proposal. We show that the error pollution is the aliasing of the modes near the edge of the retained band, the \emph{cutoff}. It is given by an explicit term of the aliasing error, and moderate oversampling removes it.

For NFFT-based Ewald summation with the Gaussian mollifier, Nestler \cite[Lemma~4.2]{nestlerParameterTuningNFFT2016} derived the root-mean-square (RMS) force error with $\sigma$ explicit, assuming uncorrelated particle contributions. Nestler also found that moderate oversampling with a smaller window support size can reduce the run time \cite{nestlerAutomatedParameterTuning2016}. Recently, Jiang et al.\ \cite{jiangKernelDesignParticle2026} (JLL) studied analytic differentiation, which interpolates the forces with the gradient of the window function. They showed that refining the grid at a fixed window shape and support size then reduces the aliasing error of every mode to zero only for window functions that conserve charge and dipole. For such window functions, the grid values for a particle reproduce its charge and dipole moment wherever it lies. They designed window functions of the form $B_2*g$, where the linear B-spline $B_2$ is convolved with a function $g$. The design uses smooth mollifiers and an optimized influence function, that is, optimized Fourier-space scaling factors as in P$^3$M \cite{hockneyComputerSimulationUsing2021}, and minimizes the force error of the Coulomb interaction in the limit of large boxes and at a fixed support size. Here we optimize window functions for the potential \eqref{eq:basicsum} of general kernels on the retained modes of the actual box. We also choose the support size and the grid together, according to their cost. Unlike the force computed by analytic differentiation, the potential needs neither smooth mollifiers nor smooth window functions.

All comparisons in this paper concern the aliasing error of the Fourier part restricted to the retained modes. The other errors are the truncation of the Fourier sum and, for the Gaussian mollifier, the truncation of the real-space sum. They are set by the \emph{kernel split} $G=M+R$, that is, by the mollifier and its parameters, and by the number $m$ of retained modes per direction. We calibrate the split and $m$ in the same way for all window functions (Section~\ref{sec:stability_num}). Our analysis of this aliasing error holds for scalar, matrix-valued, and screened kernels and for the box, retained modes, and grids that the algorithm actually uses. It holds for periodic potentials and approximately in free space.

Once the kernel split and the retained modes are fixed, the choice of window function, support size, and grid is a purely computational question. The best choice is the fastest one that meets a given tolerance for the aliasing error. We analyze spreading and interpolation together, with the retained modes and the grid controlled separately. The central formula of our analysis is the identity $E_{\mathrm{alias}}^2=\sum_{\bk}w_\gamma(\bk)\,\mathcal E_\varphi(\bk;\sigma)$ for uniformly distributed particles (Theorem~\ref{thm:relative}), a sum over the retained modes of mode errors $\mathcal E_\varphi$ weighted by mode weights $w_\gamma$. The mode errors depend only on the window function and the grid, and the mode weights only on the kernel and the mollifier. Oversampling changes the mode errors but not the weights. It reduces the aliasing of the modes near the cutoff, but not the low-mode floor, an error of the lowest modes that persists at a fixed window shape and support size. The benefit of oversampling therefore depends on the floor of the window function and on where the kernel and mollifier put their weight.

The main contributions are:

\begin{itemize}[leftmargin=*,itemsep=1pt]
\item A general identity for the mean-square aliasing error of scalar and matrix-valued periodic potentials (Theorem~\ref{thm:relative}) and two-sided bounds by a weighted alias energy (Theorem~\ref{prop:weighted}), which show when oversampling pays off. They extend the error formulas of P$^3$M and NFFT-based Ewald summation \cite{desernoHowMeshEwald1998,nestlerParameterTuningNFFT2016}, derived for Coulomb forces in molecular dynamics, to the potentials of general kernels with any mollifier and window function.
\item An algorithm that chooses the support size and the oversampling factor together (Section~\ref{sec:rules}). It combines the aliasing error of Theorem~\ref{thm:relative}, evaluated for the actual kernel, mollifier, and box, with a cost model fitted to a few timings on the machine used. On each grid, it uses the window shape of the next item. The error prediction costs much less than the FFTs.
\item Window shapes chosen on each grid by minimizing the weighted alias energy. For the PSWF window function, this gives the shape parameter. For floor-free window functions of the form $B_2*g$ \cite{jiangKernelDesignParticle2026}, we optimize $g$ for the potential of the actual kernel, split, and box. Their aliasing error vanishes like $h^2$ under grid refinement (Theorem~\ref{thm:floorfree}).
\item An explanation of the error pollution of spectral Ewald methods as the aliasing of the modes near the cutoff, which the kernel-independent estimates of the aliasing error in \cite{lindboSpectralAccuracyFast2011,shamshirgarFastEwaldSummation2021} miss. The pollution is visible only where this aliasing exceeds the low-mode floor, which explains why it is absent for PSWF window functions without oversampling \cite{bostromFastEwaldSummation2026}. Oversampling removes it at a lower cost than the empirical enlargement of the support size and the grid.
\item A systematic numerical study of oversampling for the Laplace and Yukawa potentials, the Stokeslet, the rotlet, the stresslet, and the Brinkmanlet with Gaussian, B-spline, PSWF, and $B_2*g$ window functions. Tests in periodic and free-space settings separate the gains from oversampling, the mollifier, the window function, and its shape. Timings that include the real-space part show how the balance of the two parts depends on the particle density and on the cost of real-space evaluation.
\end{itemize}

Section~\ref{sec:setting} expresses the mean-square aliasing error as a weighted sum of Fourier mode errors. Section~\ref{sec:sigma} separates the low-mode floor from cutoff aliasing, bounds the error by a weighted alias energy, and explains the role of the mode weights. Section~\ref{sec:windows} applies the analysis to Gaussian, PSWF, B-spline, and $B_2*g$ window functions and chooses their shapes on each grid. Section~\ref{sec:rules} combines the error prediction with a cost model to choose the support size and grid in Algorithm~\ref{alg:choice}. Section~\ref{sec:pollution} explains error pollution by the aliasing of the modes near the cutoff and compares oversampling with the empirical rules of spectral Ewald methods. Section~\ref{sec:numerics} tests the error prediction and compares run times, also with the real-space part included. Section~\ref{sec:conclusion} discusses the conclusions. Appendix~\ref{sec:appendix} gives the configurations and run times for all kernels and window functions.

\section{Mode weights and mode errors}
\label{sec:setting}
\label{sec:estimate}

Substituting the intermediate quantities in \eqref{eq:algorithm} into its final interpolation formula gives the exact representation
\begin{align}\label{eq:gridding_identity}
\begin{split}
    \tilde\phi^{\mathrm{far}}_{t}(\bx)&=\frac1V\sum_{\bk\in\mathcal I_{\bm m}}\widehat M_{\bk}\Phi_{\bk}(\bx)\sum_{j=1}^n\rho_j\overline{\Phi_{\bk}(\bm y_j)},\\
 \Phi_{\bk}(\bx)&:=\frac{h^3}{\hat\varphi_{\bk}}\sum_{\bm\ell\in\mathcal I_{\bm m_o}}\tilde\varphi_{t}(\bx-h\bm\ell)e^{-2\pi\i\bk\cdot\bm\ell/m_o}.
\end{split}
\end{align}
Here $\phi^{\mathrm{far}}$ is the full Fourier potential in \eqref{eq:farfield}, $\phi^{\mathrm{far}}_t$ is the same sum restricted to the retained modes $\bk\in\mathcal I_{\bm m}$, and $\tilde\phi^{\mathrm{far}}_t$ is the approximation computed by the fast algorithm \eqref{eq:algorithm}. The approximation thus involves two steps. First, truncating the Fourier sum to the retained modes replaces $\phi^{\mathrm{far}}$ by $\phi^{\mathrm{far}}_t$ and introduces the Fourier truncation error. Second, the fast algorithm replaces the Fourier basis functions $e^{-2\pi\i\bk\cdot\bx/L}$ by the window-dependent basis functions $\Phi_{\bk}$ in \eqref{eq:gridding_identity} and introduces the aliasing error. The truncation error depends only on the kernel split and the retained modes, whereas the aliasing error also depends on the window function and the grid.

For a target point $\bx$, we define the Fourier truncation error by
\begin{equation}\label{eq:err_def}
 e_{\mathrm{split}}(\bx):=\phi^{\mathrm{far}}(\bx)-\phi^{\mathrm{far}}_t(\bx)=\sum_{j=1}^n\rho_j\Big(\frac1V\sum_{\bk\notin\mathcal I_{\bm m}}\widehat M_{\bk}e^{-2\pi\i\bk\cdot(\bx-\bm y_j)/L}\Big).
\end{equation}
and the aliasing error of the fast algorithm by
\begin{equation}\label{eq:err_sum}
 e_{\mathrm{alias}}(\bx):=\phi^{\mathrm{far}}_t(\bx)-\tilde\phi^{\mathrm{far}}_t(\bx)
 =\sum_{j=1}^n\rho_j\,\chi(\bx,\bm y_j),
\end{equation}
where the \emph{error kernel}
\begin{equation}\label{eq:error_kernel}
 \chi(\bx,\bm y):=\frac1V\sum_{\bk\in\mathcal I_{\bm m}}\widehat M_{\bk}\Big(e^{-2\pi\i\bk\cdot(\bx-\bm y)/L}-\Phi_{\bk}(\bx)\overline{\Phi_{\bk}(\bm y)}\Big)
\end{equation}
is the error of the fast algorithm at $\bx$ due to a source at $\bm y$. As in \cite{desernoHowMeshEwald1998,nestlerParameterTuningNFFT2016}, $\chi_{ij}:=\chi(\bm x_i,\bm y_j)$. The aliasing error $e_{\mathrm{alias}}$ includes the effect of truncating the window function \cite{barnettAliasingError$expbeta2021}. At a source point $\bm y_i$, the self contribution
\begin{equation}\label{eq:self_error}
 e_{\mathrm{self}}(\bm y_i):=\rho_i\,\chi(\bm y_i,\bm y_i)
\end{equation}
depends only on the position of $\bm y_i$ within its grid cell, since a shift by a grid spacing multiplies $\Phi_{\bk}$ by a phase factor. It is known in advance and can be subtracted.

Throughout, the errors include only contributions from other sources. When a target coincides with a source, we exclude the contribution of that source from both the exact and the approximate potentials.

As is usual in Ewald error analysis \cite{kolafaCutoffErrorsEwald1992,desernoHowMeshEwald1998,nestlerParameterTuningNFFT2016}, we treat the positions, and possibly the source strengths, as random variables and denote by $\langle\cdot\rangle$ the expectation over this \emph{ensemble} of configurations. The positions are drawn independently from the uniform distribution on $\Omega$. Each target is either a source, $\bm x_i=\bm y_i$, or drawn independently of the sources from the same distribution. Hence, for an integrable function $f$ of $p$ positions,
\begin{equation}\label{eq:configuration_average}
 \langle f\rangle=\frac1{V^p}\int_{\Omega^p}f(\bm y_1,\ldots,\bm y_p)\,d\bm y_1\cdots d\bm y_p,
\end{equation}
where $\Omega^p:=[0,L)^{3p}$.

\subsection{Decoupling of modes and particles}
\label{sec:decouple}
\label{sec:single_mode}

By Poisson summation, the basis functions in \eqref{eq:gridding_identity} have the Fourier series
\begin{align}\label{eq:W_fourier}
 \Phi_{\bk}(\bx)=\sum_{\br\in\Z^3}\eta_{\br}(\bk;\sigma)\,e_{\br}(\bx),\qquad
 \eta_{\br}(\bk;\sigma):=\frac{\hat\varphi_{t,\bk+m_o\br}}{\hat\varphi_{\bk}},\qquad
 e_{\br}(\bx):=e^{-2\pi\i(\bk+m_o\br)\cdot\bx/L},
\end{align}
with $\hat\varphi_{t,\bk}:=\hat\varphi_t(2\pi\bk/L)$. Since $\Phi_{\bk}$ is bounded and periodic, the series converges in $L^2(\Omega)$, and $\sum_{\br}\eta_{\br}(\bk;\sigma)^2<\infty$ by Parseval's identity. For fixed $L$, $m$, $P$, and window shape, we call $\eta_{\br}(\bk;\sigma)$ the \emph{alias coefficients} of $\bk$. Both the numerator and the denominator depend on $\sigma$, since the support half-width $\alpha=Ph/2$ of the window function scales with $h$. They are defined for $\bk\in\R^3$ with $\hat\varphi(2\pi\bk/L)\ne0$, in particular for the retained modes, and are real since $\varphi_t$ is real and even. With $\eta_{\br}=\eta_{\br}(\bk;\sigma)$ and the Kronecker delta $\delta_{\br,\br'}$, the error kernel becomes
\begin{align}
 \chi(\bx,\bm y)&=\frac1V\sum_{\bk\in\mathcal I_{\bm m}}\widehat M_{\bk}\big(e_{\bm0}(\bx)\overline{e_{\bm0}(\bm y)}-\Phi_{\bk}(\bx)\overline{\Phi_{\bk}(\bm y)}\big)\nonumber\\
 &=\frac1V\sum_{\bk\in\mathcal I_{\bm m}}\widehat M_{\bk}\sum_{\br,\br'\in\Z^3}\big(\delta_{\br,\bm0}\delta_{\br',\bm0}-\eta_{\br}\eta_{\br'}\big)\,e_{\br}(\bx)\overline{e_{\br'}(\bm y)}.\label{eq:kernel_expansion}
\end{align}
For two modes $\bk\ne\bk'$ in $\mathcal I_{\bm m}$, the frequencies $\bk+m_o\br$ and $\bk'+m_o\br'$ differ, since $|k_j-k'_j|\le m-1<m_o$. The cross terms between modes therefore vanish in the mean square, and
\begin{equation}\label{eq:decouple}
 \big\langle|\chi|^2\big\rangle
 =\frac1{V^2}\sum_{\bk\in\mathcal I_{\bm m}}\widehat M_{\bk}^2\,\mathcal E_\varphi(\bk;\sigma),\qquad
 \mathcal E_\varphi(\bk;\sigma):=\big\langle|e_{\bm0}(\bx)\overline{e_{\bm0}(\bm y)}-\Phi_{\bk}(\bx)\overline{\Phi_{\bk}(\bm y)}|^2\big\rangle,
\end{equation}
where $\mathcal E_\varphi(\bk;\sigma)$ is the \emph{mode error} of mode $\bk$.

The particle sum decouples as well. Since all frequencies of $\chi$ are nonzero, $\chi(\bx,\bm y)$ has mean zero in $\bm y$, and the cross terms between distinct sources vanish \mbox{\cite[Proposition~5.1]{jiangKernelDesignParticle2026}}, as assumed for uncorrelated errors in \cite{desernoHowMeshEwald1998,nestlerParameterTuningNFFT2016}. For source strengths $\rho_j$ independent of the positions,
\begin{equation}\label{eq:alias_decoupling}
 \big\langle|e_{\mathrm{alias}}(\bm x_i)|^2\big\rangle=\Big\langle\Big|\sum_{j\in\mathcal J_i}\rho_j\chi_{ij}\Big|^2\Big\rangle=Q_i^2\,\big\langle|\chi|^2\big\rangle,\qquad Q_i^2:=\Big\langle\sum_{j\in\mathcal J_i}|\rho_j|^2\Big\rangle,
\end{equation}
where $\mathcal J_i:=\{j\ne i\}$ if $\bm x_i=\bm y_i$ and $\mathcal J_i:=\{1,\ldots,n\}$ otherwise.

To make the dependence on the window function and the grid explicit, we express the mode error by the alias coefficients. By \eqref{eq:kernel_expansion}, \eqref{eq:decouple}, and Parseval's identity, it becomes
\begin{equation}\label{eq:mode_error_lemma}
 \mathcal E_\varphi(\bk;\sigma)=\sum_{\br,\br'\in\Z^3}\big(\delta_{\br,\bm0}\delta_{\br',\bm0}-\eta_{\br}\eta_{\br'}\big)^2=\big(\eta_{\bm0}^2+A_{\bk}-1\big)^2+2A_{\bk},\qquad A_{\bk}:=\sum_{\br\in\Z^3\setminus\{\bm0\}}\eta_{\br}(\bk;\sigma)^2.
\end{equation}
Here, the \emph{alias energy} $A_{\bk}$ enters twice, once from spreading and once from interpolation. Truncation of the window function enters only through $\eta_{\bm0}$. The window factors in the error formulas of Nestler \cite[eqs.~(34)--(35)]{nestlerParameterTuningNFFT2016} and of P$^3$M \cite[eq.~(22)]{desernoHowMeshEwald1998} play the same role for their scaling factors.

We call the window function \emph{exact} when $\varphi_t=\varphi$. For exact window functions, $\eta_{\bm0}=1$, and $\mathcal E_\varphi=(1+A_{\bk})^2-1\approx2A_{\bk}$ when $A_{\bk}$ is small. Optimal scaling factors---as for the influence functions of P$^3$M \cite{hockneyComputerSimulationUsing2021,jiangKernelDesignParticle2026}---would reduce the mode error of an exact window function from $\mathcal E_\varphi$ to $\mathcal E_\varphi/(1+\mathcal E_\varphi)$ \cite[Section~4.2]{jiangKernelDesignParticle2026}. Since $\mathcal E_\varphi$ is small, this is a relative reduction of only about $\mathcal E_\varphi$, consistent with the small accuracy differences between the optimal and the SPME influence functions \cite{balleneggerHowConvertSPME2012}. We therefore do not optimize the scaling factors and deconvolve by $\hat\varphi_{\bk}^2$, as in spectral Ewald methods \cite{lindboSpectralAccuracyFast2011,shamshirgarFastEwaldSummation2021}. For the truncated Gaussian, we also consider the deconvolution by the transform of the truncated window function (Section~\ref{sec:gaussian_window}).

Since the window function is a fixed profile scaled by $h=L/m_o$, the alias coefficients depend only on $\bk/m_o$. The mode error therefore satisfies the \emph{scaling relation} $\mathcal E_\varphi(\bk;\sigma)=\mathcal E_\varphi(\bk/\sigma;1)$.

\subsection{Mean-square relative errors}
\label{sec:relative}

For a potential $f$, we use the norm $\|f\|:=(\sum_{i=1}^N\langle|f(\bm x_i)|^2\rangle)^{1/2}$, so that $\|f\|/\sqrt N$ is the RMS value. Normalizing by the Fourier part $\phi^{\mathrm{far}}_t$ restricted to the retained modes, we define the \emph{relative Fourier truncation and aliasing errors} as
\begin{equation}\label{eq:Edef}
 E_{\mathrm{split}}:=\frac{\|e_{\mathrm{split}}\|}{\|\phi^{\mathrm{far}}_t\|},\qquad
 E_{\mathrm{alias}}:=\frac{\|e_{\mathrm{alias}}\|}{\|\phi^{\mathrm{far}}_t\|}.
\end{equation}
Since $\phi^{\mathrm{far}}-\tilde\phi^{\mathrm{far}}_t=e_{\mathrm{split}}+e_{\mathrm{alias}}$, the triangle inequality gives the total relative error of the Fourier part,
\begin{equation}\label{eq:Etot}
 E_{\mathrm{tot}}:=\frac{\|\phi^{\mathrm{far}}-\tilde\phi^{\mathrm{far}}_t\|}{\|\phi^{\mathrm{far}}_t\|}\le E_{\mathrm{split}}+E_{\mathrm{alias}}.
\end{equation}
In practice, $m$ is chosen so that $E_{\mathrm{split}}$ is small compared with the required accuracy, and the grid size, support size, and window shape are then chosen so that $E_{\mathrm{alias}}$ meets a tolerance $\varepsilon$. The rest of the paper concerns $E_{\mathrm{alias}}$. Measured aliasing errors use as reference $\phi^{\mathrm{far}}_t$ evaluated by direct summation over the retained modes, which we call the \emph{direct retained sum}. Real-space truncation and the Ewald self correction do not depend on $\sigma$ and are not considered. The relative errors depend on $L$ only through dimensionless combinations such as $\lambda L$ and $r_c/L$, where $\lambda$ is the screening parameter (Table~\ref{tab:kernels}) and $r_c$ is the support radius of the PSWF mollifier or the real-space cutoff for the Gaussian mollifier (Sections~\ref{sec:weights} and~\ref{sec:stability_num}).

For a matrix-valued kernel $\mathbf G(\bx)\in\R^{3\times d}$ with sources $\bm\rho_j\in\R^d$, each source component is spread with the same window function and the coefficients are scaled by $\widehat{\mathbf M}_{\bk}/\hat\varphi_{\bk}^2$, so \eqref{eq:gridding_identity} holds with the same basis functions. The relative errors \eqref{eq:Edef} are therefore expressed through the mode error and the \emph{mode weights}
\begin{equation}\label{eq:weights}
 w_\gamma(\bk):=\frac{\|\widehat{\mathbf M}_{\bk}\|_F^2}{\sum_{\bk'\in\mathcal I_{\bm m}}\|\widehat{\mathbf M}_{\bk'}\|_F^2},\qquad\bk\in\Z^3\setminus\{\bm0\}.
\end{equation}
Here $\|\cdot\|_F$ is the Frobenius norm, and for scalar kernels, $\|\widehat{\mathbf M}_{\bk}\|_F=|\widehat M_{\bk}|$. The weights depend only on the kernel, the mollifier, and $m$, and we set $w_\gamma(\bm0)=0$. The subscript $\gamma$ identifies the mollifier and its parameters, and $\sum_{\bk\in\mathcal I_{\bm m}}w_\gamma(\bk)=1$.

\begin{theorem}[Mean-square relative errors]\label{thm:relative}
Let the source strengths with $\sum_{j=1}^n\rho_j=0$ and $0<\langle\sum_{j=1}^n|\rho_j|^2\rangle<\infty$ be independent of the positions and, for a matrix-valued kernel, isotropic, $\sum_{j\in\mathcal J_i}\langle\bm\rho_j\otimes\bm\rho_j\rangle=c_iI$ with $c_i>0$, let the targets be as in Section~\ref{sec:setting}, and let $\sum_{\bk\in\mathcal I_{\bm m}}\|\widehat{\mathbf M}_{\bk}\|_F^2>0$. Then the relative errors \eqref{eq:Edef} are given by
\begin{align}
 E_{\mathrm{split}}^2&=\sum_{\bk\notin\mathcal I_{\bm m}}w_\gamma(\bk),\label{eq:Esplit}\\
 E_{\mathrm{alias}}^2&=\sum_{\bk\in\mathcal I_{\bm m}}w_\gamma(\bk)\,\mathcal E_\varphi(\bk;\sigma),\label{eq:Ealias}
\end{align}
where \eqref{eq:Ealias} is finite and \eqref{eq:Esplit} converges provided that \mbox{$\sum_{\bk\notin\mathcal I_{\bm m}}\|\widehat{\mathbf M}_{\bk}\|_F^2<\infty$}.
\end{theorem}
\begin{proof}
By \eqref{eq:alias_decoupling} and \eqref{eq:decouple}, summing over the targets gives $\|e_{\mathrm{alias}}\|^2=q\sum_{\bk\in\mathcal I_{\bm m}}\widehat M_{\bk}^2\mathcal E_\varphi(\bk;\sigma)$ with $q:=V^{-2}\sum_iQ_i^2$. Like the error kernel $\chi$, the kernels of $\phi^{\mathrm{far}}_t$ and $e_{\mathrm{split}}$ have mean zero in the source position, so the same argument and the orthonormality of the Fourier modes give $\|\phi^{\mathrm{far}}_t\|^2=q\sum_{\bk\in\mathcal I_{\bm m}}\widehat M_{\bk}^2$ and $\|e_{\mathrm{split}}\|^2=q\sum_{\bk\notin\mathcal I_{\bm m}}\widehat M_{\bk}^2$. Since $\sum_j\rho_j=0$ gives $|\rho_i|\le\sum_{j\ne i}|\rho_j|$, each $Q_i^2>0$, and since $\sum_{\bk\in\mathcal I_{\bm m}}\widehat M_{\bk}^2>0$, dividing by $\|\phi^{\mathrm{far}}_t\|^2$ gives \eqref{eq:Esplit} and \eqref{eq:Ealias}. The sum in \eqref{eq:Ealias} has finitely many terms, each finite by \eqref{eq:mode_error_lemma}, since $A_{\bk}<\infty$. For a matrix-valued kernel, the same steps apply with $Q_i^2\widehat M_{\bk}^2$ replaced by $\sum_{j\in\mathcal J_i}\langle|\widehat{\mathbf M}_{\bk}\bm\rho_j|^2\rangle$, which equals $c_i\|\widehat{\mathbf M}_{\bk}\|_F^2$ by isotropy.
\end{proof}

The identities in Theorem~\ref{thm:relative} are exact for the relative errors \eqref{eq:Edef}, and the aliasing error is finite for every mollifier. The sum in \eqref{eq:Esplit} converges for the Gaussian mollifier. For the PSWF mollifier, $\hat\gamma_1$ decays like $1/\omega$ beyond the bandlimit (Section~\ref{sec:weights}), and for the Stokeslet, the stresslet, and the Brinkmanlet, the factor $1+\zeta\omega^2$ in Table~\ref{tab:kernels} makes the sum diverge. However, the truncation error itself remains small, since for a source density $f\in L^2(\Omega)$
\[
 \|e_{\mathrm{split}}\|_{L^2(\Omega)}\le\sup_{\bk\notin\mathcal I_{\bm m}}\|\widehat{\mathbf M}_{\bk}\|_F\,\|f\|_{L^2(\Omega)},
\]
where the supremum is bounded by a constant times the PSWF mollifier transform at the edge of its band \cite{bostromAcceleratingBrinkmanFlow2026} (Section~\ref{sec:weights}). We therefore choose $m$ from the finite measure $E_{\mathrm{split}}^{(4)}$, defined by \eqref{eq:Esplit} with the numerator summed over $K_{\max}<|\bk|\le4K_{\max}$, $K_{\max}:=(m-1)/2$ (Remark~\ref{rem:ball}). With $2K_{\max}$ or $8K_{\max}$, the selected $m$ changes by at most two. As in \cite{kolafaCutoffErrorsEwald1992,bostromFastEwaldSummation2026}, $m$ depends only on the weights, not on the window function or the grid.

\begin{remark}[Spherical truncation]\label{rem:ball}
As in \cite{kolafaCutoffErrorsEwald1992,lindboSpectralAccuracyFast2011,bostromFastEwaldSummation2026}, the retained modes can be the ball $\mathcal B_m:=\{\bk\in\Z^3:|\bk|\le K_{\max}\}$ instead of the cube $\mathcal I_{\bm m}$. Theorem~\ref{thm:relative} and Sections~\ref{sec:sigma}--\ref{sec:windows} hold unchanged with all sums over $\mathcal B_m$, since the frequencies of distinct modes still differ and the weights remain invariant under permutations of the components. We use the ball in all computations. It omits the corner modes of the cube, whose weights are negligible but whose deconvolution factors $1/\hat\varphi_{\bk}^2$ are largest and amplify rounding errors.
\end{remark}

\begin{remark}[Free space]\label{rem:free}
In free space (Section~\ref{sec:intro}), we use the truncated-kernel method of Vico et al.\ \cite{vicoFastConvolutionFreespace2016}, as in \cite{afklintebergFastEwaldSummation2017,bostromAcceleratingBrinkmanFlow2026}. The grid of side $L':=L+Ph$ is zero-padded to the period $L_p\ge2(L'+r_c)$, and $\widehat M_{\bk}$ is replaced by the transform of the radially truncated mollified kernel at $2\pi\bk/L_p$, including the zero mode. Two things change for oversampling. First, the FFTs act on the padded grid, so they are more expensive relative to spreading and interpolation (Sections~\ref{sec:cost_model} and~\ref{sec:cost}). Second, for sources and targets confined to the cube, the cross terms of the modes $\bk$ and $\bk'$ carry the transform of the indicator function $\mathbf 1_{[0,L)^3}$ at $2\pi(\bk-\bk')/L_p$, which is not small for the nearest few modes, $|\bk-\bk'|\lesssim L_p/L$. The error is then no longer a sum over single modes. We therefore use \eqref{eq:Ealias}---with the weights of the untruncated kernel---only as a prediction, which we test in Section~\ref{sec:validation}.
\end{remark}

\section{The low-mode floor and cutoff aliasing}
\label{sec:sigma}

For a fixed retained band, oversampling changes the mode errors in \eqref{eq:Ealias} but leaves the weights $w_\gamma(\bk)$ unchanged. At fixed $P$ and window shape, the scaling relation $\mathcal E_\varphi(\bk;\sigma)=\mathcal E_\varphi(\bk/\sigma;1)$ shows that increasing $\sigma$ samples the same mode-error profile closer to the origin. As $\sigma\to\infty$, the error of every retained mode approaches $\mathcal E_\varphi(\bm0):=\mathcal E_\varphi(\bm0;1)$. Since the weights sum to one, we have
\begin{equation}\label{eq:low_mode_limit}
 \lim_{\sigma\to\infty} E_{\mathrm{alias}}=\mathcal E_\varphi(\bm0)^{1/2}.
\end{equation}
We call this limiting error the \emph{low-mode floor}, the error that remains even on an arbitrarily fine grid. It depends only on the window function and its shape and cannot be changed by oversampling alone.

\begin{figure}[!tb]
 \centering\includegraphics{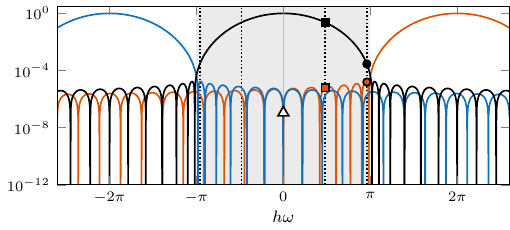}
 \caption{PSWF window transform ($P=8$, $c_w=\pi P/2$, black) and its nearest aliases, centered at $-2\pi$ (blue) and $2\pi$ (red). The light gray region shows $|h\omega|\le\pi$, and dotted lines mark the outermost retained modes $h\omega=\pm2\pi K_{\max}/m_o$ for $\sigma=1$ and $2$. Circles ($\sigma=1$) and squares ($\sigma=2$) mark the transform and its nearest alias ($r=-1$) at the outermost retained mode for $m=25$. Their ratio is $|\eta_{-1}(K_{\max};\sigma)|=0.054$ at $\sigma=1$ and $2.6\cdot10^{-5}$ at $\sigma=2$. The open triangle marks the nearest-alias height $|\eta_{\pm1}(0)|$ at zero, which contributes to the low-mode floor.}
 \label{fig:band}
\end{figure}

The outermost retained modes, $|k_j|\approx K_{\max}$, have their nearest aliases $k_j\mp m_o$ at distance $m_o-K_{\max}$ from the origin, which is $K_{\max}+1$ at $\sigma=1$. We call their aliasing the \emph{cutoff aliasing} (Figure~\ref{fig:band}). Oversampling moves these aliases away and reduces it.

As is standard in Ewald methods \cite{hockneyComputerSimulationUsing2021,essmannSmoothParticleMesh1995,lindboSpectralAccuracyFast2011,bostromFastEwaldSummation2026}, we consider tensor-product window functions $\varphi(\bx)=\prod_j\varphi_1(x_j/\alpha)$, scaled from an even one-dimensional window function $\varphi_1$. Then $\varphi_t(\bx)=\prod_j\varphi_{1,t}(x_j/\alpha)$ with $\varphi_{1,t}:=\varphi_1\mathbf 1_{[-1,1]}$, and $\hat\varphi(\bomega)=\prod_j\alpha\hat\varphi_1(\alpha\omega_j)$, so the argument of $\hat\varphi_1$ is the dimensionless frequency $\alpha\omega$. Since $2\pi\alpha/L=\pi P/m_o$, the three-dimensional alias coefficients are
\begin{equation}\label{eq:eta_1d}
 \eta_{\br}(\bk;\sigma)=\prod_{j=1}^3\eta_{r_j}(k_j;\sigma),\qquad
 \eta_r(k;\sigma):=\frac{\hat\varphi_{1,t}\big(\pi P(k/m_o+r)\big)}{\hat\varphi_1(\pi Pk/m_o)}.
\end{equation}
For an exact tensor-product window function, we then get from \eqref{eq:mode_error_lemma} with $\eta_{\bm0}=1$
\begin{equation}\label{eq:eta_zero}
 \mathcal E_\varphi(\bm0)=\Big(1+\sum_{r\ne0}\eta_r(0)^2\Big)^6-1\approx6\sum_{r\ne0}\eta_r(0)^2,\qquad
 \eta_r(0)=\frac{\hat\varphi_1(\pi Pr)}{\hat\varphi_1(0)}.
\end{equation}
The approximation follows from $(1+x)^6-1=6x+\mathcal O(x^2)$ with $x=\sum_{r\ne0}\eta_r(0)^2$, which is small for any window function that meets a tolerance.

By \eqref{eq:eta_zero}, the low-mode floor of an exact window function vanishes if and only if $\hat\varphi_1(\pi Pr)=0$ for all $r\ne0$. In the variable of $\varphi_1$, one grid spacing is $h/\alpha=2/P$, and Poisson summation gives $\sum_{s\in\Z}\varphi_1(x-2s/P)=\allowbreak\frac P2\sum_{r\in\Z}\hat\varphi_1(\pi Pr)e^{\i\pi Prx}$. The condition therefore means that the sum of the translates of $\varphi_1$ by integer multiples of the grid spacing is the constant $\frac P2\hat\varphi_1(0)$, a partition of unity up to normalization. We call such a window function \emph{floor-free}.

Figure~\ref{fig:band} illustrates how oversampling changes the nearest-alias coefficients at the retained-band boundary while leaving those at the origin unchanged.

\subsection{Bounds by the weighted alias energy}
\label{sec:bounds}

For an exact tensor-product window function, \eqref{eq:eta_1d} and \eqref{eq:mode_error_lemma} give $\mathcal E_\varphi(\bk;\sigma)=\prod_{j=1}^3(1+A_{k_j})^2-1$ with the one-dimensional alias energies $A_k:=\sum_{r\ne0}\eta_r(k;\sigma)^2$. For small alias energies, $\mathcal E_\varphi(\bk;\sigma)\approx2\sum_{j=1}^3A_{k_j}$, one factor $A_{k_j}$ each from spreading and interpolation. Inserting this in \eqref{eq:Ealias} and summing the modes plane by plane gives the \emph{weighted alias energy}
\begin{equation}\label{eq:Ew}
 E_{\mathrm w}^2:=6\sum_{k=-K_{\max}}^{K_{\max}}W_kA_k,\qquad
 W_k:=\sum_{\substack{\bk\in\mathcal I_{\bm m}\\k_1=k}}w_\gamma(\bk).
\end{equation}
Here $W_k$ is the total weight of the retained modes in the plane $k_1=k$, and the factor $6=2\cdot3$ counts the two factors and the three components, which give the same sum. The planes $k_2=k$ and $k_3=k$ carry the same weight if the weights are invariant under permutations of the components of $\bk$, as assumed in Theorem~\ref{prop:weighted}. This holds for all kernels of Section~\ref{sec:weights}, whose weights are radial. The weights enter $E_{\mathrm w}$ only through the $2K_{\max}+1$ plane weights $W_k$, which are computed once per split and $m$. Hence $E_{\mathrm w}$ costs $\mathcal O(m)$ operations per support size and shape, compared with $\mathcal O(m^3)$ for $E_{\mathrm{alias}}$.
The following theorem bounds the aliasing error by $E_{\mathrm w}$ and separates the floor from the cutoff aliasing.

\begin{theorem}[Weighted alias energy]\label{prop:weighted}
Let the window function be exact and the weights $w_\gamma(\bk)$ invariant under permutations of the components of $\bk$, and let $A^*:=\max_{|k|\le K_{\max}}A_k$. Then
\begin{equation}\label{eq:weighted_alias}
 E_{\mathrm{floor}}^2+E_{\mathrm{cut}}^2\le E_{\mathrm w}^2\le E_{\mathrm{alias}}^2\le e^{6A^*}E_{\mathrm w}^2,
\end{equation}
where the \emph{floor term} and the \emph{cutoff term} are
\begin{equation}\label{eq:floor_cut}
 E_{\mathrm{floor}}^2:=6\,W_0A_0,\qquad
 E_{\mathrm{cut}}^2:=6\sum_{0<|k|\le K_{\max}}W_k\,\eta_{-1}(|k|;\sigma)^2.
\end{equation}
\end{theorem}
\begin{proof}
With $\mathcal E_\varphi(\bk;\sigma)=\prod_{j=1}^3(1+A_{k_j})^2-1$, $1+a\le e^a$, and $e^x-1\le xe^x$ for $x\ge0$,
\[
 2\sum_{j=1}^3A_{k_j}\le\prod_{j=1}^3(1+A_{k_j})^2-1\le e^{2\sum_jA_{k_j}}-1\le2\sum_{j=1}^3A_{k_j}\,e^{6A^*}.
\]
Multiplying by $w_\gamma(\bk)$ and summing over $\bk\in\mathcal I_{\bm m}$ gives the second and third inequalities, since by the permutation invariance of the weights and of $\mathcal I_{\bm m}$, each of the three terms $j=1,2,3$ gives $\sum_kW_kA_k$. The first follows by keeping in $A_k$, $k\ne0$, only the nearest alias $r=-\operatorname{sgn}k$, with $\eta_{\pm1}(\mp|k|;\sigma)=\eta_{-1}(|k|;\sigma)$ since $\hat\varphi_1$ is even.
\end{proof}

The bounds of Theorem~\ref{prop:weighted} separate the roles of the window function, the oversampling factor, and the kernel:
\begin{itemize}[leftmargin=*,itemsep=1pt]
\item $E_{\mathrm{floor}}^2$ does not depend on $\sigma$. By \eqref{eq:eta_zero}, $E_{\mathrm{floor}}^2\approx W_0\,\mathcal E_\varphi(\bm0)$, where $W_0$ is the weight of the plane $k_1=0$. At a fixed support size and shape, oversampling cannot reduce the squared aliasing error below it, and only the support size and the shape can.
\item $E_{\mathrm{cut}}^2$ is typically dominated by the outermost modes $|k|\approx K_{\max}$, whose nearest aliases $\pm(|k|-m_o)$ oversampling moves away from the window band. A larger support size also reduces it, whereas a wider window shape, which lowers the floor, increases it.
\end{itemize}
Since $A^*$ is typically attained at the outermost modes, where the nearest aliases dominate, the factor $e^{6A^*}$ is close to one already at $\sigma=1$. For the window function of Figure~\ref{fig:band} with $m=25$, $A^*=3.2\cdot10^{-3}$, so by Theorem~\ref{prop:weighted}, $E_{\mathrm w}$ approximates $E_{\mathrm{alias}}$ to within one percent.
The lower bound $E_{\mathrm w}^2$ extends the mollifier-weighted six-nearest-alias estimate of \cite{liangAcceleratingMolecularDynamics2026} at $\sigma=1$ to all aliases and general $\sigma$.

\subsection{The role of the kernel}
\label{sec:weights}

For a radial mollifier $\gamma(r)$ with transform $\hat\gamma(\omega)$, $\omega=|\bomega|$, we write $\hat\gamma_{\bk}=\hat\gamma_k:=\hat\gamma(2\pi k/L)$, $k=|\bk|$. The mollifiers of all kernels we consider are built from the Gaussian and PSWF Laplace mollifiers of \cite{jiangDualspaceMultilevelKernelsplitting2025,liangAcceleratingMolecularDynamics2026,bostromFastEwaldSummation2026}, with the transforms
\begin{align}\label{eq:mollifiers}
 \hat\gamma_1^{\mathrm{G}}(\omega)=e^{-\omega^2/(4\xi^2)},\qquad
 \hat\gamma_1^{\mathrm P}(\omega)=\psi_{c_s}(r_c\omega/c_s),
\end{align}
where $\psi_c:=\psi_0^c/\psi_0^c(0)$ and $\psi_0^c$ is the first prolate spheroidal wave function of order zero with bandlimit $c>0$, which satisfies $\lambda_0\psi_0^c(s)=\int_{-1}^1\psi_0^c(t)e^{\i cst}dt$ for all $s\in\R$ \cite{slepianProlateSpheroidalWave1961,osipovProlateSpheroidalWave2013}. The parameters $c_s$ and $r_c$ are the bandlimit and the support radius of the PSWF mollifier. We follow the notation of \cite{bostromFastEwaldSummation2026}, except that our split parameter $\xi$ corresponds to $1/\sigma$ there.

\begin{table}[tb]
\caption{Squared Frobenius norm of the kernel transform and the mollifier transform $\hat\gamma$ for common kernels, built from a Laplace mollifier transform $\hat\gamma_1$ such as \eqref{eq:mollifiers}, with $\omega=|\bomega|$, constants omitted, and $\|\widehat{\mathbf M}(\bomega)\|_F^2=\|\widehat{\mathbf G}(\bomega)\|_F^2\,\hat\gamma(\omega)^2$. The shell weight $S_k$ of Section~\ref{sec:weights} is given at $\omega=2\pi k/L$. For the Stokeslet and the stresslet with a PSWF $\hat\gamma_1$, \cite{afklintebergFastSummationStokes2026} also uses $\hat\gamma_1(\omega)-\tfrac12\omega\hat\gamma_1'(\omega)$, which coincides with the form given here for the Gaussian.}
\label{tab:kernels}
\centering
\footnotesize\renewcommand{\arraystretch}{1.2}\setlength{\tabcolsep}{4pt}
\begin{tabular*}{\linewidth}{@{\extracolsep{\fill}}lccccc}
\toprule
Kernel & $\|\widehat{\mathbf G}(\bomega)\|_F^2$ & $\hat\gamma(\omega)$ & $\zeta$ & $S_k$ & Ref.\\
\midrule
Laplace potential & $\omega^{-4}$ & $\hat\gamma_1(\omega)$ & & $\omega^{-2}\hat\gamma^2$ & \cite{jiangDualspaceMultilevelKernelsplitting2025}\\
Yukawa potential & $(\omega^2+\lambda^2)^{-2}$ & $\hat\gamma_1(\sqrt{\omega^2+\lambda^2})$ & & $\omega^2(\omega^2+\lambda^2)^{-2}\hat\gamma^2$ & \cite{jiangDualspaceMultilevelKernelsplitting2025}\\
Stokeslet & $\omega^{-4}$ & $\hat\gamma_1(\omega)(1+\zeta\omega^2)$ & $-\hat\gamma_1''(0)/2$ & $\omega^{-2}\hat\gamma^2$ & \cite{afklintebergFastSummationStokes2026}\\
Stresslet & $\omega^{-2}$ & $\hat\gamma_1(\omega)(1+\zeta\omega^2)$ & $-\hat\gamma_1''(0)/2$ & $\hat\gamma^2$ & \cite{afklintebergFastSummationStokes2026}\\
Rotlet & $\omega^{-2}$ & $\hat\gamma_1(\omega)$ & & $\hat\gamma^2$ & \cite{afklintebergFastSummationStokes2026}\\
Brinkmanlet & $(\omega^2+\lambda^2)^{-2}$ & $\hat\gamma_1(\omega)(1+\zeta\omega^2)$ & $(1-1/\hat\gamma_1(\i\lambda))/\lambda^2$ & $\omega^2(\omega^2+\lambda^2)^{-2}\hat\gamma^2$ & \cite{bostromAcceleratingBrinkmanFlow2026}\\
\bottomrule
\end{tabular*}
\end{table}

For the kernels in Table~\ref{tab:kernels}, the mode weights $w_\gamma$ depend only on $|\bk|$. We group them by the spherical shells $\mathcal S_k:=\{\bk\in\mathcal I_{\bm m}:k-\tfrac12\le|\bk|<k+\tfrac12\}$, $k=1,2,\ldots$, with the \emph{shell weights} $S_k:=\sum_{\bk\in\mathcal S_k}w_\gamma(\bk)$. Approximating the number of modes in a shell by $4\pi k^2$ gives
\begin{equation}\label{eq:shells2}
 S_k\approx C\,k^2\|\widehat{\mathbf G}(2\pi k/L)\|_F^2\,\hat\gamma_k^2,
\end{equation}
where $C$ does not depend on $k$. The shell weights show at which wavenumbers a kernel puts its weight and thus which mode errors matter for it. This gives $S_k\propto k^{-2}\hat\gamma_k^2$ for the Laplace potential and the Stokeslet and $S_k\propto\hat\gamma_k^2$ for the rotlet and the stresslet. Screening shifts weight from the lowest modes toward higher modes, since the kernel factor is nearly constant for $2\pi k/L\ll\lambda$ and $S_k$ grows like $k^2$ there. Screening thus sets in near the mode $k=\lambda L/(2\pi)$, which can be compared directly with $K_{\max}$, and we state the screening parameter as $\lambda/(2\pi)$ with $L=1$.

\begin{figure}[!tb]
\centering
\includegraphics{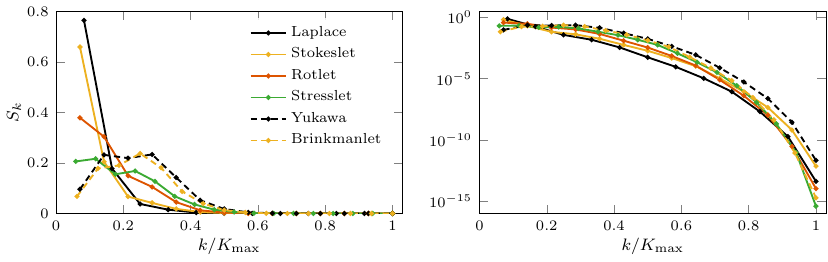}
\caption{Shell weight $S_k$ against $k/K_{\max}$ in linear (left) and logarithmic (right) scale, normalized to sum one, for six kernels, the screened ones with $\lambda/(2\pi)=10$, each with its PSWF mollifier calibrated for $\varepsilon=10^{-6}$ ($r_c=0.2$, $c_s=14.5$ to $21.5$, $m=25$ to $35$). Markers show the shells $k=1,\dots,K_{\max}$.}
\label{fig:kernels}
\end{figure}

The first shell $\mathcal S_1$ carries $77\%$ of the total weight for the Laplace potential and $66\%$ for the Stokeslet (Figure~\ref{fig:kernels}, left). For the rotlet and the stresslet, it carries $38\%$ and $21\%$, and for the Yukawa potential and the Brinkmanlet with $\lambda/(2\pi)=10$ only $10\%$ and $7\%$. Toward the cutoff, the mollifier dominates the kernel factor in \eqref{eq:shells2}, and $S_k$ decreases toward machine precision (Figure~\ref{fig:kernels}, right).

Together with the floor term $E_{\mathrm{floor}}$ and the cutoff term $E_{\mathrm{cut}}$ of Theorem~\ref{prop:weighted}, the shell weights predict how much oversampling gains for each combination of kernel and window function:
\begin{itemize}[leftmargin=*,itemsep=1pt]
\item For the Laplace potential and the Stokeslet, the floor matters most, and the small weights near the cutoff make $E_{\mathrm{cut}}$ smaller than for the other kernels at $\sigma=1$. With a floor, the error is then close to the floor, and oversampling gains little unless the window shape is widened to lower it.
\item The stresslet and the screened kernels put more weight at higher modes, so $E_{\mathrm{cut}}$ is larger at $\sigma=1$, the floor matters less, and oversampling gains more.
\item For floor-free window functions, only the cutoff aliasing remains, so oversampling reduces the error for all kernels.
\end{itemize}

\section{Window functions}
\label{sec:windows}

Let $\varphi_1$ be the one-dimensional window function in \eqref{eq:eta_1d}, with a shape parameter that sets the width of its transform. Its alias coefficients factor as
\begin{equation}\label{eq:eta_factor}
\begin{gathered}
 \eta_r(k;\sigma)=\big(1-\Delta(k)\big)\,\eta^t_r(k;\sigma),\\
 \eta^t_r(k;\sigma):=\frac{\hat\varphi_{1,t}\big(\pi P(k/m_o+r)\big)}{\hat\varphi_{1,t}(\pi Pk/m_o)},\qquad
 \Delta(k):=1-\frac{\hat\varphi_{1,t}(\pi Pk/m_o)}{\hat\varphi_1(\pi Pk/m_o)}.
\end{gathered}
\end{equation}
Here, the \emph{scaling error} $\Delta(k)$ arises when the deconvolution in \eqref{eq:algorithm} divides by the square of the transform of the untruncated profile. It vanishes for exact window functions. The alias coefficients $\eta^t_r$ are those of the truncated window function. With $A^t_k:=\sum_{r\ne0}\eta^t_r(k;\sigma)^2$, which equals $A_k$ of Section~\ref{sec:bounds} for exact window functions, the lowest-order terms of \eqref{eq:mode_error_lemma} in $\Delta(k)$ and $A^t_k$ give
\begin{equation}\label{eq:mode_error_parts}
 \mathcal E_\varphi(\bk;\sigma)\approx4\Big(\sum_{j=1}^3\Delta(k_j)\Big)^2+2\sum_{j=1}^3A^t_{k_j},
\end{equation}
and the low-mode floor is
\begin{equation}\label{eq:floor_parts}
 \mathcal E_\varphi(\bm0)\approx36\,\Delta(0)^2+6A^t_0.
\end{equation}
If $\hat\varphi_1$ is concentrated in the band $[-c,c]$, the nearest aliases of all retained modes lie outside it if
\begin{equation}\label{eq:band_condition}
 c\le\pi P\Big(1-\frac1{2\sigma}\Big),
\end{equation}
and then the floor and the cutoff aliasing are both set by the decay of $\hat\varphi_1$ outside the band. This is the standard choice of window-based NUFFTs \cite{barnettAliasingError$expbeta2021,barnettParallelNonuniformFast2019a}. A wider band lowers the floor if $\hat\varphi_1$ decays faster outside it.

Once $c$ exceeds \eqref{eq:band_condition}, however, the nearest aliases of the outermost modes enter the band, and the cutoff term grows. Since the weights near the cutoff are small (Figure~\ref{fig:kernels}), the shape that minimizes the aliasing error lies above the bound \eqref{eq:band_condition}. We call it the \emph{optimized window shape}. As an approximation, $E_{\mathrm{alias}}^2\approx\mathcal E_\varphi(\bm0)+E_{\mathrm{cut}}^2$, since the aliases at the floor level reach all retained modes. Oversampling, in turn, reduces the cutoff term at fixed $c$ and, through \eqref{eq:band_condition}, permits a larger $c$.
\subsection{Gaussian window functions}
\label{sec:gaussian_window}

\begin{figure}[!tb]
\centering
\includegraphics{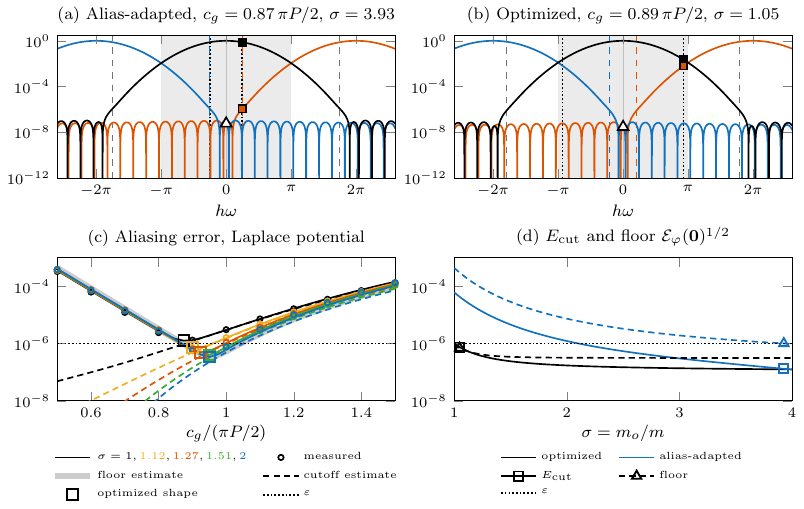}
\caption{Gaussian window function with $P=10$, Laplace potential, Gaussian split and $m$ for the tolerance $\varepsilon=10^{-6}$. (a,b) Transforms of the truncated Gaussian (black) and their nearest aliases on the coarsest grid on which the shape meets $\varepsilon$ (d), for (a) the alias-adapted shape and (b) the shape that minimizes $E_{\mathrm{alias}}$. The axes and markers are as in Figure~\ref{fig:band}. Dashed lines: the band edges $\pm4c_g/P$, where the Gaussian part reaches the level $e^{-c_g}$ of the endpoint jump, of the transform (gray) and the aliases (blue, red). The scaling error \eqref{eq:gauss_delta} is not shown. (c) $E_{\mathrm{alias}}$ (lines) and measured errors (circles) against the shape for $\sigma=1$, $1.12$, $1.27$, $1.51$, and $2$, with the floor and cutoff terms of \eqref{eq:gauss_estimate} (gray band, dashed) and the optimized shapes (squares). (d) $E_{\mathrm{cut}}$ (solid) and the floor $\mathcal E_\varphi(\bm0)^{1/2}$ (dashed) against $\sigma$ for the shapes of (a,b), with the smallest $\sigma$ that meets $\varepsilon$ (squares, triangles).}
\label{fig:gauss}
\end{figure}

We define the Gaussian window function
\begin{equation}\label{eq:gauss_window}
 \varphi_1(x):=e^{-c_gx^2},\qquad\hat\varphi_1(\omega)=\sqrt{\pi/c_g}\,e^{-\omega^2/(4c_g)},
\end{equation}
with window shape $c_g$, to be truncated to $|x|\le1$ for spreading and interpolation. However, the deconvolution in \eqref{eq:algorithm} typically uses the transform of the untruncated Gaussian, as in spectral Ewald methods \cite[Section~5.4]{baggeFastEwaldSummation2023}. In \eqref{eq:eta_factor}, the aliasing is therefore that of the truncated window function, whose transform $\hat\varphi_{1,t}(\omega)=\int_{-1}^1e^{-c_gx^2}\cos(\omega x)\,dx$ is shown in Figure~\ref{fig:gauss}a,b. The scaling error at $k=0$ is
\begin{equation}\label{eq:gauss_delta}
 \Delta(0)=\erfc(\sqrt{c_g}),
\end{equation}
which is the fraction of the integral of $e^{-c_gx^2}$ that lies outside $[-1,1]$. Truncation changes the transform $\hat\varphi_1$ by at most $\erfc(\sqrt{c_g})\approx e^{-c_g}/\sqrt{\pi c_g}$ relative to $\hat\varphi_1(0)$. The alias coefficients of the truncated window function are therefore close to those of the untruncated one when $e^{-c_g}\ll e^{-\pi^2P^2/(4c_g)}$, that is, for $c_g$ above $\pi P/2$, where the two exponents are equal \cite{steidlNoteFastFourier1998,lindboSpectralAccuracyFast2011},
\begin{equation}\label{eq:gauss_alias_exact}
 \eta^t_r(k;\sigma)\approx\exp\!\Big(-\frac{\pi^2P^2}{4c_g}\Big(r^2+\frac{2rk}{m_o}\Big)\Big),\qquad r\in\Z,\quad m_o=\sigma m.
\end{equation}
For smaller $c_g$, as in Figure~\ref{fig:gauss}a, they are set by the endpoint jump $e^{-c_g}$ of the truncated window function, whose leading term vanishes at the aliases of $k=0$ for integer $P$.

By \eqref{eq:gauss_alias_exact}, the nearest-alias coefficients of the outermost modes decrease as the grid is refined, but the low-mode floor \eqref{eq:floor_parts} does not. The approximation $E_{\mathrm{alias}}^2\approx\mathcal E_\varphi(\bm0)+E_{\mathrm{cut}}^2$ then has
\begin{equation}\label{eq:gauss_estimate}
\begin{aligned}
 \mathcal E_\varphi(\bm0)&\approx36\erfc(\sqrt{c_g})^2+12\,e^{-\pi^2P^2/(2c_g)},\\
 E_{\mathrm{cut}}^2&\approx6\sum_{0<|k|\le K_{\max}}W_k\,e^{-\pi^2P^2(1-2|k|/m_o)/(2c_g)}.
\end{aligned}
\end{equation}
Here, the floor consists of the scaling error and the aliasing of the truncated window function, the gray band in Figure~\ref{fig:gauss}c. Up to constants, these are the squares of the two terms of the estimate of Lindbo and Tornberg \cite[Theorem~3.1]{lindboSpectralAccuracyFast2011}. Lindbo and Tornberg use the shape parameter $\sqrt{2c_g}$ and call the scaling error the truncation error. The scaling error $\erfc(\sqrt{c_g})$ decreases with $c_g$, whereas the aliasing of the truncated window function, $e^{-\pi^2P^2/(4c_g)}$, grows by \eqref{eq:gauss_alias_exact}. The floor is therefore smallest near $c_g=\pi P/2$, where both decay like $e^{-\pi P/2}$ (Figure~\ref{fig:gauss}c). Since the floor does not depend on $\sigma$, oversampling lowers only the cutoff term, and once it is below the floor, only a larger support size lowers the error.

The optimized window shape therefore grows with $\sigma$, for the Laplace potential in Figure~\ref{fig:gauss}c from $0.875\,\pi P/2$ at $\sigma=1$ to $0.95\,\pi P/2$ at $\sigma=2$. The fixed choice $c_g=0.91\pi P/2$ \cite{shamshirgarFastEwaldSummation2021} thus does not always give the smallest support size, but it is a reasonable single choice. The alias-adapted choice $c_g=\frac{\pi P}{2}\big(1-\frac1{2\sigma}\big)$ of window-based NUFFTs \cite[eq.~(3.9)]{steidlNoteFastFourier1998}---where all retained modes count equally---is the band condition \eqref{eq:band_condition} with $c=2c_g$. At the band edge $\omega=2c_g$, the Gaussian part of $\hat\varphi_{1,t}$ reaches the level $e^{-c_g}$ of its endpoint jump. Since the alias-adapted choice ignores that the mode weights $w_\gamma$ are small near the cutoff, it is poorly suited for Ewald summation (Section~\ref{sec:cost}). The optimized shape is wider, and at both shapes, the scaling error dominates the floor (Figure~\ref{fig:gauss}a,b).

Deconvolving with $\hat\varphi_{1,t}$ would remove the scaling error \cite[Example~5]{nestlerAutomatedParameterTuning2016}, so that $\Delta\equiv0$ in \eqref{eq:eta_factor}, and the floor in \eqref{eq:gauss_estimate} instead becomes
\begin{equation}\label{eq:gauss_estimate_t}
 \mathcal E_\varphi(\bm0)\approx12\,e^{-\pi^2P^2/(2c_g)}+12\Big(\frac{4c_g\sqrt{c_g/\pi}}{4c_g^2+\pi^2P^2}\Big)^2e^{-2c_g},
\end{equation}
with $E_{\mathrm{cut}}$ unchanged. The second term comes from the endpoint jump $e^{-c_g}$ of the truncated window function. This endpoint term has the exponent of the scaling error and is about twelve times smaller than the scaling term $36\erfc(\sqrt{c_g})^2$ of \eqref{eq:gauss_estimate} at $c_g=\pi P/2$. At the shapes of Figure~\ref{fig:gauss}a,b, this lowers $\mathcal E_\varphi(\bm0)^{1/2}$ by a factor of four to five, which in our tests reduces the smallest support size by at most one. Unlike that of the untruncated Gaussian, the transform $\hat\varphi_{1,t}$ has no closed form, but it is easily computed numerically.

\subsection{PSWF window functions}
\label{sec:pswf}

\begin{figure}[!tb]
\centering
\includegraphics{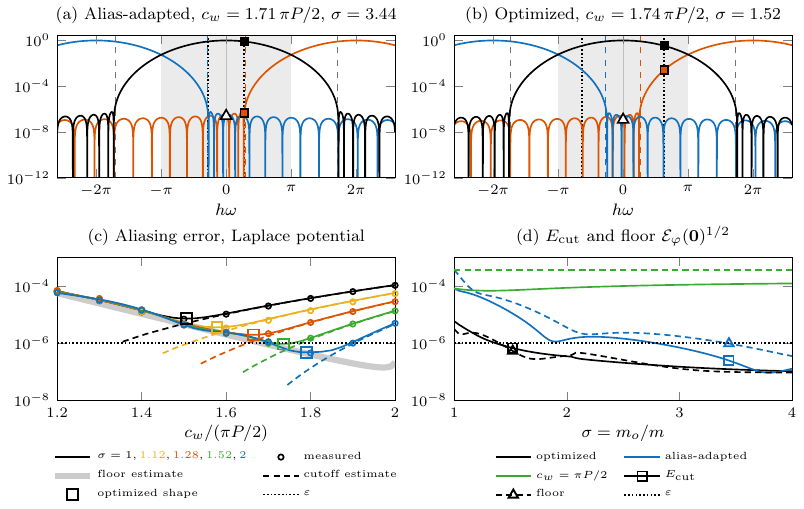}
\caption{PSWF window function with $P=6$, Laplace potential, PSWF split and $m$ for the tolerance $\varepsilon=10^{-6}$. (a,b) Transforms (black) and their nearest aliases on the coarsest grid on which the shape meets $\varepsilon$ (d), with (a) the alias-adapted shape \eqref{eq:alias_adapted}, which meets \eqref{eq:band_condition} with equality, and (b) the optimized shape, with the axes and markers of Figure~\ref{fig:band}. Dashed lines mark the band edges $\pm2c_w/P$ of the transform (gray) and the corresponding inner band edges of the aliases (blue, red). (c) Aliasing error against the shape, as in Figure~\ref{fig:gauss}c with $\sigma=1$, $1.12$, $1.28$, $1.52$, and $2$, and the floor and cutoff terms of \eqref{eq:pswf_estimate}. (d) As in Figure~\ref{fig:gauss}d, also for the fixed shape $c_w=\pi P/2$, which does not reach $\varepsilon$.}
\label{fig:pswf}
\end{figure}

The PSWF window function is defined by \cite{liangAcceleratingMolecularDynamics2026,bostromFastEwaldSummation2026}
\begin{equation}\label{eq:pswf_window}
 \varphi_1(x):=\psi_{c_w}(x)\,\mathbf 1_{|x|\le1},\qquad\hat\varphi_1(\omega)=\lambda_0\,\psi_{c_w}(\omega/c_w).
\end{equation}
It is exact, $\varphi_t=\varphi$. Here $c_w$ is the window shape and $\lambda_0=\lambda_0(c_w)$ is an eigenvalue that can be computed \cite[Lemma~2]{bostromFastEwaldSummation2026}. The transform $\hat\varphi_1$ is concentrated in the band $[-c_w,c_w]$, so $c=c_w$ in \eqref{eq:band_condition}. Outside it, the endpoint estimate $|\psi_{c_w}(s)|\le\psi_{c_w}(1)/|s|$ for $|s|\ge1$ and $c_w\ge\sqrt3$ \cite[Lemma~4]{bostromFastEwaldSummation2026} holds, where $\psi_{c_w}(1)\approx2\sqrt{\pi c_w}\,e^{-c_w}$ \cite{slepianAsymptoticExpansionsProlate1965}. The aliases at $k=0$, $\eta_{\pm1}(0)=\psi_{c_w}(\pi P/c_w)$, lie outside the band, so the low-mode floor satisfies
\begin{equation}\label{eq:pswf_floor}
 \mathcal E_\varphi(\bm0)^{1/2}\approx\sqrt{12}\,\big|\psi_{c_w}(\pi P/c_w)\big|\le\frac{\sqrt{12}\,c_w}{\pi P}\,\psi_{c_w}(1).
\end{equation}
Since $\psi_{c_w}$ oscillates outside the band, the floor oscillates with $c_w$, but its upper bound in \eqref{eq:pswf_floor} decreases with $c_w$ (Figure~\ref{fig:pswf}c). In contrast, the floor of the Gaussian window function grows again above $c_g=\pi P/2$ (Figure~\ref{fig:gauss}c). With $c_w=\pi P/2$, the nearest aliases of all retained modes lie outside the band already at $\sigma=1$, so oversampling leaves the error almost unchanged (Figure~\ref{fig:band}), whereas the band condition \eqref{eq:band_condition} gives the \emph{alias-adapted} shape
\begin{equation}\label{eq:alias_adapted}
 c_w=\pi P\left(1-\frac1{2\sigma}\right),
\end{equation}
which equals $\pi P/2$ without oversampling and $1.71\,\pi P/2$ at $\sigma=3.44$ (Figure~\ref{fig:pswf}a). It is the shape parameter of \cite[eq.~(8)]{barnettAliasingError$expbeta2021} with safety factor one.

For the PSWF window function, we may choose the shape by minimizing $E_{\mathrm w}$ in \eqref{eq:Ew}. The location of the minimum can be understood from the balance of the cutoff term, which grows with $c_w$ once the nearest aliases of the outermost modes enter the band, and the approximate floor level $\mathcal E_\varphi(\bm0)$, which decreases with $c_w$. Both terms have closed-form approximations from the large-$c_w$ asymptotics of $\psi_{c_w}$ \cite{slepianAsymptoticExpansionsProlate1965}, normalized by $\psi_{c_w}(0)=1$. They hold for large $c_w$ away from the zeros and from the band edge $|s|=1$. Inside the band,
\begin{equation}\label{eq:psi_inside}
 \psi_{c_w}(s)\approx\frac{\sqrt2\,e^{-c_w(1-\vartheta(s))}}{\sqrt{\vartheta(s)\,(1+\vartheta(s))}},\qquad\vartheta(s):=\sqrt{1-s^2},\quad|s|<1,
\end{equation}
and outside, $\psi_{c_w}$ oscillates, and its mean square over a period of the oscillation, denoted by the bar, is
\begin{equation}\label{eq:psi_outside}
 \overline{\psi_{c_w}(s)^2}\approx\frac{4\,e^{-2c_w}}{|s|\sqrt{s^2-1}},\qquad|s|>1.
\end{equation}
With $s_0:=\pi P|k|/(m_oc_w)$ and $s_1:=\pi P(1-|k|/m_o)/c_w$, the approximation $E_{\mathrm{alias}}^2\approx\mathcal E_\varphi(\bm0)+E_{\mathrm{cut}}^2$ has
\begin{equation}\label{eq:pswf_estimate}
\begin{aligned}
 \mathcal E_\varphi(\bm0)&\approx\frac{48\,\tau^2e^{-2c_w}}{\sqrt{1-\tau^2}},\qquad\tau:=\frac{c_w}{\pi P},\\
 E_{\mathrm{cut}}^2&\approx6\sum_{\substack{0<|k|\le K_{\max}\\ s_1<1}}W_k\,\frac{\vartheta(s_0)(1+\vartheta(s_0))}{\vartheta(s_1)(1+\vartheta(s_1))}\,e^{-2c_w(\vartheta(s_0)-\vartheta(s_1))}.
\end{aligned}
\end{equation}
The floor contains the aliases $r=\pm1$, and the cutoff term the modes whose nearest alias lies inside the band. Setting the two approximations equal gives a \emph{knee} at which $E_{\mathrm{cut}}^2=\mathcal E_\varphi(\bm0)$, between the alias-adapted shape \eqref{eq:alias_adapted} and $c_w=\pi P$ (Figure~\ref{fig:pswf}c). The cutoff approximation holds away from $s_1=1$, where an alias crosses the band edge, and the floor approximation away from $c_w=\pi P$, where it becomes singular. The knee explains where the minimum lies. Since the minimum itself is cheap to compute, we take as the optimized window shape the one that minimizes $E_{\mathrm w}$, found by a coarse scan of $c_w/(\pi P)\in[0.5,1]$ and a golden-section search \cite{kieferSequentialMinimaxSearch1953} around the best point.

Figure~\ref{fig:pswf}c shows $E_{\mathrm{alias}}$ against the shape for the Laplace potential with $P=6$, the smallest support size that meets $\varepsilon=10^{-6}$ at $\sigma=2$. For small $c_w$, the errors follow the floor approximation, independently of $\sigma$. Once the nearest aliases of the outermost modes enter the band, at $c_w=\pi P(1-K_{\max}/m_o)$ close to the alias-adapted shape, the errors follow the cutoff approximation. Oversampling thus moves the minimum to wider bands and lowers it, here by a factor of $15$ from $\sigma=1$ to $\sigma=2$, to below $\varepsilon$. On all grids, the floor of the alias-adapted shape exceeds its cutoff term, whereas the optimized shape has a lower floor and keeps the two terms within a factor of $2.1$ of each other (Figure~\ref{fig:pswf}d).

The small weights near the cutoff allow a wider window band that contains the nearest aliases of the outermost modes (Figure~\ref{fig:pswf}b). Since the weights depend on the kernel, the split, and $m$, the optimized window shape is computed for each of them and for each support size and grid. It exceeds the alias-adapted one \eqref{eq:alias_adapted}, which grows with $\sigma$, so the floor \eqref{eq:pswf_floor} decays faster in $P$ with oversampling.

\subsection{Floor-free window functions}
\label{sec:floorfree_windows}

\begin{figure}[!tb]
\centering
\includegraphics{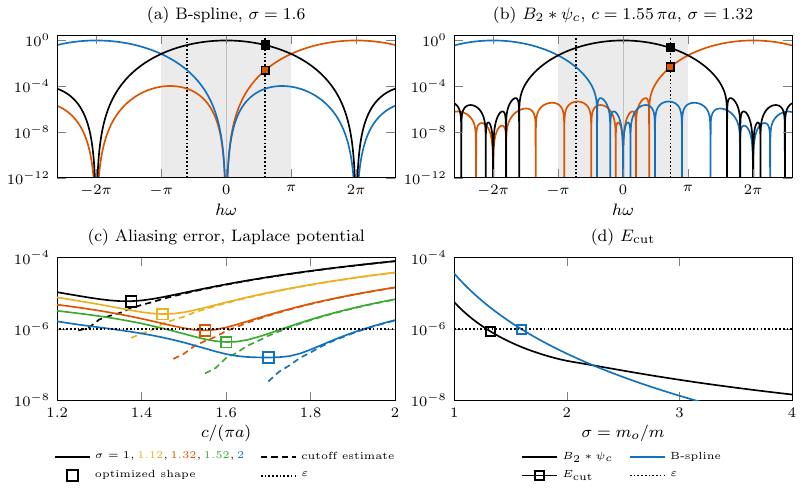}
\caption{Floor-free window functions with $P=6$, Laplace potential, PSWF split and $m$ for the tolerance $\varepsilon=10^{-6}$. (a,b) Transforms (black) and their nearest aliases on the coarsest grid on which the window function meets $\varepsilon$ (d), for (a) the B-spline and (b) $B_2*\psi_c(\cdot/a)$, $a=(P-2)/2$, with the optimized shape. The axes and markers are as in Figure~\ref{fig:band}, and the aliases vanish at zero. (c) Aliasing error of $B_2*\psi_c(\cdot/a)$ against the shape, as in Figure~\ref{fig:gauss}c without measurements, with $\sigma=1$, $1.12$, $1.32$, $1.52$, and $2$. Dashed lines: the cutoff term of \eqref{eq:pswf_estimate} with the support $2a$ in place of $P$, shown where it exceeds a tenth of $E_{\mathrm{alias}}$. (d) $E_{\mathrm{cut}}$ as in Figure~\ref{fig:gauss}d for the shapes of (a,b).}
\label{fig:floorfree}
\end{figure}

By Section~\ref{sec:sigma}, a window function is floor-free if and only if the sum of its translates by integer multiples of the grid spacing is constant. B-splines have this partition-of-unity property and are the simplest floor-free window functions. The B-spline window function is given by
\begin{equation}\label{eq:bspline_window}
 \varphi_1(x):=B_P(Px/2),\qquad\hat\varphi_1(\omega)=\frac2P\Big(\frac{\sin(\omega/P)}{\omega/P}\Big)^P,
\end{equation}
where $B_1:=\mathbf 1_{[-1/2,1/2]}$ and $B_P:=B_{P-1}*B_1$ is the centered cardinal B-spline of order $P$ in grid units. Its alias coefficients $|\eta_r(k;\sigma)|=|k/(k+rm_o)|^P$, $r\ne0$, are classical in NUFFT analysis \cite{steidlNoteFastFourier1998,nestlerAutomatedParameterTuning2016} (Figure~\ref{fig:floorfree}a). Near $\sigma=1$, the error is dominated by the cutoff term
\begin{equation}\label{eq:bspline_cut}
 E_{\mathrm{cut}}^2=6\sum_{0<|k|\le K_{\max}}W_k\Big(\frac{|k|}{m_o-|k|}\Big)^{2P}.
\end{equation}
Its outermost term is $((m-1)/(m+1))^{2P}$ at $\sigma=1$, which is about $e^{-4P/m}$ and thus close to one for $P\ll m$, and about $(2\sigma-1)^{-2P}$ with oversampling, in line with the uniform bound $(2\sigma-1)^{-P}$ on the alias coefficients of the retained modes \mbox{\cite[Theorem~4.2]{steidlNoteFastFourier1998}}. Without oversampling, B-splines therefore rely on the plane weights $W_k$, which for the Laplace potential lie at the low modes and are damped by the mollifier near the cutoff (Section~\ref{sec:weights}). For $P=6$ and the Laplace potential, $E_{\mathrm{cut}}$ decreases from $3.6\cdot10^{-5}$ at $\sigma=1$ to $\varepsilon=10^{-6}$ at $\sigma=1.6$ (Figure~\ref{fig:floorfree}a,d).

Since the B-spline window function has no shape parameter, only a larger $P$ reduces its error at $\sigma=1$. With oversampling, the grid takes this role, so B-splines gain more from oversampling than Gaussian and PSWF window functions. The accuracy of B-spline window functions is therefore tied to the grid, as noted by Lindbo and Tornberg \cite{lindboSpectralAccuracyFast2011}.

Jiang et al.\ showed, for electrostatics, that every twice continuously differentiable window function of support size $P$ that conserves charge and dipole has the form $B_2*g$, with $g$ even and continuous. Charge conservation means that the translates sum to one, so these window functions are floor-free. They optimized $g$ for the error of analytically differentiated forces of the Coulomb interaction in the limit of large boxes \mbox{\cite[Proposition~4.5, Sections~4.3--4.4]{jiangKernelDesignParticle2026}}. We consider the general form
\begin{equation}\label{eq:floorfree_window}
 \varphi_1(x)=(B_q*g)(Px/2),\qquad\hat\varphi_1(\pi Pt)=\frac2P\Big(\frac{\sin(\pi t)}{\pi t}\Big)^q\,\hat g(2\pi t),
\end{equation}
with $q\ge1$ and $g$ even, integrable, and supported in $[-a,a]$, $a:=(P-q)/2$, in grid units. The B-spline is the case $q=P$ with $g$ the Dirac delta, and Figure~\ref{fig:floorfree}b shows $B_2*g$ with $g=\psi_c(\cdot/a)$.

Jiang et al.\ give the rate of the force error under grid refinement for the Coulomb interaction and note that charge conservation suffices for the error of the potential to vanish \cite[Section~4.2]{jiangKernelDesignParticle2026}. The following theorem gives the rate of the potential error for all kernels, with an explicit constant determined by the weights of the retained modes. It shows that, at a fixed retained band, the aliasing error of these window functions decays like $h^q$ as the grid is refined. The kernel enters only through the moment $\sum_kW_kk^{2q}$, so the error is smaller for kernels whose weights lie at the low modes.

\begin{theorem}[Floor-free window functions]\label{thm:floorfree}
Let $\varphi_1$ be as in \eqref{eq:floorfree_window} with $q\ge1$, $\hat g(2\pi t)\ne0$ for $|t|\le1/2$, and $g$ independent of $m_o$, let the weights be as in Theorem~\ref{prop:weighted}, and let $C_{g,q}>0$ in \eqref{eq:floorfree_rate}. Then $A_0=0$, so that $E_{\mathrm{floor}}=0$ in \eqref{eq:weighted_alias}, and, as $m_o\to\infty$ at fixed $m$,
\begin{equation}\label{eq:floorfree_rate}
 E_{\mathrm{alias}}^2=6\,C_{g,q}\,m_o^{-2q}\sum_{k=-K_{\max}}^{K_{\max}}W_kk^{2q}\,\big(1+\mathcal O(m_o^{-1})\big),\qquad C_{g,q}:=\sum_{r\ne0}\frac{\hat g(2\pi r)^2}{r^{2q}\,\hat g(0)^2}.
\end{equation}
\end{theorem}
\begin{proof}
With $t:=k/m_o$ and $\sin^2(\pi(t+r))=\sin^2(\pi t)$, \eqref{eq:floorfree_window} gives $\eta_r(k;\sigma)^2=(t/(t+r))^{2q}\,\hat g(2\pi(t+r))^2/\hat g(2\pi t)^2$. The right-hand side vanishes at $t=0$, so $A_0=0$. Since $g$ is integrable with compact support, $\hat g$ and $\hat g'$ are bounded, so $A_k=C_{g,q}t^{2q}(1+\mathcal O(t))$ uniformly in $|t|\le K_{\max}/m_o$, and inserting $A_k$ in \eqref{eq:Ew} gives \eqref{eq:floorfree_rate} for $E_{\mathrm w}^2$. Since $A^*\to0$, the bounds of Theorem~\ref{prop:weighted} give $E_{\mathrm{alias}}^2=E_{\mathrm w}^2(1+\mathcal O(A^*))$, and thus \eqref{eq:floorfree_rate} for $E_{\mathrm{alias}}^2$.
\end{proof}

By Theorem~\ref{thm:floorfree}, the error of the potential decays like $h^q$, for $q\ge2$ one order faster than the error of forces computed by analytic differentiation, which interpolate with the gradient of the window function and decay like $h^{q-1}$ \cite[Proposition~4.3]{jiangKernelDesignParticle2026}.

We modify the construction of \cite{jiangKernelDesignParticle2026} for the potential error. On each grid, $g$ is expanded as
\begin{equation}\label{eq:g_expansion}
 g(x)=\sum_{j=0}^{J-1}b_j\,\psi_{2j}^{c_b}(x/a)+b_{\mathrm J}g_{\mathrm J}(x),\qquad|x|\le a,
\end{equation}
where $J=64$, the $\psi_{2j}^{c_b}$ are the even PSWFs with bandlimit $c_b:=1.6\pi a$, and $g_{\mathrm J}$ is the JLL function for the same support size and tolerance. Including $g_{\mathrm J}$ lets the optimization start from it and improve on it. When it is unavailable, the last term can be omitted. The coefficients $\bm b:=(b_0,\dots,b_{J-1},b_{\mathrm J})$ solve
\begin{equation}\label{eq:ff_problem}
 \min_{\bm b}E_{\mathrm w}\quad\text{subject to}\quad\hat\varphi_1(0)=\frac2P,
\end{equation}
with $E_{\mathrm w}$ of \eqref{eq:Ew}, that is, with the weights of the potential of the actual kernel and split on the retained modes of the box. With the denominators of the alias coefficients fixed, $E_{\mathrm w}^2$ is a quadratic form in the $b_j$. Iterated least squares, which updates the denominators, then gives a numerically optimized $g$ in a few seconds per grid. Since $E_{\mathrm w}$ is invariant to the scale of $g$, the constraint only fixes the scale, which makes each least-squares step nontrivial. We call the result the \emph{optimized floor-free window function}.

This procedure differs from \cite{jiangKernelDesignParticle2026}, where the error of analytically differentiated Coulomb forces with the optimized influence function is minimized in the limit of large boxes. There, the additional conditions are $g(\pm a)=0$, $\varphi$ decreasing away from the origin, and $\varphi''$ Lipschitz with the constant of $B_P''$. For forces, the weights behave like $|\bk|^2|\widehat M_{\bk}|^2\sim|\bk|^{-2}$ for the Laplace kernel and are integrable at the origin, so the error has a limit for large boxes. For potentials, such as those of the Laplace kernel and the Stokeslet, $|\widehat M_{\bk}|^2\sim|\bk|^{-4}$ is not integrable at the origin. However large the box is, the six modes with $|\bk|=1$ carry at least about a third of the total weight, and as the box grows, their errors approach the floor $\mathcal E_\varphi(\bm0)$. For floor-free window functions, the large-box limit of the potential error is therefore zero and cannot be used to choose $g$, so we minimize $E_{\mathrm w}$ with the weights of the retained modes, as in \eqref{eq:ff_problem}.

The optimized window functions thus adapt the JLL construction to the error of the potential on the retained modes, with fewer regularity constraints. We use $q=2$, the smallest order for which forces computed by analytic differentiation also converge \cite[Section~4.2]{jiangKernelDesignParticle2026}, and the form of the JLL window functions, so that $g_{\mathrm J}$ can be included in \eqref{eq:g_expansion}. With $g$ optimized, other orders give nearly the same support sizes (Section~\ref{sec:stability_num}).

Figure~\ref{fig:floorfree}c shows $E_{\mathrm{alias}}$ of $B_2*\psi_c(\cdot/a)$ against the shape for the Laplace potential with $P=6$. Since there is no floor (Figure~\ref{fig:floorfree}b,d), the error is the cutoff aliasing alone, and oversampling lowers it at every shape.

\section{Cost model and choice of support size and grid}
\label{sec:cost_model}
\label{sec:selection}
\label{sec:rules}

Once the kernel split and the number $m$ of retained modes per direction are fixed, the tolerance $\varepsilon$ can be met either with a larger support size $P$ on a coarse grid, $m_o\approx m$, or with a smaller $P$ on a finer grid, $m_o=\sigma m$ with $\sigma>1$. The time $T_{\mathrm{SI}}$ of spreading and interpolation grows like $P^3$, while the time $T_F$ of the FFTs grows with $m_o$. We now combine the error prediction $E_{\mathrm{alias}}(P,m_o)$ of Sections~\ref{sec:setting}--\ref{sec:windows} with a model of $T_{\mathrm{SI}}$ and $T_F$ to choose $P$ and $m_o$ together.

We call a grid size \emph{FFT-friendly} if it has no prime factors larger than $5$. For a support size $P$, let $\sigma(P)$ be the smallest $m_o/m$ with $m_o$ FFT-friendly and $E_{\mathrm{alias}}\le\varepsilon$, the coarsest grid on which the support size meets the tolerance. In free space, the FFTs act on the padded grid, which can be chosen FFT-friendly for every $m_o$, so there every $m_o\ge m$ is admissible. For window functions with a shape parameter, such as $c_g$ or $c_w$, the shape is chosen on each grid. For the PSWF window function, the shape minimizes $E_{\mathrm w}$. The truncated Gaussian is not exact, so Theorem~\ref{prop:weighted} does not apply, and its shape minimizes $E_{\mathrm{alias}}$ directly. In both cases, the tolerance is checked with $E_{\mathrm{alias}}$ of Theorem~\ref{thm:relative} at this shape.

Since $E_{\mathrm w}$ costs $\mathcal O(m)$ operations per shape once the plane weights are computed (Section~\ref{sec:bounds}), golden-section search \cite{kieferSequentialMinimaxSearch1953} finds the optimized window shape cheaply. As $E_{\mathrm w}$ is close to $E_{\mathrm{alias}}$ (Section~\ref{sec:bounds}), this shape also nearly minimizes $E_{\mathrm{alias}}$. Scanning the FFT-friendly $m_o$ upward from $m$ thus gives $\sigma(P)$ at a cost that is negligible compared with the FFTs.

When the window functions are evaluated cheaply, typically as piecewise polynomials \cite{barnettParallelNonuniformFast2019a}, the cost of the five steps of \eqref{eq:algorithm} depends only on $n$, $N$, $P$, and $m_o=\sigma m$. In addition to the costs of Section~\ref{sec:intro}, the scaling---which also sets the modes outside $\mathcal I_{\bm m}$ to zero---costs $\mathcal O(m_o^3)$ operations.

Since only the modes in $\mathcal I_{\bm m}$ are used, the FFTs can be pruned along the second and third axes to the grid lines that contain retained modes, which multiplies their operations by $(1+\sigma^{-1}+\sigma^{-2})/3$ \cite{sorensenEfficientComputationDFT1993}\cite[Appendix~A]{pippigParallelThreeDimensionalNonequispaced2013}. For periodic potentials with the targets at the sources---$N=n$, as in our timings---the time is then given up to lower-order terms by the \emph{cost model}
\begin{equation}\label{eq:cost_model}
 T=T_{\mathrm{SI}}+T_F,\qquad T_{\mathrm{SI}}=C_{\mathrm{SI}}\,nP^3,\qquad T_F=m^3\big(s(\sigma)C_F\log m_o+\sigma^3C_0\big),
\end{equation}
where $s(\sigma):=\tfrac13\sigma(1+\sigma+\sigma^2)$, with constants $C_{\mathrm{SI}}$, $C_F$, $C_0$ that depend on the machine and the implementation. We prune the FFTs throughout and compare with unpruned FFTs in Section~\ref{sec:cost}.

Let $P_1$ and $P_\sigma$ be the support sizes at $\sigma=1$ and at $\sigma$, and let $\kappa:=T_{\mathrm{SI}}(1)/T_F(1)$ be the ratio of the time of spreading and interpolation to that of the FFTs and the scaling at $\sigma=1$. Since $\log m_o\ge\log m$ and $\sigma^3\ge s(\sigma)$ in \eqref{eq:cost_model}, $T_F(\sigma)\ge s(\sigma)T_F(1)$. Hence $T(1)/T(\sigma)\le(1+\kappa)/s(\sigma)$, and oversampling can shorten the time only if $s(\sigma)<1+\kappa$. With $T_{\mathrm{SI}}\propto P^3$, the gain is also at most $(1+\kappa^{-1})(P_1/P_\sigma)^3$, about $(P_1/P_\sigma)^3$ when spreading and interpolation dominate. The ratio $\kappa$ grows linearly with $n$ for a given $m$ and support size, so the possible gain grows with the number of particles per grid point. In free space, the FFTs act on the padded grid (Remark~\ref{rem:free}, Section~\ref{sec:stability_num}). For $r_c=0.2L$ and the grids of Section~\ref{sec:numerics}, $\kappa$ is then about $25$ times smaller than for periodic potentials at the same $n$, and the benefit of oversampling shifts toward larger numbers of particles.

At a fixed support size, $T_{\mathrm{SI}}$ does not depend on $\sigma$ and $T_F$ grows with it, so for each $P$ only the coarsest grid $\sigma(P)$ that meets the tolerance is of interest. By \eqref{eq:band_condition}, the support size needed for a fixed band is proportional to $1/(1-1/(2\sigma))$, so grids finer than $\sigma=2$ lower it by at most a further quarter, at more than $s(2)\approx4.7$ times the cost of the FFTs at $\sigma=1$. Motivated by this diminishing return, Algorithm~\ref{alg:choice} chooses $P$ and $m_o$ on grids with $\sigma\le2$, a practical search range for the window functions studied here.
\begin{algorithm}[tb]
\caption{Choice of support size and grid}
\label{alg:choice}
\begin{algorithmic}[1]
\Require kernel split with $m$, tolerance $\varepsilon$, window function with a rule for its shape, such as the shape that minimizes $E_{\mathrm w}$ from \eqref{eq:Ew}, error $E_{\mathrm{alias}}(P,m_o)$ from \eqref{eq:Ealias}, time $T(P,m_o)$ from \eqref{eq:cost_model}
\Ensure support size $P$ and grid size $m_o$
\Precompute fit the constants $C_{\mathrm{SI}}$, $C_F$, $C_0$ of $T$ to measured times, once per machine
\State Let $m_1$ be the smallest FFT-friendly size with $m_1\ge m$, in free space $m_1=m$, and $P_1$ the smallest support size with $E_{\mathrm{alias}}(P_1,m_1)\le\varepsilon$.
\State For $P=P_1-1,P_1-2,\dots$, find the smallest FFT-friendly size $m_P\in[m_1,2m]$ with $E_{\mathrm{alias}}(P,m_P)\le\varepsilon$, as long as one exists.
\State Return the candidate $(P,m_P)$ with the smallest $T(P,m_P)$.
\end{algorithmic}
\end{algorithm}
The algorithm depends on the constants only through the ratios $C_{\mathrm{SI}}/C_F$ and $C_0/C_F$, which are fitted by least squares to a few timings made on the machine and with the implementation that will be used (Section~\ref{sec:stability_num}). The model time need not decrease monotonically as the support size decreases, in particular in free space, where the padded grid grows in steps. The algorithm therefore compares all candidates.

The mollifier, its parameters, and $m$ are inputs to the algorithm and can be taken from existing parameter selections \cite{bostromFastEwaldSummation2026,bostromAcceleratingBrinkmanFlow2026}, which can be made without oversampling, that is, on the grid $m_o=m$.

\begin{figure}[tb]
\centering
\includegraphics{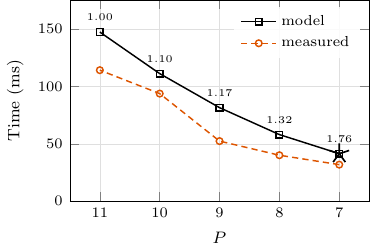}
\caption{Cost model \eqref{eq:cost_model} and measured time for the candidates $(P,\sigma(P))$ of Algorithm~\ref{alg:choice} and the conventional choice $P=11$ on $m_o=m$. Periodic Stokeslet at $\varepsilon=10^{-9}$ and $n=10^5$ with the PSWF mollifier ($m=41$) and $B_2*g$. The numbers above the marks give $\sigma(P)$, and the star marks the choice of the algorithm.}
\label{fig:decision}
\end{figure}

Figure~\ref{fig:decision} shows the candidates of Algorithm~\ref{alg:choice} and its choice for the periodic Stokeslet at $\varepsilon=10^{-9}$ and $n=10^5$ with the optimized floor-free window function $B_2*g$ (Section~\ref{sec:floorfree_windows}). The measured times are those of Section~\ref{sec:numerics}. The model overestimates the measured times but orders the candidates correctly, and its choice, $P=7$ with $\sigma=1.76$, is also the fastest measured.

\section{Error pollution}
\label{sec:pollution}

\begin{figure}[!tb]
\centering
\includegraphics{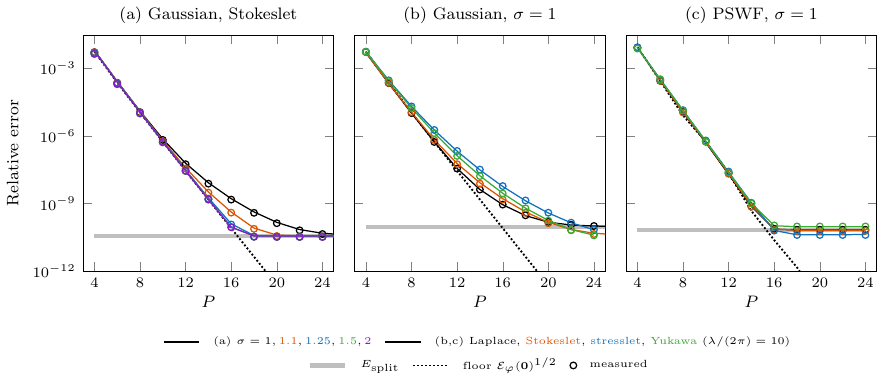}
\caption{Error pollution. For each kernel, $m$ is the smallest with $E_{\mathrm{split}}\le10^{-10}$ (gray lines). (a) Gaussian window function with $c_g=0.91\pi P/2$ and the Gaussian mollifier with $\xi=22.21$ for the Stokeslet, $m=69$, and five $\sigma$. (b) The same at $\sigma=1$ for the Laplace potential, the Stokeslet, the stresslet, and the Yukawa potential with $\lambda/(2\pi)=10$, $m=63$, $69$, $73$, and $69$. (c) As (b) for the PSWF window function and the PSWF mollifier, $m=37$, $43$, $47$, and $41$, with the shape $c_w=\pi P(1-K_{\max}/m_o)\approx\pi P/2$, close to the alias-adapted shape \eqref{eq:alias_adapted}. Lines: the estimate $(E_{\mathrm{split}}^2+E_{\mathrm{alias}}^2)^{1/2}$, in (a) with $E_{\mathrm{alias}}$ approximated by \eqref{eq:gauss_estimate}; circles: the measured relative error at $1000$ targets from $2000$ random sources; dotted: the floor $\mathcal E_\varphi(\bm0)^{1/2}$, in (a,b) approximately $2e^{-\pi P\sqrt{0.91}/2}$ \cite{shamshirgarFastEwaldSummation2021}.}
\label{fig:pollution}
\end{figure}

Without oversampling, the grid size $m_o=m$ and the support size $P$ are often chosen from separate estimates of the Fourier truncation error and of the spreading and interpolation error. The error can then exceed the sum of the estimates and decrease with $P$ more slowly than the estimate of the spreading and interpolation error predicts (Figure~\ref{fig:pollution}a, $\sigma=1$). Shamshirgar et al.\ observed this for the Gaussian and Kaiser--Bessel window functions, called it \emph{error pollution}, and compensated by enlarging $P$ and $m_o=m$ \cite[Section~V.B]{shamshirgarFastEwaldSummation2021}.

We define the error pollution as the cutoff term $E_{\mathrm{cut}}$, with $E_{\mathrm{cut}}^2=6\sum_{0<|k|\le K_{\max}}W_k\eta_{-1}(|k|;\sigma)^2$ in \eqref{eq:floor_cut}. Theorem~\ref{prop:weighted} assumes exact window functions. For truncated ones, such as the Gaussian, the scaling error of the deconvolution adds to the floor \eqref{eq:gauss_estimate}, and the cutoff term keeps its form.

We first illustrate the pollution for the Gaussian window function with the Gaussian mollifier, as in early spectral Ewald methods \cite{lindboSpectrallyAccurateFast2010,lindboSpectralAccuracyFast2011}. In this simple case, both the estimate of the spreading and interpolation error and the mode errors \eqref{eq:gauss_estimate} are explicit. Lindbo and Tornberg estimate the aliasing error by $e^{-\pi^2P^2/(4c_g)}+\erfc(\sqrt{c_g})$ up to constants \cite[Theorem~3.1]{lindboSpectralAccuracyFast2011}. As noted in Section~\ref{sec:gaussian_window}, its two terms are the square roots of the two parts of the low-mode floor $\mathcal E_\varphi(\bm0)$ in \eqref{eq:gauss_estimate}. Balancing the two terms gives $c_g\approx\pi P/2$. Shamshirgar et al.\ take $c_g=0.91\pi P/2$, slightly below, simplify the estimate to $2e^{-\pi P\sqrt{0.91}/2}$, and call it the approximation error estimate \cite{shamshirgarFastEwaldSummation2021}.

Neither the approximation error estimate nor the estimate of the Fourier truncation error $E_{\mathrm{split}}$ contains the error pollution. The estimate $2e^{-\pi P\sqrt{0.91}/2}$ gives the floor, and the Fourier truncation error $E_{\mathrm{split}}^2=\sum_{\bk\notin\mathcal I_{\bm m}}w_\gamma(\bk)$ in \eqref{eq:Esplit} comes from the modes beyond the cutoff, which are not retained. Given $\xi$, spectral Ewald methods choose $m$ from the estimate of this error by Kolafa and Perram \cite{kolafaCutoffErrorsEwald1992}, so that $E_{\mathrm{split}}$ is at the level of the tolerance \cite[Section~VI]{shamshirgarFastEwaldSummation2021}. The pollution instead comes from the retained modes just inside the cutoff, whose nearest aliases lie just beyond it (Figure~\ref{fig:band}, circles). With $c_g=0.91\pi P/2$ at $\sigma=1$, the factor of the outermost mode in the cutoff term of \eqref{eq:gauss_estimate} is $\eta_{-1}(K_{\max};1)^2\approx e^{-\pi P/(0.91m)}$, which is close to one for $P\ll m$ and decreases only slowly with $P$.

The pollution is visible only when the cutoff term exceeds the floor. The error then exceeds the estimate from the floor, and the cutoff term must be damped by oversampling or a larger support size. If the cutoff term is at or below the floor, there is neither visible pollution nor a need to compensate for it. This is the case for the PSWF window function at $\sigma=1$ with $c_w$ close to $\pi P/2$, as in the parameter selection of \cite{bostromFastEwaldSummation2026} (Figure~\ref{fig:pollution}c).

The Gaussian and PSWF window functions differ in how the alias coefficients grow toward the cutoff. For the Gaussian window function, the alias coefficients grow geometrically from about the floor level toward one at the cutoff, as the factors of the cutoff term in \eqref{eq:gauss_estimate} show. A lower floor only makes the growth steeper (Figure~\ref{fig:gauss}b, at $\sigma=1.05$). The alias-adapted shape $c_g=\pi P/4$ at $\sigma=1$ keeps the alias coefficients at the level $e^{-c_g}$ of the endpoint jump up to the cutoff. Its floor of about $e^{-\pi P/4}$ then exceeds the cutoff term (Figure~\ref{fig:gauss}d). In contrast, the PSWF transform is nearly constant inside its band and at the floor level outside it. With $c_w=\pi P/2$---the alias-adapted shape \eqref{eq:alias_adapted} at $\sigma=1$---the alias coefficients of all retained modes therefore stay at the floor level and rise only at the band edge, which lies at the cutoff (Figure~\ref{fig:band}). The floor then exceeds the cutoff term (Figure~\ref{fig:pswf}d), and a support size chosen from the floor meets the tolerance (Figure~\ref{fig:pollution}c). The PSWF window function thus combines the floor of the balanced Gaussian, about $e^{-\pi P/2}$, with the flat aliasing of the alias-adapted one.

Figure~\ref{fig:pollution}a shows the effect for the Gaussian window function and the Stokeslet with the same split, and thus the same $E_{\mathrm{split}}$, for all $P$ and $\sigma$. There, the lines show the estimate $E_{\mathrm{tot}}\approx(E_{\mathrm{split}}^2+\mathcal E_\varphi(\bm0)+E_{\mathrm{cut}}^2)^{1/2}$ of the total relative error of the Fourier part by \eqref{eq:gauss_estimate}. Their excess over the larger of the floor $\mathcal E_\varphi(\bm0)^{1/2}$ (dotted) and $E_{\mathrm{split}}$ (gray) comes from the cutoff term $E_{\mathrm{cut}}$, the error pollution. The measured errors lie close to the lines in all panels, and in (a), this shows that \eqref{eq:gauss_estimate} approximates the identity \eqref{eq:Ealias} accurately.

Figure~\ref{fig:pollution}b shows that at $\sigma=1$, the pollution is largest for the stresslet, followed by the Yukawa potential, the Stokeslet, and the Laplace potential, since their relative weights near the cutoff decrease in this order. With the PSWF window function, the errors of all four kernels follow the floor down to $E_{\mathrm{split}}$ (Figure~\ref{fig:pollution}c).

In Figure~\ref{fig:pollution}a, the error with oversampling follows the floor and reaches $E_{\mathrm{split}}$. Without oversampling, it reaches $E_{\mathrm{split}}$ only for large $P$, since only a larger support size lowers the alias coefficients of the outermost modes. A support size chosen from the approximation error estimate therefore need not meet the tolerance. For example, for the Stokeslet and the tolerance $10^{-10}$, the approximation error estimate gives $P=16$, with a measured error of $1.5\cdot10^{-9}$ at $\sigma=1$ and of $8.9\cdot10^{-11}$ at $\sigma=1.5$. The empirical adjustment of Shamshirgar et al.\ and Bagge and Tornberg enlarges the grid by $5\%$ and the support size by four grid points \cite[Section~V.B]{shamshirgarFastEwaldSummation2021}\cite[Section~4.4]{baggeFastEwaldSummation2023}. Here it gives $m=m_o=73$ and $P=20$, with a measured error of $3.5\cdot10^{-11}$, which meets the tolerance. Since $m$ is enlarged with the grid, the adjustment also lowers $E_{\mathrm{split}}$, which already meets the tolerance. Oversampling instead keeps the split and $m=69$ and refines only the grid. At $\sigma=1.5$ in Figure~\ref{fig:pollution}a, it meets the tolerance with $P=16$ on $m_o=104$ (a grid chosen for the illustration, although it is not FFT-friendly). With $n=10^5$ sources, the implementation of Section~\ref{sec:stability_num} takes $0.82$\,s for the adjusted and $0.44$\,s for the oversampled configuration. The oversampled grid has $(104/73)^3\approx2.9$ times as many points, but spreading and interpolation, which dominate the run time here, cost about $(20/16)^3\approx2$ times as much with the adjustment.

The optimal choice of parameters typically does not remove the pollution completely. Where the FFTs take a larger share of the run time, a larger support size with a smaller $\sigma$ can be cheaper, even if some of the pollution remains. Algorithm~\ref{alg:choice} chooses between the two by their cost. Since it checks the tolerance with $E_{\mathrm{alias}}$, which includes the cutoff term, the remaining pollution is accounted for.

\section{Numerical results}
\label{sec:numerics}

In this section, we test the analysis of Sections~\ref{sec:setting}--\ref{sec:windows} and Algorithm~\ref{alg:choice}. After the setup in Section~\ref{sec:stability_num}, Section~\ref{sec:validation} compares the prediction $E_{\mathrm{alias}}$ with the measured aliasing error, and Section~\ref{sec:cost} gives the run times with the support sizes and grids chosen by Algorithm~\ref{alg:choice}. Section~\ref{sec:nscan} varies the particle density, and thus the number of particles per grid point, to show when oversampling pays off and when the FFTs limit the gain. It also includes the real-space part and shows where its cost balances that of the Fourier part.

\subsection{Setup}
\label{sec:stability_num}
\label{sec:stability}

Unless stated otherwise, $L=1$, the positions are uniformly distributed, and the source strengths $\rho_j$ are normally distributed with zero sample mean. We use $r_c=0.2$ and $n=10^3$, $10^4$, and $10^5$ for both periodic and free-space potentials, except in Figure~\ref{fig:balance}, where $r_c$ varies. These choices give $\nu:=nr_c^3/L^3=8$, $80$, and $800$. At a fixed tolerance, $m$ is proportional to $L/r_c$, so $\nu$ is proportional to the number of particles per grid point. In free space, the padded grid has many times more points than the grid it pads, so the FFTs take a larger share of the time. We therefore also time free-space potentials at $n=10^6$ ($\nu=8000$), where this share is closer to that of periodic potentials at $\nu=800$. Except in Figure~\ref{fig:balance}, we time only the Fourier part, that is, spreading, the FFTs, the scaling, and interpolation, but not the setup, such as sorting the particles, planning the FFTs, and computing the scaling factors. When the real-space and Fourier parts are evaluated one after the other, the cost of the real-space part is set by $r_c=0.2$ and does not depend on $P$ or $\sigma$. The time saved in the Fourier part is then saved in the total time, whatever the cost of the real-space part. We consider the kernels of Table~\ref{tab:kernels}, with $\lambda/(2\pi)=2$ and $10$ for the Yukawa potential and the Brinkmanlet, which puts $\lambda$ at the shells $k=2$ and $10$ (Section~\ref{sec:weights}). This gives eight test cases, which we run at $\varepsilon=10^{-3},10^{-6},10^{-9},10^{-12}$ with the following combinations of mollifier and window function:
\begin{itemize}[leftmargin=*,itemsep=1pt]
\item Gaussian mollifier: B-spline (B), Gaussian with $c_g=0.91\pi P/2$ (G) \cite{shamshirgarFastEwaldSummation2021}, Gaussian with $c_g$ minimizing $E_{\mathrm{alias}}$ on each grid ($G_{\mathrm{opt}}$), the same deconvolved with the transform of the truncated window function ($G_{\mathrm t}$, Section~\ref{sec:gaussian_window}), and B-spline of fixed order $P=4$, $6$, or $8$ (B, fixed), as commonly used in SPME \cite{essmannSmoothParticleMesh1995,shamshirgarComparisonSpectralEwald2017};
\item PSWF mollifier: PSWF with $c_w=1.1\pi P/2$ ($\psi_{1.1}$), close to the shapes of the parameter selections of \cite{bostromFastEwaldSummation2026,bostromAcceleratingBrinkmanFlow2026} without oversampling, PSWF with the alias-adapted window shape \eqref{eq:alias_adapted} ($\psi_{\mathrm{aa}}$) and with the optimized window shape ($\psi_{\mathrm{opt}}$), B-spline (B), $B_2*\psi_c(\cdot/a)$ with the alias-adapted $c=\pi a(2-1/\sigma)$, for which the band $c/a$ of $\hat g$ reaches the nearest alias of the outermost retained mode ($B_2*\psi_{\mathrm{aa}}$), and with $c$ chosen on each grid ($B_2*\psi_{\mathrm{opt}}$), the charge- and dipole-conserving window functions of Jiang et al.\ \cite{jiangKernelDesignParticle2026} (JLL), optimized for analytically differentiated Coulomb forces, and the optimized floor-free window function $B_2*g$, optimized for potentials.
\end{itemize}
The JLL comparison uses their window coefficients within the present split and deconvolution, rather than their complete method.

We choose the smallest $m$ satisfying $E_{\mathrm{split}}^{(4)}\le\varepsilon/3$ (Section~\ref{sec:relative}), also optimizing $c_s$ for the PSWF mollifier (Section~\ref{sec:weights}). For the Gaussian mollifier, $r_c$ is the real-space cutoff, and $\xi$ satisfies $\erfc(\xi r_c)=\varepsilon/3$. This keeps the truncation errors small compared with $\varepsilon$ and does not affect the comparisons at fixed $m$. In free space, the aliasing tolerance is $\varepsilon/2$, an empirical margin from Figure~\ref{fig:validation}b for sources confined to part of the padded box (Remark~\ref{rem:free}). For the Stokeslet and the stresslet, whose truncated kernels carry more weight near the cutoff, we use the aliasing tolerance $\varepsilon/3$ and $\sigma\ge1.1$, since their measured error exceeds $E_{\mathrm{alias}}$ most at $\sigma\approx1$ (Section~\ref{sec:validation}). The Gaussian mollifier needs a larger $m$ than the PSWF mollifier (Table~\ref{tab:main}), so window functions with the Gaussian mollifier work on larger grids at the same $\sigma$.

We compare Algorithm~\ref{alg:choice} with the conventional choice and a \emph{best tested variant}. The conventional choice uses the faster of $m_o=m$ and the smallest FFT-friendly $m_o\ge m$, with $\psi_{1.1}$ for PSWF window functions. The best tested variant takes the fastest measured configuration over the candidate grids of all window functions, each with the smallest support size that meets the tolerance, and also optimizes the shape of G. For B-spline window functions of fixed order, we report the fastest of the orders $4$, $6$, and $8$, each on its coarsest admissible grid with $\sigma\le4$ that meets the tolerance. We define the \emph{gain over the conventional choice} as its time divided by the time with Algorithm~\ref{alg:choice}. For PSWF window functions with an adapted window shape, it includes both the change of shape and the oversampling.

The window shapes of the optimized PSWF window function and of $B_2*g$ minimize $E_{\mathrm w}$, and that of $B_2*\psi_{\mathrm{opt}}$ minimizes $E_{\mathrm{alias}}$. All configurations are checked with $E_{\mathrm{alias}}$. All comparisons use the spherical truncation of Remark~\ref{rem:ball} and the deconvolution of \eqref{eq:algorithm}, except for $G_{\mathrm t}$, which is deconvolved with the transform of the truncated window function. For $B_2*g$, we use $q=2$ in \eqref{eq:floorfree_window}. With $q=1$, $3$, or $4$, the smallest support size with optimized $g$ is the same in nearly all combinations of our test cases, tolerances, and grids $m_o\le2m$, and differs by at most one in the others.

Errors are computed with the MATLAB implementation of \cite{bostromFastEwaldSummation2026}, extended to the present window functions and grids. Except in Figure~\ref{fig:balance}, timings use a single-thread C++ implementation on an Apple M4 Pro, compiled with Apple clang 21 and \texttt{-O3 -march=native}, with FFTW 3.3.10 (NEON, \texttt{FFTW\_MEASURE}). Particles are sorted by grid cell, and window functions are evaluated as piecewise polynomials of degree $P+3$. Each time is the sum over these steps of the smallest time in repeated runs.

All timings use FFTs pruned to the retained band (Section~\ref{sec:cost_model}) whenever $2K_{\max}+1<m_o$. Since FFTW \cite{frigoDesignImplementationFFTW32005} has no pruned multidimensional transform, we compose them from one-dimensional FFTW transforms on selected grid lines, as in PFFT \cite{pippigPFFTExtensionFFTW2013}. On the periodic grids with $n=10^5$, the measured ratio of the pruned to the unpruned FFT times lies within $0.02$ of the factor $(1+\sigma^{-1}+\sigma^{-2})/3$ for $1\le\sigma\le2$. In free space, we scale the FFT times of the complete method by the measured ratio of pruned to unpruned FFTs on the same grid. The padded grid is the fastest FFT-friendly size up to $15\%$ above the smallest one with $L_p\ge2(L'+r_c)$.

The reported time is the sum of the minimum times of the individual steps after warm-up, using the fastest of three implementations for each of spreading and interpolation. Repeated measurements agree within $7\%$. Setup, including the optimization of $g$, is excluded, since the coefficients are stored for repeated evaluations with the same parameters.

The cost model is fitted once per number of kernel components, at $n=10^4$ for periodic and $n=10^6$ for free-space potentials. The same fit is used for $\nu=8$, $80$, and $800$, and in free space also for $\nu=8000$. We take $C_{\mathrm{SI}}$ as the median spreading and interpolation time divided by $nP^3$ and fit $C_F$ and $C_0$ by relative least squares to the FFT and scaling times. In free space, we use the padded grid size and multiply the FFT term by the fraction of one-dimensional transforms that the pruning to the retained modes leaves.

\subsection{Accuracy of the prediction}
\label{sec:validation}
\label{sec:floors_num}
\label{sec:width_num}
\label{sec:freespace}

\begin{figure}[tb]
\centering
\includegraphics{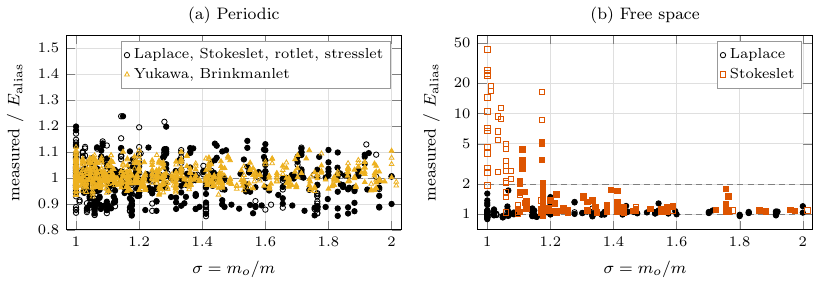}
\caption{Measured aliasing error divided by $E_{\mathrm{alias}}$ against $\sigma$ for the configurations of Section~\ref{sec:stability_num}. Filled marks: Algorithm~\ref{alg:choice}; open marks: the conventional choice without oversampling ($\sigma\approx1$), fixed-order B-splines, and the best tested variant. (a) Periodic. (b) Free space, with the padded grids and truncated kernels of the timings. Dashed: ratios $1$ and $2$.}
\label{fig:validation}
\end{figure}

Figure~\ref{fig:validation}a shows that the periodic ensemble formula \eqref{eq:Ealias} predicts the measured aliasing error closely. The \ValidationPeriodicCount{} configurations cover the conventional choice without oversampling, the choice of Algorithm~\ref{alg:choice}, and the best tested variant (Section~\ref{sec:stability_num}) for all window functions at $\nu=8$, $80$, and $800$. The measured errors, evaluated against the direct retained sum, differ from $E_{\mathrm{alias}}$ by at most about a quarter, and the configurations selected by Algorithm~\ref{alg:choice} have errors of at most $1.16\varepsilon$.

Table~\ref{tab:checks} tests the sensitivity to the particle configuration, targets at the sources, a distribution on a sphere, and the C++ code of the timings. In these periodic tests, the measured error is at most about $1.2\varepsilon$.

\begin{table}[htb]
\caption{Additional validation for the Laplace potential and the Stokeslet. Measured aliasing error divided by $E_{\mathrm{alias}}$ and by $\varepsilon$, in periodic tests (first four rows) and in free space (last two rows). The sphere has radius $0.3L$. For targets at the sources, the self terms are subtracted. The free-space rows are the configurations of Figure~\ref{fig:validation}b.}
\label{tab:checks}
\centering\footnotesize
\setlength{\tabcolsep}{4pt}\begin{tabular*}{\textwidth}{@{}l@{\extracolsep{\fill}}cccc@{}}
\toprule
Test & $\varepsilon$ & Cases & Measured$/E_{\mathrm{alias}}$ & Max.\ measured$/\varepsilon$\\
\midrule
Single configurations, ten per case & $10^{-6}$, $10^{-9}$ & $80$ & $0.84$--$1.35$ & $1.10$\\
Targets at the sources & $10^{-6}$, $10^{-9}$ & $8$ & $1.19$--$1.58$ & $1.21$\\
Sources and targets on a sphere & $10^{-6}$, $10^{-9}$ & $8$ & $1.26$--$1.33$ & $1.19$\\
Timing code, targets at the sources & $10^{-9}$ & $4$ & $0.95$--$1.05$ & $0.84$\\
\midrule
Free space, Algorithm~\ref{alg:choice} & $10^{-3}$--$10^{-12}$ & $203$ & $0.89$--$5.2$ & $1.03$\\
Free space, conventional choice & $10^{-3}$--$10^{-12}$ & $85$ & $0.89$--$43$ & $10$\\
\bottomrule
\end{tabular*}
\end{table}

In free space, $E_{\mathrm{alias}}$ is only an approximation, since it neglects the cross terms of nearby modes (Remark~\ref{rem:free}). The prediction is less accurate than for periodic potentials (Figure~\ref{fig:validation}b), but with the margins of Section~\ref{sec:stability_num}, it still works well for choosing the parameters. Of the \ValidationFreeCount{} configurations, those of the Laplace potential lie within a factor of two of it. For the Stokeslet, it underestimates the error, most near $\sigma=1$, and oversampling reduces the discrepancy.

With these margins and the grid restriction for the Stokeslet, the configurations selected by Algorithm~\ref{alg:choice} meet the tolerance to within $3\%$. The conventional choices without oversampling use $\sigma\approx1$, where the prediction for the Stokeslet is least accurate, and exceed the tolerance by up to an order of magnitude (Table~\ref{tab:checks} and Figure~\ref{fig:validation}b). These checks support the free-space tolerances of Section~\ref{sec:stability_num}, which we also use for the other kernels.

\subsection{Gains in run time}
\label{sec:cost}
\label{sec:choice}
\label{sec:screened_num}
\label{sec:screened}
\label{sec:floorfree}

\begin{figure}[!tb]
\centering
\includegraphics{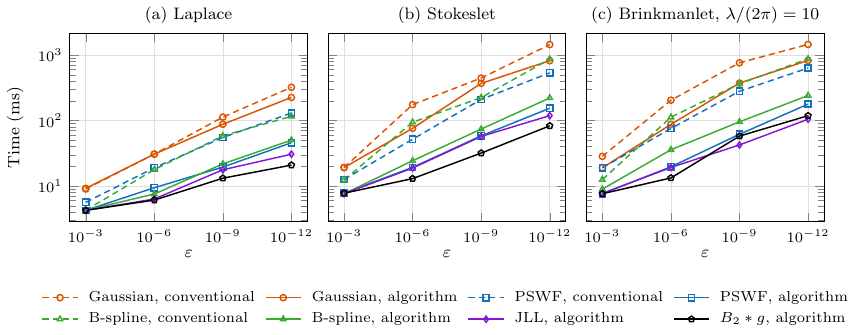}
\caption{Measured single-thread time of the Fourier part against the tolerance $\varepsilon$ for the periodic Laplace potential, Stokeslet, and Brinkmanlet with $\lambda/(2\pi)=10$, $\nu=800$ ($n=10^5$). Appendix~\ref{sec:appendix} gives all kernels and free space. Dashed: conventional choice without oversampling. Solid: Algorithm~\ref{alg:choice}, with the optimized window shape for the PSWF window function and the Gaussian mollifier for the B-spline window function.}
\label{fig:timetol}
\label{fig:timetol_free}
\end{figure}

We now compare the run time of the Fourier part with Algorithm~\ref{alg:choice} and with the conventional choice, first for three kernels over the range of tolerances (Figure~\ref{fig:timetol} and Table~\ref{tab:stokeslet_cfg}) and then for all kernels and window functions (Tables~\ref{tab:timesummary} and~\ref{tab:gainsummary}). We use $\nu=800$ throughout. For periodic potentials, this represents the converged case of high densities, since Algorithm~\ref{alg:choice} keeps the same support sizes and grids for all $\nu$ above about $140$ (Table~\ref{tab:plateau}). In free space, this happens at up to $\nu\approx900$, so not all free-space gains at $\nu=800$ have converged. For smaller $\nu$, the gains decrease (Section~\ref{sec:nscan}).

Figure~\ref{fig:timetol} shows the run time of the Fourier part for three kernels and five window functions. For each window function, Algorithm~\ref{alg:choice} (solid) shortens the time of the conventional choice without oversampling (dashed) or stays within $2\%$ of it, and the difference grows as the tolerance is tightened. For the Stokeslet at $\varepsilon=10^{-12}$, the time decreases from $1.4$\,s with the conventional Gaussian choice to $0.15$\,s with the PSWF window function and $83$\,ms with $B_2*g$ (Figure~\ref{fig:timetol}b). For $\varepsilon\le10^{-6}$, the potential-optimized $B_2*g$ or the JLL window function is always the fastest, $B_2*g$ in seven of the nine cases.

Table~\ref{tab:stokeslet_cfg} gives the support sizes and grids behind Figure~\ref{fig:timetol}b. For $\varepsilon\le10^{-6}$, Algorithm~\ref{alg:choice}, through oversampling and, where applicable, the optimized window shape, reduces the support sizes of the B-spline window functions by $38$--$57\%$ and those of the other window functions with the PSWF mollifier by $20$--$36\%$, on grids with $1.38\le\sigma\le2$, whereas it reduces those of the Gaussian window functions by $6$--$25\%$. For $\psi_{1.1}$, it keeps the support size and chooses $\sigma\le1.1$, since the fixed window shape $c_w=1.1\pi P/2$ leaves the error at the floor, which oversampling does not lower (Section~\ref{sec:pswf}). At $\varepsilon=10^{-3}$, the support sizes are already small and change by at most one.

For the other kernels and in free space, the oversampling factors are similar (Tables~\ref{tab:main} and~\ref{tab:mainfree}). For $\varepsilon\le10^{-6}$, the median $\sigma$ lies between $1.6$ and $1.9$ for the B-spline, the adapted PSWF, and the floor-free window functions, except $1.5$ for the B-spline window function with the Gaussian mollifier in free space, and between $1.3$ and $1.4$ for the Gaussian window functions. In all these cases, $\sigma\ge1.05$, and the finest grid considered, $\sigma=2$, is chosen only occasionally. At $\varepsilon=10^{-3}$, the median $\sigma$ lies between $1.0$ and $1.4$, except for $\psi_{\mathrm{aa}}$ ($1.6$ to $1.7$) and for $G_{\mathrm t}$ with periodic potentials ($1.6$).

\begin{table}[tb]
\caption{Support size and grid for the periodic Stokeslet at $\nu=800$ (Figure~\ref{fig:timetol}b). Entries $P_1\to P/\sigma$: the support size $P_1$ of the conventional choice without oversampling, for PSWF window functions that of $\psi_{1.1}$, and the support size $P$ and oversampling factor $\sigma$ chosen by Algorithm~\ref{alg:choice}.}
\label{tab:stokeslet_cfg}
\centering\footnotesize
\begin{tabular*}{\textwidth}{@{}l*{4}{@{\extracolsep{\fill}\hspace{1em}}r@{\extracolsep{0pt}${}\to{}$}l}@{}}
\toprule
Window function & \multicolumn{2}{c}{$\varepsilon=10^{-3}$} & \multicolumn{2}{c}{$10^{-6}$} & \multicolumn{2}{c}{$10^{-9}$} & \multicolumn{2}{c}{$10^{-12}$}\\
\midrule
\emph{Gaussian mollifier}, $m$ & \multicolumn{2}{c}{$23$} & \multicolumn{2}{c}{$45$} & \multicolumn{2}{c}{$67$} & \multicolumn{2}{c}{$89$}\\
B & $5$ & $4/1.09$ & $10$ & $5/2.00$ & $13$ & $8/1.79$ & $20$ & $11/1.80$\\
G & $6$ & $6/1.04$ & $12$ & $10/1.20$ & $16$ & $15/1.19$ & $24$ & $19/1.44$\\
$G_{\mathrm{opt}}$ & $6$ & $6/1.04$ & $12$ & $10/1.20$ & $16$ & $14/1.61$ & $24$ & $19/1.35$\\
$G_{\mathrm t}$ & $6$ & $5/1.39$ & $12$ & $10/1.07$ & $16$ & $14/1.34$ & $24$ & $18/1.69$\\
\midrule
\emph{PSWF mollifier}, $m$ & \multicolumn{2}{c}{$17$} & \multicolumn{2}{c}{$29$} & \multicolumn{2}{c}{$41$} & \multicolumn{2}{c}{$51$}\\
$\psi_{1.1}$ & $5$ & $5/1.06$ & $9$ & $9/1.03$ & $13$ & $13/1.10$ & $17$ & $17/1.06$\\
$\psi_{\mathrm{aa}}$ & $5$ & $4/1.76$ & $9$ & $7/1.72$ & $13$ & $10/1.83$ & $17$ & $13/1.88$\\
$\psi_{\mathrm{opt}}$ & $5$ & $4/1.06$ & $9$ & $6/1.66$ & $13$ & $9/1.46$ & $17$ & $11/1.96$\\
B & $5$ & $4/1.41$ & $12$ & $6/1.86$ & $17$ & $9/1.83$ & $28$ & $12/1.96$\\
$B_2*\psi_{\mathrm{aa}}$ & $5$ & $4/1.18$ & $9$ & $6/1.86$ & $12$ & $9/1.76$ & $17$ & $12/1.76$\\
$B_2*\psi_{\mathrm{opt}}$ & $4$ & $4/1.06$ & $8$ & $6/1.55$ & $10$ & $8/1.83$ & $15$ & $11/1.76$\\
JLL & $5$ & $4/1.18$ & $8$ & $6/1.38$ & $10$ & $8/1.56$ & $14$ & $10/1.76$\\
$B_2*g$ & $4$ & $4/1.06$ & $7$ & $5/1.66$ & $10$ & $7/1.76$ & $14$ & $9/1.88$\\
\bottomrule
\end{tabular*}
\end{table}

\begin{table}[tb]
\caption{Speedup over the conventional PSWF choice $\psi_{1.1}$ with $\sigma\approx1$ (its time divided by that of the window function with Algorithm~\ref{alg:choice}) at $\nu=800$, medians over the eight test cases. Alg./best: mean ratio of the time with Algorithm~\ref{alg:choice} to that with the best tested variant over the test cases and tolerances.}
\label{tab:timesummary}
\centering\footnotesize
\setlength{\tabcolsep}{4pt}
\begin{tabular*}{\linewidth}{@{\extracolsep{\fill}}lcccccccccc}
\toprule
 & \multicolumn{4}{c}{Periodic} & \multicolumn{4}{c}{Free space} & \multicolumn{2}{c}{Alg./best}\\
\cmidrule(lr){2-5}\cmidrule(lr){6-9}\cmidrule(lr){10-11}
Window function & $10^{-3}$ & $10^{-6}$ & $10^{-9}$ & $10^{-12}$ & $10^{-3}$ & $10^{-6}$ & $10^{-9}$ & $10^{-12}$ & Per. & Free\\
\midrule
\TimeSummaryRows
\bottomrule
\end{tabular*}
\end{table}

\begin{table}[tb]
\caption{Gain over the conventional choice of the same window function (its time without oversampling, $\sigma\approx1$, divided by that with Algorithm~\ref{alg:choice}) at $\nu=800$, medians as in Table~\ref{tab:timesummary}. $\psi_{\mathrm{opt}}$, $\sigma\approx1$: the optimized window shape on the grid of the conventional choice. Pruning: the gain of pruning, the time with unpruned FFTs divided by that with pruned FFTs, medians over the test cases and tolerances, where in free space the unpruned FFTs skip only the zero padding of the input (Section~\ref{sec:stability_num}).}
\label{tab:gainsummary}
\centering\footnotesize
\setlength{\tabcolsep}{4pt}
\begin{tabular*}{\linewidth}{@{\extracolsep{\fill}}lcccccccccc}
\toprule
 & \multicolumn{4}{c}{Periodic} & \multicolumn{4}{c}{Free space} & \multicolumn{2}{c}{Pruning}\\
\cmidrule(lr){2-5}\cmidrule(lr){6-9}\cmidrule(lr){10-11}
Window function & $10^{-3}$ & $10^{-6}$ & $10^{-9}$ & $10^{-12}$ & $10^{-3}$ & $10^{-6}$ & $10^{-9}$ & $10^{-12}$ & Per. & Free\\
\midrule
\GainSummaryRows
\bottomrule
\end{tabular*}
\end{table}

Table~\ref{tab:timesummary} compares all window functions with the conventional PSWF choice $\psi_{1.1}$ with $\sigma\approx1$, and Tables~\ref{tab:times} and~\ref{tab:timesfree} give all times. Optimizing $g$ gives the largest speedups, which grow from $4.1$ at $\varepsilon=10^{-6}$ to $6.3$ at $10^{-12}$ for periodic potentials and lie between $3.1$ and $3.7$ in free space. The JLL window functions provide much of this improvement, and even $B_2*\psi_{\mathrm{aa}}$, which needs no optimization, has larger speedups than $\psi_{\mathrm{aa}}$ for $\varepsilon\le10^{-6}$. $B_2*g$ is fastest or within $7\%$ of the fastest measured time in $59$ of the $64$ combinations of kernel, tolerance, and setting (Tables~\ref{tab:times} and~\ref{tab:timesfree}). Since the PSWF mollifier needs fewer retained modes than the Gaussian mollifier (Tables~\ref{tab:main} and~\ref{tab:mainfree}), it gives the B-spline window function a median speedup of $1.6$ to $1.7$ over the Gaussian mollifier in free space for $\varepsilon\le10^{-6}$, where the padded FFTs take a larger share of the time, but at most $1.14$ for periodic potentials (Tables~\ref{tab:times} and~\ref{tab:timesfree}). For the Gaussian window function, $G_{\mathrm{opt}}$ and $G_{\mathrm t}$ change the support size of G by at most one, mostly downward, or keep it on a coarser grid (Tables~\ref{tab:main} and~\ref{tab:mainfree}), which gives them a median speedup over G of at most $1.17$, except $1.40$ for $G_{\mathrm t}$ at $\varepsilon=10^{-3}$ for periodic potentials. For $\varepsilon\le10^{-6}$, their times remain several times those of the floor-free window functions (Tables~\ref{tab:times} and~\ref{tab:timesfree}).

Two further comparisons test the choice of support size and grid. B-spline window functions of fixed order, as commonly used in SPME, match the times of B-spline window functions with Algorithm~\ref{alg:choice} where the order suits the tolerance, but need increasingly fine grids as it is tightened, and some cases at $\varepsilon=10^{-12}$ cannot be reached with $\sigma\le4$ (Tables~\ref{tab:main}--\ref{tab:timesfree}). There, Gaussian window functions take less time, consistent with \cite{shamshirgarComparisonSpectralEwald2017}, and PSWF window functions even less. The best tested variant shows how close Algorithm~\ref{alg:choice} comes to the fastest measured configuration. The mean time of Algorithm~\ref{alg:choice} is within $3\%$ of that of the best tested variant for all window functions except G, for which it is within $4\%$ and the best tested variant also optimizes the window shape (Table~\ref{tab:timesummary}). The remaining differences come from the cost model (Figure~\ref{fig:decision}) and from testing only the candidate grids of one window function.

Table~\ref{tab:gainsummary} gives the gain of each window function over its own conventional choice without oversampling, that is, from the choice of grid and, for PSWF window functions, of window shape. As expected from Section~\ref{sec:windows}, B-spline window functions gain most, and $\psi_{1.1}$, whose fixed window shape leaves the error at the floor, gains least, at most $11\%$. For PSWF window functions, the window shape and the grid must therefore be chosen together. The optimized window shape on the grid of the conventional choice gives part of the gain ($\psi_{\mathrm{opt}}$, $\sigma\approx1$), adapting it as the grid is refined gives the rest, and the alias-adapted window shape gains less. The gains are smallest for the Laplace potential, whose weight lies at the lowest modes (Tables~\ref{tab:times} and~\ref{tab:timesfree}), and smaller in free space, where the FFTs act on the padded grid. The alias-adapted Gaussian shape of window-based NUFFTs \cite{steidlNoteFastFourier1998} takes longer than G, as expected from Section~\ref{sec:gaussian_window}, and we omit it.

As expected from Section~\ref{sec:cost_model}, pruning gains most at large $\sigma$ and in free space (Table~\ref{tab:gainsummary}). For periodic potentials, it hardly changes the median $\sigma$ chosen by Algorithm~\ref{alg:choice}, whereas in free space, it lets the algorithm choose finer grids.

\subsection{Dependence on the particle density}
\label{sec:nscan}

\begin{figure}[tb]
\centering
\includegraphics{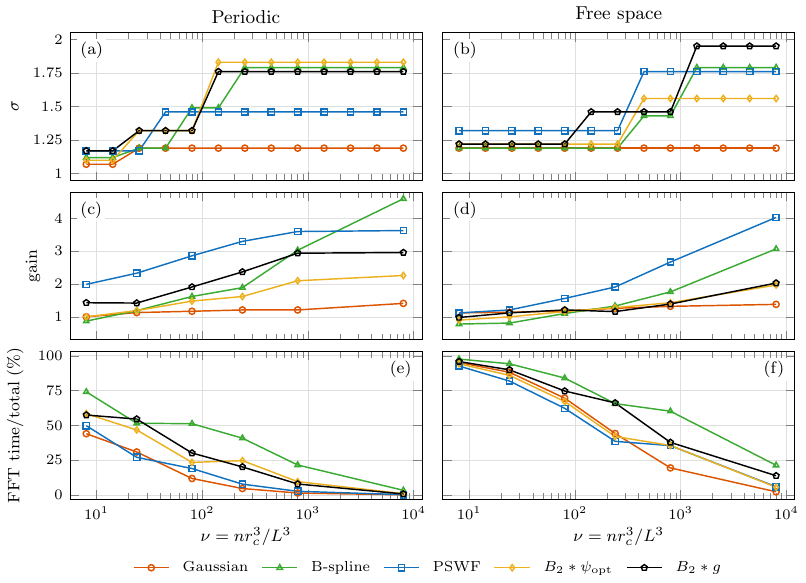}
\caption{Stokeslet at $\varepsilon=10^{-9}$, periodic and in free space, against $\nu=nr_c^3/L^3$ for $n=10^3$ to $10^6$ particles and $r_c=0.2$, at a fixed split and a fixed $m$. Window functions: the Gaussian, optimized PSWF, $B_2*\psi_{\mathrm{opt}}$, and $B_2*g$ window functions and the B-spline window function with the Gaussian mollifier. (a,b) The oversampling factor $\sigma$ chosen by Algorithm~\ref{alg:choice} with the cost model, (c,d) the measured gain over the conventional choice (Section~\ref{sec:stability_num}), and (e,f) the percentage of the measured time with Algorithm~\ref{alg:choice} spent in the FFTs, including the scaling. This is not a scaling study with a split balanced against the real-space part.}
\label{fig:sigma_n}
\label{fig:nscan}
\label{fig:sigma_n_free}
\end{figure}

\begin{figure}[tb]
\centering
\includegraphics{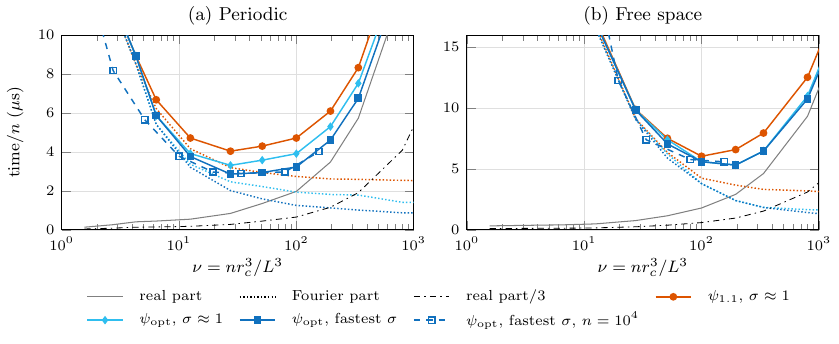}
\caption{Total time per particle against $\nu$ for the Stokeslet at $\varepsilon=10^{-9}$, (a) periodic and (b) in free space, for $n=10^5$ and, dashed, $n=10^4$, with the tolerances and the conventional grid ($\sigma\approx1$) of Section~\ref{sec:stability_num}. Fastest $\sigma$: the fastest tested grid with $\sigma\le2$, in free space with $\sigma\ge1.1$. Spreading, interpolation, and the scaling take the faster of two runs.}
\label{fig:balance}
\end{figure}

The gains of Section~\ref{sec:cost} hold at high particle densities. We now examine how they depend on the particle density $\nu$, first for the Fourier part alone at a fixed split (Figure~\ref{fig:sigma_n}) and then for complete Ewald summation, with the split balanced against the real-space part (Figure~\ref{fig:balance}).

Figure~\ref{fig:sigma_n} varies the number of particles, and thus $\nu$, at a fixed split and a fixed $m$. We use the Stokeslet at $\varepsilon=10^{-9}$ as an example, since at $\varepsilon=10^{-3}$, the support sizes are already small and Algorithm~\ref{alg:choice} changes little (Table~\ref{tab:stokeslet_cfg}). Spreading and interpolation grow with $n$, while the FFTs on a given grid do not, so the ratio $\kappa$ of the time of spreading and interpolation to that of the FFTs (Section~\ref{sec:cost_model}) grows with $n$. Algorithm~\ref{alg:choice} therefore keeps a coarse grid at small $n$ and moves to finer grids as $n$ grows, until a smaller support size would need $\sigma>2$, beyond the search range of Section~\ref{sec:cost_model}. In free space, the padded FFTs are more expensive, so the move to finer grids happens at larger $n$.

The gains follow the same pattern (Figure~\ref{fig:sigma_n}c,d). For periodic potentials, those of the PSWF, $B_2*\psi_{\mathrm{opt}}$, and $B_2*g$ window functions grow up to about $\nu=800$ and then level off at $2.1$ to $3.6$, whereas that of the B-spline window function still grows, and that of G stays below $1.5$. In free space, the gains are smaller at the same $\nu$ and still grow at $\nu=8000$. The gains level off once spreading and interpolation dominate the time (Figure~\ref{fig:sigma_n}e,f). With Algorithm~\ref{alg:choice}, the share of the FFTs and the scaling drops from $44$--$74\%$ at $\nu=8$ to at most $22\%$ at $\nu=800$ for periodic potentials, but it is still $20$--$60\%$ at $\nu=800$ in free space.

Table~\ref{tab:plateau} gives, for each tolerance, the largest $\nu$ over all kernels at which the choice of $\sigma$ stops changing, and that of the Stokeslet with $\psi_{\mathrm{opt}}$, as in Figure~\ref{fig:sigma_n}a,b. At $\varepsilon=10^{-3}$, where the support sizes are small, the choice often does not change at all, and otherwise only at small $\nu$ for periodic potentials. Although the table does not show it, the values for periodic potentials are lowest for the Gaussian window function and for the Laplace and Yukawa potentials, which gain least from oversampling, and highest for the Stokeslet, the Brinkmanlet, the rotlet, and the stresslet with the PSWF and floor-free window functions. In free space, the order is less regular. For the Stokeslet with $\psi_{\mathrm{opt}}$, the values are $30$ to $100$ for periodic potentials, well below the largest ones, and up to $400$ in free space.

\begin{table}[tb]
\caption{Approximate $\nu$ from which Algorithm~\ref{alg:choice} with the cost model keeps the same support size and grid, the largest over the eight test cases and the window functions G, $\psi_{\mathrm{opt}}$, JLL, and $B_2*g$. In parentheses: the Stokeslet with $\psi_{\mathrm{opt}}$ (Figure~\ref{fig:sigma_n}a,b).}
\label{tab:plateau}
\centering\footnotesize
\begin{tabular*}{\linewidth}{@{\extracolsep{\fill}}lcccc}
\toprule
 & $\varepsilon=10^{-3}$ & $10^{-6}$ & $10^{-9}$ & $10^{-12}$\\
\midrule
\PlateauRows
\bottomrule
\end{tabular*}
\end{table}

Figure~\ref{fig:balance} shows the total time of the real-space and Fourier parts, with a real-space part that uses cell lists, pair symmetry, and a vectorized pair loop, and varies $r_c$ at $\varepsilon=10^{-9}$, a tolerance at which $m$ and the support sizes are large enough to resolve the dependence on $r_c$. The split and $m$ are calibrated for each $r_c$ as in Section~\ref{sec:stability_num}, and all parts run on one core of an Intel Xeon Platinum 8558. The total time per particle depends on $n$ almost only through $\nu$ (dashed, $n=10^4$). The Fourier part decreases with $\nu$ and the real-space part grows, and their sum has a flat minimum near the crossing, for periodic potentials near $\nu=30$ and in free space near $\nu=200$ (Figure~\ref{fig:balance}b). The optimized window shape and oversampling shorten the Fourier part more as $\nu$ grows. Since the minimum is flat, a moderately cheaper real-space part moves it to considerably larger $\nu$, that is, to a larger $r_c$ at a given $n$. The location of the minimum, and thus the best $r_c$, therefore depends strongly on the cost of the real-space part. With a three times cheaper real-space part (dash-dotted line in Figure~\ref{fig:balance}a), the minimum for $\psi_{\mathrm{opt}}$ lies near $\nu=100$, on the plateau of $\sigma$ for the PSWF window function in Figure~\ref{fig:sigma_n}a. In free space, where the plateau in Figure~\ref{fig:sigma_n}b is reached at a few hundred (Table~\ref{tab:plateau}), a cheaper real-space part can likewise move the minimum close to it.

In practice, the two parts are not always balanced, for instance in boundary integral methods, where $r_c$ is bounded below by the region of special quadrature. Values of $\nu$ well above the balance of this implementation are therefore also relevant.

\section{Conclusions}
\label{sec:conclusion}

We have analyzed when oversampling reduces the cost of fast Ewald summation for potential evaluation and how to choose the window shape, support size, and grid. For uniformly distributed particles, the mean-square aliasing error is an exact weighted sum of mode errors (Theorem~\ref{thm:relative}), which separates the window function and the grid from the kernel and the mollifier, for scalar and matrix-valued kernels alike. Oversampling lowers the errors of the modes near the cutoff but not the low-mode floor, which the support size and the window shape set. Since a wider shape lowers the floor but increases the cutoff aliasing, the best shape is wider with oversampling. Kernels with little weight at the lowest modes, most clearly those with large screening parameters, therefore gain more than the Laplace potential (Figure~\ref{fig:kernels}, Tables~\ref{tab:times} and~\ref{tab:timesfree}). The weighted alias energy, a one-dimensional sum, bounds the error from both sides (Theorem~\ref{prop:weighted}) and is cheap enough to minimize over the window shape for each kernel, split, and grid.

The error pollution of spectral Ewald methods is the aliasing of the modes near the cutoff. It is missing from kernel-independent estimates of the aliasing error, which contain only the floor, and from estimates of the Fourier truncation error, which contain only the modes beyond the cutoff. It is large for Gaussian window functions with the Gaussian mollifier, as in early spectral Ewald methods \cite{lindboSpectrallyAccurateFast2010,lindboSpectralAccuracyFast2011}, and absent for the PSWF window function with $c_w\approx\pi P/2$ at $\sigma=1$. Oversampling removes it by moving the nearest aliases away (Figure~\ref{fig:pollution}), and parameters chosen by the aliasing error keep it below the tolerance at the lowest cost.

The window function determines how much oversampling can gain. For PSWF window functions, the floor limits the reduction of the support size, so the window shape must be adapted to each grid. For periodic potentials at $\nu=800$ and $\varepsilon=10^{-6}$ to $10^{-12}$, this gives median gains of $2.8$ to $3.5$, compared with $1.9$ to $2.4$ for the alias-adapted shape. At $\varepsilon=10^{-3}$, where the support sizes are already small, both gain about $1.7$. Floor-free window functions have no such limit, and B-spline window functions gain $3.1$ to $3.8$ with the Gaussian mollifier and $5.4$ to $11$ with the PSWF mollifier (Table~\ref{tab:gainsummary}). The potential-optimized window function $B_2*g$ is the fastest overall, a median $4.1$ to $6.3$ times faster than the conventional PSWF choice for $\varepsilon\le10^{-6}$ (Table~\ref{tab:timesummary}). The window functions of Jiang et al., optimized for electrostatic forces, give much of this speedup, and optimizing for the potential in the actual box adds the rest, mostly by reducing the support size by one (Table~\ref{tab:main}).

Whether oversampling pays off also depends on the costs. The gains grow with the number of particles per grid point and are smaller in free space, where the padded FFTs take a larger share of the time. There, the mollifier and the window shape matter more than the grid. In complete Ewald summation, the balance of the real-space and Fourier parts is nearly independent of $n$. It moves to larger $\nu$, where oversampling gains more, as the real-space part becomes cheaper, for instance with parallel pair evaluation, and to smaller $\nu$ for clustered particles (Figure~\ref{fig:balance}).

No single oversampling factor is therefore best. Algorithm~\ref{alg:choice} chooses the support size and the grid together from the error prediction of Theorem~\ref{thm:relative} and a cost model, and on average it comes within $3\%$ of the best tested variant, and within $4\%$ for G (Table~\ref{tab:timesummary}).

The error analysis is exact for the ensemble of uniformly distributed particles, and single configurations exceed the tolerance by at most about $20\%$. Sources on surfaces, as in boundary integral methods, correlate the aliasing contributions. On a sphere, this raises the measured error to $1.26$ to $1.33$ times the prediction, and other surfaces remain to be tested. In free space, sources confined to part of the padded period couple the modes, so the choice of parameters relies on empirical margins, which direct sums confirm for the Laplace potential and the Stokeslet (Table~\ref{tab:checks}). Natural next steps are to extend the analysis to nonuniform distributions and to parallel implementations, which move the balance of the costs.

\section*{Data availability}
The MATLAB and C++ code, the optimized window coefficients, and the data underlying the figures and tables, with instructions for reproducing the results, are archived on Zenodo at \url{https://doi.org/10.5281/zenodo.25735019} (version 1.0).

\section*{Acknowledgements}
The author thanks Ludvig af Klinteberg for useful discussions and for comments on the manuscript.

\bibliographystyle{abbrv}
\bibliography{refs_zotero,refs_extra}

\appendix
\section{Configurations and run times}
\label{sec:appendix}

Tables~\ref{tab:main}--\ref{tab:timesfree} give, for periodic and free-space potentials at $\nu=800$, the support sizes, grids, and times with Algorithm~\ref{alg:choice} and with the conventional choice, for all kernels, tolerances, and window functions of Section~\ref{sec:stability}.

\begin{landscape}\begin{table}[p]
\caption{Support size and grid $P/\sigma$ chosen by Algorithm~\ref{alg:choice} for periodic potentials, $\nu=800$ ($n=10^5$), and the number of retained modes $m$ of each mollifier. B, fixed: the fastest of the B-spline window functions of order $P=4$, $6$, $8$ on their coarsest grids with $\sigma\le4$, and $>$4 if none meets the tolerance there. For the stresslet at $\varepsilon=10^{-12}$, the PSWF mollifier of the form $\hat\gamma_1(1+\zeta\omega^2)$ does not reach the tolerance, and we use the form $\hat\gamma_1-\omega\hat\gamma_1'/2$ of \cite{afklintebergFastSummationStokes2026}. Window functions as in Section~\ref{sec:stability_num}. $\frac{\lambda}{2\pi}$: the screening parameter, -- for unscreened kernels. In parentheses: the support size $P_1$ of the conventional choice without oversampling ($\sigma\approx1$, for PSWF window functions with $c_w=1.1\pi P/2$), whose times Table~\ref{tab:times} gives. B, fixed has no conventional choice.}
\label{tab:main}
\label{tab:compare}
\label{tab:screened}
\centering\scriptsize
\setlength{\tabcolsep}{1pt}
\renewcommand{\arraystretch}{0.92}
\begin{tabular*}{\linewidth}{@{\extracolsep{\fill}}llllllllllllllllll}
\toprule
 & & & \multicolumn{6}{c}{Gaussian mollifier} & \multicolumn{9}{c}{PSWF mollifier}\\
\cmidrule(lr){4-9}\cmidrule(lr){10-18}
$\varepsilon$ & Kernel & $\frac{\lambda}{2\pi}$ & $m$ & B & G & $G_{\mathrm{opt}}$ & $G_{\mathrm t}$ & B, fixed & $m$ & $\psi_{1.1}$ & $\psi_{\mathrm{aa}}$ & $\psi_{\mathrm{opt}}$ & B & $B_2*\psi_{\mathrm{aa}}$ & $B_2*\psi_{\mathrm{opt}}$ & JLL & $B_2*g$\\
\midrule
\ConfigRowsPeriodic
\bottomrule
\end{tabular*}
\end{table}\end{landscape}

\begin{landscape}\begin{table}[p]
\caption{As Table~\ref{tab:main}, for free-space potentials, $\nu=800$ ($n=10^5$).}
\label{tab:mainfree}
\centering\scriptsize
\setlength{\tabcolsep}{1pt}
\renewcommand{\arraystretch}{0.92}
\begin{tabular*}{\linewidth}{@{\extracolsep{\fill}}llllllllllllllllll}
\toprule
 & & & \multicolumn{6}{c}{Gaussian mollifier} & \multicolumn{9}{c}{PSWF mollifier}\\
\cmidrule(lr){4-9}\cmidrule(lr){10-18}
$\varepsilon$ & Kernel & $\frac{\lambda}{2\pi}$ & $m$ & B & G & $G_{\mathrm{opt}}$ & $G_{\mathrm t}$ & B, fixed & $m$ & $\psi_{1.1}$ & $\psi_{\mathrm{aa}}$ & $\psi_{\mathrm{opt}}$ & B & $B_2*\psi_{\mathrm{aa}}$ & $B_2*\psi_{\mathrm{opt}}$ & JLL & $B_2*g$\\
\midrule
\ConfigRowsFree
\bottomrule
\end{tabular*}
\end{table}\end{landscape}

\begin{landscape}\begin{table}[p]
\caption{Times in ms of the Fourier part (Section~\ref{sec:stability_num}) with Algorithm~\ref{alg:choice} for periodic potentials, $\nu=800$ ($n=10^5$), with the mollifiers and window functions and the support sizes and grids of Table~\ref{tab:main}. In parentheses: the times of the conventional choice of the same window function ($\sigma\approx1$, for PSWF window functions with $c_w=1.1\pi P/2$). Their ratio is the gain over the conventional choice. B, fixed: as in Table~\ref{tab:main}, and -- if no fixed order meets the tolerance with $\sigma\le4$.}
\label{tab:times}
\centering\footnotesize
\setlength{\tabcolsep}{2pt}
\begin{tabular*}{\linewidth}{@{\extracolsep{\fill}}lllccccccccccccc}
\toprule
 & & & \multicolumn{5}{c}{Gaussian mollifier} & \multicolumn{8}{c}{PSWF mollifier}\\
\cmidrule(lr){4-8}\cmidrule(lr){9-16}
$\varepsilon$ & Kernel & $\frac{\lambda}{2\pi}$ & B & G & $G_{\mathrm{opt}}$ & $G_{\mathrm t}$ & B, fixed & $\psi_{1.1}$ & $\psi_{\mathrm{aa}}$ & $\psi_{\mathrm{opt}}$ & B & $B_2*\psi_{\mathrm{aa}}$ & $B_2*\psi_{\mathrm{opt}}$ & JLL & $B_2*g$\\
\midrule
\TimeRowsPeriodic
\bottomrule
\end{tabular*}
\end{table}\end{landscape}

\begin{landscape}\begin{table}[p]
\caption{As Table~\ref{tab:times}, for free-space potentials, $\nu=800$ ($n=10^5$), with the support sizes and grids of Table~\ref{tab:mainfree}.}
\label{tab:timesfree}
\centering\footnotesize
\setlength{\tabcolsep}{2pt}
\begin{tabular*}{\linewidth}{@{\extracolsep{\fill}}lllccccccccccccc}
\toprule
 & & & \multicolumn{5}{c}{Gaussian mollifier} & \multicolumn{8}{c}{PSWF mollifier}\\
\cmidrule(lr){4-8}\cmidrule(lr){9-16}
$\varepsilon$ & Kernel & $\frac{\lambda}{2\pi}$ & B & G & $G_{\mathrm{opt}}$ & $G_{\mathrm t}$ & B, fixed & $\psi_{1.1}$ & $\psi_{\mathrm{aa}}$ & $\psi_{\mathrm{opt}}$ & B & $B_2*\psi_{\mathrm{aa}}$ & $B_2*\psi_{\mathrm{opt}}$ & JLL & $B_2*g$\\
\midrule
\TimeRowsFree
\bottomrule
\end{tabular*}
\end{table}\end{landscape}

\FloatBarrier

\end{document}

%% file: oversampling_rows.tex
\newcommand{\ConfigRowsPeriodic}{%
$10^{-3}$ & Laplace & -- & 21 & 4/1.14\,(4) & 6/1.14\,(6) & 6/1.14\,(6) & 5/1.29\,(6) & 4/1.00 & 15 & 5/1.00\,(5) & 4/1.60\,(5) & 4/1.00\,(5) & 4/1.07\,(5) & 4/1.07\,(5) & 4/1.00\,(4) & 4/1.00\,(4) & 4/1.00\,(4)\\
 & Yukawa & 2 & 23 & 4/1.04\,(4) & 6/1.04\,(6) & 6/1.04\,(6) & 5/1.74\,(6) & 4/1.04 & 15 & 5/1.07\,(6) & 4/1.67\,(6) & 4/1.07\,(6) & 4/1.33\,(6) & 4/1.33\,(5) & 4/1.20\,(5) & 4/1.20\,(5) & 4/1.00\,(4)\\
 &  & 10 & 25 & 4/1.28\,(5) & 6/1.08\,(7) & 6/1.00\,(7) & 6/1.00\,(7) & 4/1.28 & 19 & 5/1.26\,(6) & 4/1.89\,(6) & 4/1.26\,(6) & 4/1.42\,(6) & 4/1.42\,(5) & 4/1.26\,(5) & 4/1.26\,(5) & 4/1.05\,(4)\\
 & Stokeslet & -- & 23 & 4/1.09\,(5) & 6/1.04\,(6) & 6/1.04\,(6) & 5/1.39\,(6) & 4/1.09 & 17 & 5/1.06\,(5) & 4/1.76\,(5) & 4/1.06\,(5) & 4/1.41\,(5) & 4/1.18\,(5) & 4/1.06\,(4) & 4/1.18\,(5) & 4/1.06\,(4)\\
 & Rotlet & -- & 23 & 4/1.17\,(5) & 6/1.04\,(6) & 6/1.04\,(6) & 5/1.74\,(6) & 4/1.17 & 17 & 5/1.06\,(5) & 4/1.76\,(5) & 4/1.06\,(5) & 4/1.41\,(6) & 4/1.41\,(5) & 4/1.18\,(5) & 4/1.18\,(5) & 4/1.06\,(4)\\
 & Stresslet & -- & 27 & 4/1.19\,(5) & 6/1.11\,(7) & 6/1.00\,(7) & 5/1.85\,(7) & 4/1.19 & 21 & 5/1.14\,(5) & 4/1.71\,(5) & 4/1.14\,(5) & 4/1.43\,(6) & 4/1.43\,(5) & 4/1.29\,(5) & 4/1.29\,(5) & 4/1.14\,(4)\\
 & Brinkmanlet & 2 & 25 & 4/1.20\,(5) & 6/1.08\,(7) & 6/1.00\,(7) & 5/1.80\,(7) & 4/1.20 & 19 & 5/1.05\,(5) & 4/1.68\,(5) & 4/1.05\,(5) & 4/1.32\,(6) & 4/1.26\,(5) & 4/1.26\,(5) & 4/1.26\,(5) & 4/1.05\,(4)\\
 &  & 10 & 27 & 4/1.19\,(5) & 6/1.11\,(7) & 6/1.00\,(7) & 6/1.00\,(7) & 4/1.19 & 21 & 5/1.19\,(6) & 4/1.71\,(6) & 4/1.14\,(6) & 4/1.43\,(5) & 4/1.43\,(5) & 4/1.19\,(5) & 4/1.29\,(5) & 4/1.14\,(4)\\
\midrule
$10^{-6}$ & Laplace & -- & 41 & 5/1.83\,(8) & 10/1.10\,(10) & 10/1.10\,(10) & 10/1.10\,(10) & 6/1.46 & 25 & 9/1.00\,(9) & 7/1.80\,(9) & 6/1.60\,(9) & 6/1.60\,(11) & 6/1.80\,(9) & 6/1.44\,(8) & 5/1.80\,(8) & 5/1.60\,(7)\\
 & Yukawa & 2 & 43 & 6/1.49\,(9) & 10/1.16\,(11) & 10/1.12\,(11) & 10/1.05\,(11) & 6/1.49 & 27 & 9/1.00\,(9) & 7/1.78\,(9) & 6/1.67\,(9) & 6/1.78\,(12) & 6/2.00\,(9) & 6/1.48\,(8) & 5/2.00\,(8) & 5/1.67\,(7)\\
 &  & 10 & 45 & 6/1.78\,(11) & 10/1.42\,(13) & 10/1.33\,(13) & 10/1.33\,(13) & 6/1.78 & 29 & 9/1.38\,(10) & 7/1.86\,(10) & 6/1.86\,(10) & 7/1.66\,(14) & 7/1.55\,(10) & 6/1.86\,(8) & 6/1.55\,(8) & 5/1.86\,(8)\\
 & Stokeslet & -- & 45 & 5/2.00\,(10) & 10/1.20\,(12) & 10/1.20\,(12) & 10/1.07\,(12) & 6/1.60 & 29 & 9/1.03\,(9) & 7/1.72\,(9) & 6/1.66\,(9) & 6/1.86\,(12) & 6/1.86\,(9) & 6/1.55\,(8) & 6/1.38\,(8) & 5/1.66\,(7)\\
 & Rotlet & -- & 45 & 6/1.60\,(10) & 10/1.33\,(12) & 10/1.20\,(12) & 10/1.11\,(12) & 6/1.60 & 29 & 9/1.03\,(9) & 7/1.86\,(9) & 6/1.66\,(9) & 6/1.86\,(11) & 7/1.38\,(9) & 6/1.55\,(8) & 6/1.38\,(8) & 5/1.66\,(7)\\
 & Stresslet & -- & 49 & 6/1.84\,(10) & 10/1.47\,(13) & 10/1.47\,(13) & 10/1.22\,(13) & 6/1.84 & 35 & 9/1.29\,(10) & 7/1.83\,(10) & 6/1.83\,(10) & 7/1.71\,(13) & 7/1.43\,(9) & 6/1.71\,(8) & 6/1.43\,(8) & 5/1.83\,(7)\\
 & Brinkmanlet & 2 & 47 & 6/1.60\,(10) & 10/1.28\,(12) & 10/1.28\,(12) & 10/1.15\,(12) & 6/1.60 & 31 & 9/1.16\,(10) & 7/1.94\,(10) & 6/1.74\,(10) & 6/1.94\,(12) & 7/1.45\,(9) & 6/1.61\,(8) & 6/1.45\,(8) & 5/1.74\,(7)\\
 &  & 10 & 47 & 6/1.91\,(11) & 10/1.53\,(13) & 10/1.36\,(13) & 10/1.28\,(13) & 6/1.91 & 33 & 9/1.36\,(10) & 7/1.82\,(10) & 6/1.82\,(10) & 7/1.64\,(11) & 7/1.45\,(9) & 6/1.82\,(8) & 6/1.45\,(7) & 5/1.82\,(7)\\
\midrule
$10^{-9}$ & Laplace & -- & 61 & 8/1.77\,(13) & 15/1.18\,(16) & 14/1.33\,(16) & 14/1.23\,(16) & 8/1.77 & 35 & 13/1.03\,(13) & 10/1.83\,(13) & 9/1.43\,(13) & 9/1.71\,(19) & 9/1.71\,(13) & 8/1.71\,(11) & 8/1.54\,(11) & 7/1.71\,(10)\\
 & Yukawa & 2 & 63 & 8/1.90\,(14) & 15/1.14\,(17) & 14/1.52\,(17) & 14/1.43\,(17) & 8/1.90 & 37 & 13/1.08\,(13) & 10/1.95\,(13) & 9/1.46\,(13) & 9/1.95\,(17) & 9/1.95\,(13) & 8/1.95\,(11) & 8/1.62\,(10) & 7/1.73\,(10)\\
 &  & 10 & 67 & 9/1.61\,(14) & 15/1.34\,(17) & 14/1.87\,(17) & 14/1.61\,(17) & 8/2.01 & 41 & 13/1.32\,(14) & 10/1.83\,(14) & 9/1.56\,(14) & 10/1.76\,(17) & 9/1.95\,(13) & 9/1.46\,(11) & 8/1.56\,(10) & 7/1.95\,(10)\\
 & Stokeslet & -- & 67 & 8/1.79\,(13) & 15/1.19\,(16) & 14/1.61\,(16) & 14/1.34\,(16) & 8/1.79 & 41 & 13/1.10\,(13) & 10/1.83\,(13) & 9/1.46\,(13) & 9/1.83\,(17) & 9/1.76\,(12) & 8/1.83\,(10) & 8/1.56\,(10) & 7/1.76\,(10)\\
 & Rotlet & -- & 67 & 8/1.87\,(13) & 15/1.19\,(17) & 14/1.79\,(17) & 14/1.43\,(17) & 8/1.87 & 39 & 13/1.15\,(14) & 10/1.85\,(14) & 9/1.54\,(14) & 10/1.85\,(23) & 9/1.92\,(14) & 9/1.54\,(12) & 8/1.64\,(12) & 7/1.85\,(11)\\
 & Stresslet & -- & 71 & 9/1.69\,(16) & 15/1.35\,(19) & 15/1.27\,(19) & 14/1.69\,(19) & 8/2.11 & 45 & 13/1.33\,(14) & 10/1.80\,(14) & 9/1.60\,(14) & 10/1.80\,(26) & 9/2.00\,(14) & 9/1.60\,(13) & 8/1.67\,(12) & 7/2.00\,(12)\\
 & Brinkmanlet & 2 & 67 & 9/1.61\,(14) & 15/1.34\,(17) & 14/1.79\,(17) & 14/1.49\,(17) & 8/2.01 & 41 & 13/1.10\,(13) & 10/1.83\,(13) & 9/1.56\,(13) & 10/1.76\,(18) & 9/1.95\,(13) & 9/1.46\,(11) & 8/1.76\,(11) & 7/1.95\,(10)\\
 &  & 10 & 69 & 9/1.74\,(15) & 15/1.39\,(19) & 15/1.30\,(19) & 14/1.74\,(19) & 8/2.17 & 43 & 13/1.49\,(14) & 10/1.86\,(14) & 9/1.67\,(14) & 10/1.86\,(21) & 10/1.67\,(14) & 9/1.67\,(12) & 8/1.67\,(11) & 8/1.49\,(11)\\
\midrule
$10^{-12}$ & Laplace & -- & 83 & 10/1.93\,(16) & 19/1.30\,(21) & 19/1.30\,(21) & 18/1.45\,(21) & 8/3.08 & 47 & 17/1.02\,(17) & 13/1.91\,(17) & 11/1.91\,(17) & 12/1.91\,(27) & 12/1.70\,(17) & 11/1.53\,(14) & 10/1.60\,(14) & 9/1.70\,(13)\\
 & Yukawa & 2 & 85 & 11/1.69\,(17) & 19/1.27\,(22) & 19/1.27\,(22) & 18/1.69\,(22) & 8/3.39 & 47 & 17/1.02\,(17) & 13/1.91\,(17) & 11/1.91\,(17) & 12/1.91\,(32) & 12/1.91\,(17) & 11/1.70\,(15) & 10/1.70\,(15) & 9/1.91\,(14)\\
 &  & 10 & 87 & 11/1.86\,(20) & 19/1.44\,(24) & 19/1.44\,(24) & 19/1.38\,(24) & $>$4 & 51 & 17/1.41\,(18) & 13/1.88\,(18) & 11/1.96\,(18) & 13/1.88\,(27) & 12/1.88\,(17) & 11/1.76\,(15) & 10/1.76\,(14) & 9/1.96\,(14)\\
 & Stokeslet & -- & 89 & 11/1.80\,(20) & 19/1.44\,(24) & 19/1.35\,(24) & 18/1.69\,(24) & 8/3.60 & 51 & 17/1.06\,(17) & 13/1.88\,(17) & 11/1.96\,(17) & 12/1.96\,(28) & 12/1.76\,(17) & 11/1.76\,(15) & 10/1.76\,(14) & 9/1.88\,(14)\\
 & Rotlet & -- & 87 & 11/1.84\,(20) & 19/1.44\,(24) & 19/1.44\,(24) & 19/1.38\,(24) & 8/3.72 & 51 & 17/1.06\,(17) & 13/1.88\,(17) & 11/1.96\,(17) & 12/1.96\,(26) & 12/1.88\,(17) & 11/1.76\,(14) & 10/1.76\,(14) & 9/1.88\,(13)\\
 & Stresslet & -- & 93 & 12/1.72\,(21) & 19/1.55\,(25) & 19/1.55\,(25) & 19/1.45\,(25) & $>$4 & 57 & 17/1.32\,(18) & 13/1.89\,(18) & 12/1.58\,(18) & 13/1.89\,(29) & 12/1.89\,(18) & 11/1.89\,(15) & 10/1.89\,(15) & 10/1.68\,(14)\\
 & Brinkmanlet & 2 & 89 & 12/1.62\,(21) & 19/1.44\,(25) & 19/1.44\,(25) & 19/1.35\,(25) & $>$4 & 53 & 17/1.13\,(18) & 13/1.89\,(18) & 12/1.42\,(18) & 13/1.81\,(31) & 12/1.81\,(18) & 11/1.70\,(15) & 10/1.70\,(15) & 10/1.53\,(14)\\
 &  & 10 & 91 & 11/1.98\,(20) & 19/1.58\,(24) & 19/1.58\,(24) & 19/1.48\,(24) & $>$4 & 55 & 17/1.45\,(18) & 13/1.96\,(18) & 12/1.45\,(18) & 13/1.96\,(26) & 12/1.96\,(17) & 11/1.96\,(15) & 10/1.82\,(14) & 10/1.64\,(14)\\
}
\newcommand{\ConfigRowsFree}{%
$10^{-3}$ & Laplace & -- & 21 & 4/1.14\,(4) & 6/1.00\,(6) & 6/1.00\,(6) & 6/1.00\,(6) & 4/1.14 & 15 & 6/1.00\,(6) & 5/1.33\,(6) & 4/1.07\,(6) & 4/1.20\,(5) & 4/1.33\,(5) & 4/1.07\,(5) & 4/1.07\,(5) & 4/1.00\,(4)\\
 & Yukawa & 2 & 23 & 4/1.04\,(4) & 6/1.00\,(6) & 6/1.00\,(6) & 5/1.74\,(6) & 4/1.04 & 15 & 5/1.07\,(6) & 4/1.67\,(6) & 4/1.07\,(6) & 4/1.33\,(6) & 4/1.33\,(5) & 4/1.20\,(5) & 4/1.20\,(5) & 4/1.00\,(4)\\
 &  & 10 & 25 & 4/1.28\,(5) & 6/1.08\,(7) & 6/1.00\,(7) & 6/1.00\,(7) & 4/1.28 & 19 & 5/1.26\,(6) & 4/1.89\,(6) & 4/1.26\,(6) & 4/1.42\,(6) & 4/1.42\,(5) & 4/1.26\,(5) & 4/1.26\,(5) & 4/1.00\,(4)\\
 & Stokeslet & -- & 23 & 4/1.39\,(6) & 6/1.30\,(7) & 6/1.30\,(7) & 6/1.17\,(7) & 4/1.39 & 17 & 6/1.18\,(6) & 5/1.41\,(6) & 4/1.41\,(6) & 4/1.59\,(7) & 4/1.47\,(6) & 4/1.41\,(5) & 4/1.41\,(5) & 4/1.18\,(5)\\
 & Rotlet & -- & 23 & 4/1.30\,(6) & 6/1.30\,(7) & 6/1.17\,(7) & 6/1.04\,(7) & 4/1.30 & 17 & 6/1.00\,(6) & 5/1.41\,(6) & 4/1.41\,(6) & 4/1.59\,(6) & 4/1.47\,(5) & 4/1.41\,(5) & 4/1.41\,(5) & 4/1.18\,(5)\\
 & Stresslet & -- & 27 & 4/1.48\,(7) & 6/1.48\,(8) & 6/1.48\,(8) & 6/1.19\,(8) & 4/1.48 & 21 & 6/1.14\,(6) & 5/1.43\,(6) & 4/1.71\,(6) & 4/1.90\,(7) & 4/1.71\,(6) & 4/1.71\,(5) & 4/1.71\,(5) & 4/1.29\,(5)\\
 & Brinkmanlet & 2 & 25 & 4/1.20\,(5) & 6/1.08\,(7) & 6/1.00\,(7) & 5/1.80\,(7) & 4/1.20 & 19 & 5/1.05\,(5) & 4/1.68\,(5) & 4/1.05\,(5) & 4/1.32\,(6) & 4/1.26\,(5) & 4/1.26\,(5) & 4/1.26\,(5) & 4/1.00\,(4)\\
 &  & 10 & 27 & 4/1.19\,(5) & 6/1.11\,(7) & 6/1.00\,(7) & 6/1.00\,(7) & 4/1.19 & 21 & 5/1.19\,(6) & 4/1.71\,(6) & 4/1.14\,(6) & 4/1.43\,(5) & 4/1.43\,(5) & 4/1.19\,(5) & 4/1.29\,(5) & 4/1.00\,(4)\\
\midrule
$10^{-6}$ & Laplace & -- & 41 & 6/1.46\,(8) & 11/1.10\,(11) & 10/1.32\,(11) & 10/1.17\,(11) & 6/1.46 & 25 & 10/1.00\,(10) & 8/1.44\,(10) & 6/2.00\,(10) & 6/1.80\,(13) & 6/2.00\,(9) & 6/1.60\,(8) & 5/1.92\,(8) & 5/1.80\,(7)\\
 & Yukawa & 2 & 43 & 7/1.26\,(9) & 10/1.16\,(11) & 10/1.12\,(11) & 10/1.05\,(11) & 6/1.49 & 27 & 9/1.00\,(9) & 7/1.78\,(9) & 6/1.67\,(9) & 6/1.78\,(12) & 6/2.00\,(9) & 6/1.48\,(8) & 5/2.00\,(8) & 5/1.67\,(7)\\
 &  & 10 & 45 & 7/1.42\,(11) & 10/1.42\,(13) & 10/1.33\,(13) & 10/1.33\,(13) & 8/1.20 & 29 & 9/1.38\,(10) & 7/1.86\,(10) & 6/1.86\,(10) & 7/1.66\,(14) & 7/1.55\,(10) & 6/1.86\,(8) & 6/1.55\,(8) & 5/1.86\,(8)\\
 & Stokeslet & -- & 45 & 7/1.42\,(12) & 11/1.20\,(14) & 11/1.20\,(14) & 10/1.42\,(14) & 8/1.33 & 29 & 10/1.10\,(10) & 8/1.55\,(10) & 7/1.38\,(10) & 7/1.72\,(14) & 7/1.55\,(10) & 6/1.86\,(9) & 6/1.55\,(8) & 6/1.38\,(8)\\
 & Rotlet & -- & 45 & 7/1.42\,(11) & 10/1.78\,(13) & 10/1.67\,(13) & 10/1.33\,(13) & 8/1.20 & 29 & 10/1.00\,(10) & 8/1.55\,(10) & 7/1.24\,(10) & 7/1.66\,(13) & 7/1.55\,(10) & 6/1.86\,(8) & 6/1.55\,(8) & 5/1.86\,(8)\\
 & Stresslet & -- & 49 & 7/1.63\,(12) & 11/1.47\,(14) & 11/1.31\,(14) & 10/1.84\,(14) & 8/1.47 & 35 & 10/1.14\,(10) & 8/1.54\,(10) & 7/1.37\,(10) & 7/1.83\,(14) & 7/1.71\,(10) & 7/1.37\,(9) & 6/1.54\,(8) & 6/1.43\,(8)\\
 & Brinkmanlet & 2 & 47 & 7/1.28\,(10) & 10/1.28\,(12) & 10/1.28\,(12) & 10/1.15\,(12) & 6/1.60 & 31 & 9/1.16\,(10) & 7/1.94\,(10) & 6/1.74\,(10) & 6/1.94\,(12) & 7/1.45\,(9) & 6/1.61\,(8) & 6/1.45\,(8) & 5/1.74\,(7)\\
 &  & 10 & 47 & 7/1.53\,(11) & 10/1.53\,(13) & 10/1.36\,(13) & 10/1.28\,(13) & 8/1.28 & 33 & 9/1.36\,(10) & 7/1.82\,(10) & 6/1.82\,(10) & 7/1.64\,(11) & 7/1.45\,(9) & 6/1.82\,(8) & 6/1.45\,(7) & 5/1.82\,(7)\\
\midrule
$10^{-9}$ & Laplace & -- & 61 & 9/1.57\,(14) & 15/1.18\,(17) & 15/1.18\,(17) & 14/1.48\,(17) & 8/1.77 & 35 & 14/1.00\,(14) & 11/1.54\,(14) & 9/1.54\,(14) & 10/1.71\,(21) & 9/1.83\,(13) & 9/1.37\,(11) & 8/1.54\,(11) & 7/1.83\,(11)\\
 & Yukawa & 2 & 63 & 9/1.52\,(14) & 15/1.14\,(17) & 14/1.52\,(17) & 14/1.43\,(17) & 8/1.90 & 37 & 13/1.00\,(13) & 10/1.95\,(13) & 9/1.46\,(13) & 9/1.95\,(17) & 9/1.95\,(13) & 8/1.95\,(11) & 8/1.62\,(10) & 7/1.73\,(10)\\
 &  & 10 & 67 & 9/1.61\,(15) & 15/1.34\,(17) & 15/1.19\,(17) & 14/1.61\,(17) & 8/2.01 & 41 & 13/1.32\,(14) & 10/1.83\,(14) & 9/1.56\,(14) & 10/1.76\,(17) & 9/1.95\,(13) & 9/1.46\,(11) & 8/1.56\,(10) & 8/1.46\,(10)\\
 & Stokeslet & -- & 67 & 10/1.43\,(14) & 16/1.19\,(18) & 15/1.43\,(18) & 15/1.34\,(18) & 8/2.01 & 41 & 14/1.17\,(14) & 11/1.76\,(14) & 9/1.76\,(14) & 10/1.76\,(18) & 9/1.98\,(13) & 9/1.56\,(11) & 8/1.76\,(11) & 8/1.46\,(10)\\
 & Rotlet & -- & 67 & 10/1.43\,(14) & 15/1.34\,(17) & 15/1.34\,(17) & 15/1.34\,(17) & 8/2.01 & 39 & 14/1.00\,(14) & 11/1.54\,(14) & 9/1.85\,(14) & 10/1.85\,(25) & 10/1.64\,(14) & 9/1.64\,(12) & 8/1.64\,(12) & 8/1.54\,(12)\\
 & Stresslet & -- & 71 & 11/1.41\,(18) & 15/1.69\,(21) & 15/1.69\,(21) & 15/1.52\,(21) & 8/2.54 & 45 & 14/1.11\,(14) & 11/1.60\,(14) & 9/2.00\,(14) & 10/2.00\,(30) & 10/1.78\,(15) & 9/1.78\,(13) & 8/1.78\,(13) & 8/1.67\,(13)\\
 & Brinkmanlet & 2 & 67 & 9/1.61\,(14) & 15/1.34\,(17) & 15/1.19\,(17) & 14/1.49\,(17) & 8/2.01 & 41 & 13/1.10\,(13) & 10/1.83\,(13) & 9/1.56\,(13) & 10/1.76\,(18) & 9/1.95\,(13) & 9/1.46\,(11) & 8/1.76\,(11) & 8/1.46\,(10)\\
 &  & 10 & 69 & 10/1.57\,(15) & 15/1.39\,(19) & 15/1.30\,(19) & 15/1.30\,(19) & 8/2.17 & 43 & 13/1.49\,(14) & 10/1.86\,(14) & 9/1.67\,(14) & 10/1.86\,(21) & 10/1.67\,(14) & 9/1.67\,(12) & 8/1.67\,(11) & 8/1.49\,(11)\\
\midrule
$10^{-12}$ & Laplace & -- & 83 & 12/1.51\,(17) & 20/1.16\,(21) & 19/1.45\,(21) & 19/1.30\,(21) & 8/3.47 & 47 & 18/1.00\,(18) & 13/1.91\,(18) & 12/1.53\,(18) & 12/1.91\,(28) & 12/1.91\,(17) & 11/1.60\,(15) & 10/1.70\,(14) & 9/1.91\,(14)\\
 & Yukawa & 2 & 85 & 12/1.47\,(17) & 19/1.27\,(22) & 19/1.27\,(22) & 19/1.27\,(22) & 8/3.39 & 47 & 17/1.00\,(17) & 13/1.91\,(17) & 11/1.91\,(17) & 12/1.91\,(32) & 12/1.91\,(17) & 11/1.70\,(15) & 10/1.70\,(15) & 9/1.91\,(14)\\
 &  & 10 & 87 & 12/1.66\,(20) & 19/1.44\,(24) & 19/1.44\,(24) & 20/1.15\,(24) & $>$4 & 51 & 17/1.41\,(18) & 13/1.88\,(18) & 11/1.96\,(18) & 13/1.88\,(27) & 12/1.88\,(17) & 11/1.76\,(15) & 10/1.76\,(14) & 9/1.96\,(14)\\
 & Stokeslet & -- & 89 & 13/1.52\,(22) & 20/1.35\,(26) & 21/1.12\,(26) & 20/1.21\,(26) & $>$4 & 51 & 18/1.18\,(18) & 14/1.76\,(18) & 12/1.57\,(18) & 13/1.88\,(31) & 12/1.96\,(17) & 11/1.88\,(15) & 10/1.88\,(15) & 10/1.76\,(14)\\
 & Rotlet & -- & 87 & 13/1.55\,(21) & 20/1.38\,(25) & 19/1.84\,(25) & 19/1.55\,(25) & $>$4 & 51 & 18/1.00\,(18) & 13/1.96\,(18) & 12/1.57\,(18) & 13/1.88\,(27) & 12/1.96\,(17) & 11/1.88\,(15) & 10/1.76\,(14) & 10/1.59\,(14)\\
 & Stresslet & -- & 93 & 13/1.61\,(23) & 20/1.55\,(27) & 20/1.45\,(27) & 20/1.45\,(27) & $>$4 & 57 & 18/1.12\,(18) & 14/1.68\,(18) & 12/1.68\,(18) & 14/1.89\,(31) & 13/1.75\,(18) & 12/1.58\,(16) & 10/1.89\,(15) & 10/1.89\,(15)\\
 & Brinkmanlet & 2 & 89 & 12/1.62\,(21) & 19/1.44\,(25) & 19/1.44\,(25) & 20/1.21\,(25) & $>$4 & 53 & 17/1.13\,(18) & 13/1.89\,(18) & 12/1.42\,(18) & 13/1.81\,(31) & 12/1.81\,(18) & 11/1.70\,(15) & 10/1.70\,(15) & 10/1.53\,(14)\\
 &  & 10 & 91 & 13/1.58\,(20) & 19/1.58\,(24) & 19/1.58\,(24) & 20/1.19\,(24) & $>$4 & 55 & 17/1.45\,(18) & 13/1.96\,(18) & 12/1.45\,(18) & 13/1.96\,(26) & 12/1.96\,(17) & 11/1.96\,(15) & 10/1.82\,(14) & 10/1.64\,(14)\\
}

%% file: time_rows.tex
\newcommand{\TimeRowsPeriodic}{%
$10^{-3}$ & Laplace & -- & 4.27 (4.27) & 9.19 (9.01) & 9.19 (9.01) & 5.78 (9.01) & 4.34 & 5.63 (5.63) & 4.17 (5.63) & 4.25 (5.63) & 4.29 (5.63) & 4.29 (5.63) & 4.25 (4.25) & 4.25 (4.25) & 4.25 (4.25)\\
 & Yukawa & 2 & 4.25 (4.25) & 9.33 (9.29) & 9.33 (9.29) & 5.90 (9.29) & 4.25 & 5.69 (9.10) & 4.23 (9.10) & 4.29 (9.10) & 4.28 (9.10) & 4.28 (5.63) & 4.16 (5.63) & 4.16 (5.63) & 4.25 (4.25)\\
 &  & 10 & 4.50 (5.57) & 9.28 (13.0) & 9.18 (13.0) & 9.18 (13.0) & 4.50 & 5.71 (9.27) & 4.47 (9.27) & 4.26 (9.27) & 4.25 (9.27) & 4.25 (5.56) & 4.26 (5.56) & 4.26 (5.56) & 4.32 (4.32)\\
 & Stokeslet & -- & 7.61 (12.4) & 19.1 (19.1) & 19.1 (19.1) & 15.8 (19.1) & 7.61 & 12.6 (12.6) & 7.54 (12.6) & 7.77 (12.6) & 7.59 (12.6) & 7.63 (12.6) & 7.77 (7.77) & 7.63 (12.6) & 7.77 (7.77)\\
 & Rotlet & -- & 7.64 (12.3) & 19.1 (19.1) & 19.1 (19.1) & 12.3 (19.1) & 7.64 & 12.2 (12.2) & 7.46 (12.2) & 7.61 (12.2) & 7.49 (19.5) & 7.49 (12.2) & 7.61 (12.2) & 7.61 (12.2) & 7.61 (7.61)\\
 & Stresslet & -- & 21.4 (25.7) & 38.3 (60.5) & 38.5 (60.5) & 28.0 (60.5) & 21.4 & 24.9 (24.9) & 13.6 (24.9) & 13.4 (24.9) & 13.6 (38.4) & 13.6 (24.9) & 13.6 (24.9) & 13.6 (24.9) & 13.4 (13.4)\\
 & Brinkmanlet & 2 & 7.71 (12.4) & 19.1 (28.4) & 18.9 (28.4) & 13.4 (28.4) & 7.71 & 12.4 (12.4) & 8.90 (12.4) & 7.66 (12.4) & 7.62 (19.3) & 7.64 (12.4) & 7.64 (12.4) & 7.64 (12.4) & 7.66 (7.66)\\
 &  & 10 & 8.96 (12.5) & 19.0 (28.4) & 19.1 (28.4) & 19.1 (28.4) & 8.96 & 12.4 (19.0) & 7.68 (19.0) & 7.62 (19.0) & 7.66 (12.3) & 7.66 (12.3) & 7.59 (12.3) & 7.73 (12.3) & 7.62 (7.62)\\
\midrule
$10^{-6}$ & Laplace & -- & 7.55 (17.8) & 30.7 (30.7) & 30.7 (30.7) & 30.7 (30.7) & 9.65 & 19.0 (19.0) & 13.4 (19.0) & 9.41 (19.0) & 9.41 (40.3) & 9.64 (19.0) & 9.37 (17.4) & 6.33 (17.4) & 6.10 (13.0)\\
 & Yukawa & 2 & 9.75 (19.5) & 30.4 (41.6) & 30.3 (41.6) & 30.9 (41.6) & 9.75 & 19.1 (19.1) & 13.3 (19.1) & 9.62 (19.1) & 9.36 (44.9) & 9.59 (19.1) & 9.32 (17.4) & 6.50 (17.4) & 6.26 (13.0)\\
 &  & 10 & 10.3 (41.7) & 36.9 (56.0) & 29.9 (56.0) & 29.9 (56.0) & 10.3 & 19.0 (31.3) & 13.3 (31.3) & 9.55 (31.3) & 13.0 (71.4) & 13.1 (31.3) & 9.55 (17.3) & 9.61 (17.3) & 6.46 (17.3)\\
 & Stokeslet & -- & 24.3 (94.3) & 76.1 (175) & 76.1 (175) & 77.6 (175) & 21.6 & 51.9 (51.9) & 28.9 (51.9) & 19.3 (51.9) & 19.8 (138) & 19.8 (51.9) & 19.9 (39.3) & 18.8 (39.3) & 13.0 (28.3)\\
 & Rotlet & -- & 21.4 (94.4) & 85.1 (174) & 76.2 (174) & 76.3 (174) & 21.4 & 51.6 (51.6) & 29.2 (51.6) & 19.1 (51.6) & 19.7 (106) & 28.1 (51.6) & 19.9 (39.0) & 18.8 (39.0) & 12.9 (28.0)\\
 & Stresslet & -- & 90.1 (219) & 238 (496) & 238 (496) & 246 (496) & 90.1 & 163 (204) & 101 (204) & 72.9 (204) & 75.2 (490) & 68.8 (132) & 45.8 (86.1) & 40.9 (86.1) & 48.8 (63.9)\\
 & Brinkmanlet & 2 & 23.4 (77.5) & 85.8 (139) & 85.8 (139) & 76.6 (139) & 23.4 & 51.1 (81.8) & 29.8 (81.8) & 19.7 (81.8) & 19.5 (180) & 30.0 (67.3) & 19.4 (41.3) & 20.0 (41.3) & 13.4 (36.9)\\
 &  & 10 & 35.8 (112) & 87.4 (205) & 109 (205) & 85.8 (205) & 35.8 & 61.8 (75.7) & 29.6 (75.7) & 19.7 (75.7) & 29.4 (106) & 28.8 (51.1) & 19.7 (38.8) & 19.2 (28.3) & 13.3 (28.3)\\
\midrule
$10^{-9}$ & Laplace & -- & 21.8 (58.5) & 87.7 (113) & 77.9 (113) & 74.7 (113) & 21.8 & 55.2 (55.2) & 36.8 (55.2) & 19.5 (55.2) & 19.5 (195) & 19.5 (55.2) & 17.5 (41.5) & 17.7 (41.5) & 13.2 (31.5)\\
 & Yukawa & 2 & 23.0 (73.9) & 87.7 (138) & 78.9 (138) & 77.3 (138) & 23.0 & 54.5 (54.5) & 30.3 (54.5) & 19.8 (54.5) & 20.4 (127) & 20.4 (54.5) & 18.0 (40.3) & 17.6 (30.7) & 13.9 (30.7)\\
 &  & 10 & 25.4 (74.1) & 91.3 (136) & 90.0 (136) & 82.2 (136) & 28.2 & 56.3 (71.2) & 30.7 (71.2) & 20.4 (71.2) & 30.2 (133) & 20.6 (55.9) & 19.8 (41.6) & 18.5 (30.7) & 14.0 (30.7)\\
 & Stokeslet & -- & 74.1 (224) & 370 (446) & 305 (446) & 300 (446) & 74.1 & 215 (210) & 92.6 (210) & 58.4 (210) & 63.8 (533) & 62.0 (173) & 44.6 (93.8) & 57.2 (93.8) & 31.9 (93.8)\\
 & Rotlet & -- & 87.4 (223) & 367 (542) & 320 (542) & 305 (542) & 87.4 & 214 (242) & 86.1 (242) & 57.6 (242) & 86.1 (1257) & 64.5 (242) & 57.6 (133) & 56.9 (133) & 31.6 (107)\\
 & Stresslet & -- & 222 (1010) & 816 (1678) & 807 (1678) & 735 (1678) & 218 & 511 (662) & 260 (662) & 166 (662) & 260 (3868) & 191 (662) & 166 (505) & 114 (428) & 116 (428)\\
 & Brinkmanlet & 2 & 88.6 (286) & 372 (544) & 322 (544) & 301 (544) & 93.8 & 215 (215) & 92.6 (215) & 71.5 (215) & 86.4 (626) & 70.1 (215) & 58.4 (135) & 42.4 (135) & 35.7 (93.8)\\
 &  & 10 & 95.6 (365) & 374 (763) & 370 (763) & 319 (763) & 99.5 & 222 (280) & 92.8 (280) & 61.7 (280) & 92.8 (982) & 86.3 (280) & 61.7 (174) & 42.4 (137) & 57.9 (137)\\
\midrule
$10^{-12}$ & Laplace & -- & 50.2 (116) & 226 (322) & 226 (322) & 192 (322) & 83.3 & 131 (131) & 61.3 (131) & 45.8 (131) & 51.0 (677) & 49.5 (131) & 41.7 (73.1) & 30.6 (73.1) & 20.9 (57.5)\\
 & Yukawa & 2 & 58.3 (141) & 228 (383) & 228 (383) & 205 (383) & 95.4 & 131 (131) & 61.3 (131) & 45.8 (131) & 51.0 (1087) & 51.0 (131) & 42.8 (87.0) & 30.8 (87.0) & 22.3 (73.1)\\
 &  & 10 & 70.3 (270) & 247 (505) & 247 (505) & 244 (505) & -- & 136 (158) & 62.8 (158) & 46.1 (158) & 62.8 (679) & 52.0 (131) & 45.8 (85.5) & 32.6 (72.1) & 23.3 (72.1)\\
 & Stokeslet & -- & 222 (867) & 820 (1446) & 815 (1446) & 701 (1446) & 419 & 535 (535) & 234 (535) & 154 (535) & 186 (2175) & 194 (535) & 151 (358) & 119 (256) & 83.1 (256)\\
 & Rotlet & -- & 222 (871) & 819 (1450) & 819 (1450) & 816 (1450) & 496 & 533 (533) & 234 (533) & 154 (533) & 186 (1774) & 197 (533) & 150 (256) & 118 (256) & 83.1 (197)\\
 & Stresslet & -- & 605 (2278) & 1889 (3617) & 1889 (3617) & 1880 (3617) & -- & 1209 (1410) & 585 (1410) & 449 (1410) & 585 (5244) & 463 (1410) & 376 (777) & 277 (777) & 284 (673)\\
 & Brinkmanlet & 2 & 234 (1009) & 820 (1618) & 820 (1618) & 815 (1618) & -- & 536 (631) & 241 (631) & 172 (631) & 237 (2858) & 199 (631) & 152 (356) & 119 (356) & 101 (255)\\
 &  & 10 & 241 (875) & 827 (1456) & 827 (1456) & 848 (1456) & -- & 545 (633) & 247 (633) & 178 (633) & 247 (1783) & 198 (537) & 153 (359) & 105 (284) & 119 (284)\\
}
\newcommand{\TimeRowsFree}{%
$10^{-3}$ & Laplace & -- & 4.55 (4.55) & 9.23 (9.23) & 9.23 (9.23) & 9.23 (9.23) & 4.55 & 9.09 (9.09) & 5.77 (9.09) & 4.23 (9.09) & 4.34 (5.75) & 4.28 (5.75) & 4.23 (5.75) & 4.23 (5.75) & 4.27 (4.27)\\
 & Yukawa & 2 & 4.63 (4.63) & 9.58 (9.58) & 9.58 (9.58) & 7.41 (9.58) & 4.63 & 5.75 (9.09) & 4.42 (9.09) & 4.23 (9.09) & 4.28 (9.09) & 4.28 (5.75) & 4.34 (5.75) & 4.34 (5.75) & 4.27 (4.27)\\
 &  & 10 & 5.29 (6.23) & 10.1 (13.3) & 9.77 (13.3) & 9.77 (13.3) & 5.29 & 6.05 (9.22) & 5.29 (9.22) & 4.61 (9.22) & 4.73 (9.22) & 4.73 (5.82) & 4.61 (5.75) & 4.61 (5.75) & 4.37 (4.34)\\
 & Stokeslet & -- & 10.1 (19.3) & 21.1 (29.3) & 21.1 (29.3) & 20.8 (29.3) & 10.1 & 18.2 (18.2) & 13.0 (18.2) & 8.58 (18.2) & 8.75 (26.9) & 8.42 (18.2) & 8.58 (12.5) & 8.58 (12.5) & 7.74 (12.5)\\
 & Rotlet & -- & 9.43 (19.8) & 21.4 (28.2) & 20.8 (28.2) & 19.9 (28.2) & 9.43 & 18.3 (18.3) & 13.0 (18.3) & 8.33 (18.3) & 8.62 (18.3) & 8.21 (12.5) & 8.33 (12.5) & 8.33 (12.5) & 7.71 (12.5)\\
 & Stresslet & -- & 29.7 (67.4) & 58.9 (91.8) & 58.9 (91.8) & 46.9 (91.8) & 29.7 & 41.2 (38.1) & 32.8 (38.1) & 21.2 (38.1) & 24.9 (81.0) & 21.2 (41.2) & 21.2 (30.1) & 21.2 (30.1) & 17.7 (30.1)\\
 & Brinkmanlet & 2 & 9.92 (14.0) & 21.3 (35.6) & 20.1 (35.6) & 18.3 (35.6) & 9.92 & 12.4 (12.4) & 9.40 (12.4) & 7.88 (12.4) & 8.50 (18.4) & 8.56 (12.4) & 8.56 (12.4) & 8.56 (12.4) & 8.09 (7.88)\\
 &  & 10 & 11.0 (16.6) & 22.2 (30.5) & 21.8 (30.5) & 21.8 (30.5) & 11.0 & 13.4 (18.5) & 10.4 (18.5) & 8.82 (18.5) & 9.16 (13.5) & 9.16 (13.5) & 8.71 (12.6) & 8.96 (12.6) & 7.98 (7.98)\\
\midrule
$10^{-6}$ & Laplace & -- & 16.5 (20.8) & 44.8 (44.8) & 41.3 (44.8) & 33.7 (44.8) & 16.5 & 28.5 (28.5) & 18.9 (28.5) & 11.9 (28.5) & 10.7 (54.6) & 11.9 (19.5) & 10.7 (17.9) & 8.82 (17.9) & 7.72 (13.3)\\
 & Yukawa & 2 & 18.4 (23.2) & 33.7 (45.1) & 33.9 (45.1) & 34.0 (45.1) & 19.4 & 19.7 (19.7) & 15.9 (19.7) & 11.0 (19.7) & 12.2 (46.0) & 12.1 (19.7) & 11.1 (18.4) & 9.04 (18.4) & 7.85 (13.8)\\
 &  & 10 & 23.3 (45.9) & 38.9 (62.0) & 39.9 (62.0) & 39.9 (62.0) & 23.1 & 21.1 (29.2) & 16.0 (29.2) & 12.3 (29.2) & 16.0 (68.1) & 15.4 (29.2) & 12.3 (18.3) & 11.2 (18.2) & 9.21 (18.2)\\
 & Stokeslet & -- & 63.6 (151) & 166 (290) & 166 (290) & 116 (290) & 69.1 & 74.5 (70.6) & 46.0 (70.6) & 36.3 (70.6) & 39.0 (267) & 37.3 (70.6) & 28.7 (51.7) & 25.9 (41.3) & 25.7 (41.1)\\
 & Rotlet & -- & 63.8 (129) & 172 (236) & 127 (236) & 115 (236) & 64.4 & 71.5 (71.5) & 45.8 (71.5) & 36.3 (71.5) & 39.1 (210) & 37.1 (71.5) & 28.5 (40.8) & 25.7 (40.8) & 22.7 (40.8)\\
 & Stresslet & -- & 198 (485) & 404 (729) & 395 (729) & 370 (729) & 203 & 218 (219) & 169 (219) & 95.0 (219) & 122 (640) & 114 (219) & 95.0 (181) & 68.2 (113) & 68.3 (98.7)\\
 & Brinkmanlet & 2 & 61.5 (95.1) & 118 (174) & 118 (174) & 127 (174) & 57.9 & 68.4 (73.9) & 47.0 (73.9) & 29.8 (73.9) & 34.8 (148) & 38.1 (54.6) & 30.4 (43.1) & 26.7 (43.1) & 24.0 (33.3)\\
 &  & 10 & 70.3 (132) & 124 (237) & 117 (237) & 118 (237) & 71.2 & 64.8 (75.4) & 47.8 (75.4) & 36.4 (75.4) & 41.5 (108) & 42.2 (69.4) & 36.4 (43.2) & 32.4 (38.1) & 33.0 (38.1)\\
\midrule
$10^{-9}$ & Laplace & -- & 48.8 (91.1) & 117 (144) & 117 (144) & 110 (144) & 57.2 & 68.9 (68.9) & 46.6 (68.9) & 24.0 (68.9) & 36.2 (318) & 27.8 (56.3) & 23.4 (42.1) & 21.5 (42.1) & 19.8 (41.9)\\
 & Yukawa & 2 & 50.6 (92.9) & 120 (144) & 120 (144) & 112 (144) & 85.9 & 56.8 (56.8) & 37.9 (56.8) & 24.1 (56.8) & 29.2 (131) & 29.2 (58.1) & 26.7 (41.8) & 23.4 (31.6) & 21.1 (31.6)\\
 &  & 10 & 67.6 (107) & 127 (164) & 119 (164) & 130 (164) & 90.5 & 63.8 (73.2) & 39.1 (73.2) & 28.8 (73.2) & 39.2 (130) & 37.6 (61.0) & 29.5 (44.8) & 26.7 (33.8) & 24.4 (33.8)\\
 & Stokeslet & -- & 228 (403) & 546 (719) & 498 (719) & 468 (719) & 272 & 296 (249) & 148 (249) & 93.5 (249) & 118 (642) & 128 (234) & 88.6 (126) & 76.2 (126) & 64.2 (89.2)\\
 & Rotlet & -- & 231 (406) & 476 (654) & 476 (654) & 476 (654) & 271 & 234 (228) & 140 (228) & 90.8 (228) & 116 (1610) & 106 (228) & 84.7 (138) & 66.8 (135) & 61.5 (135)\\
 & Stresslet & -- & 632 (1581) & 1306 (2380) & 1306 (2380) & 1132 (2380) & 1151 & 729 (685) & 395 (685) & 294 (685) & 359 (5878) & 377 (814) & 288 (561) & 228 (561) & 174 (561)\\
 & Brinkmanlet & 2 & 206 (403) & 468 (648) & 458 (648) & 423 (648) & 272 & 234 (234) & 123 (234) & 88.6 (234) & 118 (642) & 122 (234) & 88.1 (126) & 76.2 (126) & 64.2 (89.2)\\
 &  & 10 & 248 (479) & 512 (862) & 482 (862) & 482 (862) & 332 & 234 (284) & 170 (284) & 96.5 (284) & 170 (1011) & 120 (289) & 96.5 (152) & 78.7 (129) & 72.2 (129)\\
\midrule
$10^{-12}$ & Laplace & -- & 146 (180) & 326 (370) & 334 (370) & 297 (370) & 439 & 172 (172) & 84.5 (172) & 60.7 (172) & 72.2 (772) & 72.2 (135) & 63.3 (87.6) & 50.3 (75.6) & 42.3 (74.4)\\
 & Yukawa & 2 & 150 (185) & 297 (436) & 297 (436) & 297 (436) & 447 & 135 (135) & 84.5 (135) & 67.9 (135) & 72.2 (1093) & 72.2 (135) & 64.4 (90.3) & 50.3 (90.3) & 42.3 (75.6)\\
 &  & 10 & 162 (326) & 335 (570) & 335 (570) & 343 (570) & -- & 154 (179) & 95.0 (179) & 78.8 (179) & 95.0 (692) & 84.4 (147) & 69.9 (95.5) & 53.6 (83.2) & 52.2 (83.2)\\
 & Stokeslet & -- & 548 (1345) & 1204 (2071) & 1220 (2071) & 1093 (2071) & -- & 629 (658) & 349 (658) & 232 (658) & 326 (2919) & 273 (588) & 226 (388) & 186 (388) & 166 (318)\\
 & Rotlet & -- & 538 (1215) & 1205 (1871) & 1228 (1871) & 1096 (1871) & -- & 662 (662) & 328 (662) & 235 (662) & 326 (1977) & 272 (578) & 228 (392) & 167 (318) & 183 (318)\\
 & Stresslet & -- & 1419 (3458) & 2821 (5020) & 2637 (5020) & 2637 (5020) & -- & 1480 (1409) & 870 (1409) & 646 (1409) & 935 (6097) & 776 (1409) & 585 (1024) & 477 (874) & 477 (874)\\
 & Brinkmanlet & 2 & 504 (1203) & 1086 (1869) & 1086 (1869) & 1093 (1869) & -- & 564 (679) & 333 (679) & 243 (679) & 332 (2949) & 273 (679) & 215 (399) & 170 (398) & 187 (324)\\
 &  & 10 & 577 (1118) & 1173 (1724) & 1173 (1724) & 1104 (1724) & -- & 626 (651) & 354 (651) & 240 (651) & 354 (1849) & 289 (570) & 272 (389) & 195 (296) & 174 (296)\\
}

%% file: summary_rows.tex
\newcommand{\TimeSummaryRows}{%
\multicolumn{10}{@{}l}{\emph{Gaussian mollifier}}\\
B & 1.63 & 2.34 & 2.78 & 2.41 & 1.78 & 1.12 & 1.11 & 1.15 & 1.011 & 1.004\\
G & 0.66 & 0.77 & 0.64 & 0.65 & 0.86 & 0.59 & 0.51 & 0.54 & 1.038 & 1.037\\
$G_{\mathrm{opt}}$ & 0.66 & 0.69 & 0.73 & 0.65 & 0.87 & 0.60 & 0.52 & 0.54 & 1.010 & 1.009\\
$G_{\mathrm{t}}$ & 0.98 & 0.75 & 0.77 & 0.71 & 0.90 & 0.61 & 0.56 & 0.58 & 1.004 & 1.008\\
\midrule
\multicolumn{10}{@{}l}{\emph{PSWF mollifier}}\\
$\psi_{1.1}$ & 1.00 & 1.11 & 1.06 & 1.08 & 1.00 & 1.00 & 1.00 & 1.02 & 1.010 & 1.011\\
$\psi_{\mathrm{aa}}$ & 1.75 & 1.91 & 2.32 & 2.35 & 1.49 & 1.55 & 1.68 & 1.88 & 1.000 & 1.006\\
$\psi_{\mathrm{opt}}$ & 1.74 & 2.75 & 3.54 & 3.45 & 2.11 & 2.19 & 2.59 & 2.76 & 1.011 & 1.012\\
B & 1.74 & 2.59 & 2.74 & 2.56 & 2.05 & 1.82 & 1.93 & 1.95 & 1.002 & 1.005\\
$B_2*\psi_{\mathrm{aa}}$ & 1.74 & 2.50 & 3.32 & 2.90 & 2.07 & 1.91 & 1.95 & 2.32 & 1.008 & 1.012\\
$B_2*\psi_{\mathrm{opt}}$ & 1.73 & 2.94 & 3.83 & 3.56 & 2.11 & 2.40 & 2.67 & 2.64 & 1.005 & 1.024\\
JLL & 1.74 & 3.13 & 4.05 & 4.69 & 2.08 & 2.75 & 3.14 & 3.38 & 1.017 & 1.005\\
$B_2*g$ & 1.74 & 4.09 & 5.41 & 6.25 & 2.14 & 3.12 & 3.67 & 3.63 & 1.027 & 1.021\\
}
\newcommand{\GainSummaryRows}{%
\multicolumn{10}{@{}l}{\emph{Gaussian mollifier}}\\
B & 1.32 & 3.22 & 3.12 & 3.80 & 1.46 & 1.93 & 1.85 & 2.13 & 1.09 & 1.22\\
G & 1.20 & 1.83 & 1.48 & 1.77 & 1.35 & 1.53 & 1.35 & 1.63 & 1.01 & 1.10\\
$G_{\mathrm{opt}}$ & 1.21 & 1.87 & 1.69 & 1.77 & 1.38 & 1.65 & 1.40 & 1.61 & 1.01 & 1.07\\
$G_{\mathrm{t}}$ & 1.56 & 1.94 & 1.78 & 1.90 & 1.41 & 1.76 & 1.45 & 1.69 & 1.01 & 1.08\\
\midrule
\multicolumn{10}{@{}l}{\emph{PSWF mollifier}}\\
$\psi_{1.1}$ & 1.00 & 1.11 & 1.06 & 1.08 & 1.00 & 1.00 & 1.00 & 1.02 & 1.00 & 1.02\\
$\psi_{\mathrm{aa}}$ & 1.75 & 1.91 & 2.32 & 2.35 & 1.49 & 1.55 & 1.68 & 1.88 & 1.02 & 1.19\\
$\psi_{\mathrm{opt}}$ & 1.74 & 2.75 & 3.54 & 3.45 & 2.11 & 2.19 & 2.59 & 2.76 & 1.01 & 1.15\\
$\psi_{\mathrm{opt}}$, $\sigma\approx1$ & 1.61 & 1.32 & 1.36 & 1.32 & 1.00 & 1.65 & 1.46 & 1.53 & 0.99 & 1.01\\
B & 2.15 & 5.44 & 9.18 & 11.25 & 2.13 & 4.68 & 5.70 & 8.08 & 1.02 & 1.32\\
$B_2*\psi_{\mathrm{aa}}$ & 1.61 & 1.98 & 2.95 & 2.71 & 1.47 & 1.77 & 2.01 & 1.92 & 1.01 & 1.20\\
$B_2*\psi_{\mathrm{opt}}$ & 1.48 & 1.92 & 2.31 & 2.05 & 1.43 & 1.57 & 1.57 & 1.57 & 1.02 & 1.15\\
JLL & 1.60 & 2.08 & 2.34 & 2.55 & 1.41 & 1.62 & 1.66 & 1.81 & 1.01 & 1.24\\
$B_2*g$ & 1.00 & 2.15 & 2.51 & 2.64 & 1.00 & 1.67 & 1.64 & 1.75 & 1.04 & 1.21\\
}

%% file: plateau_rows.tex
\newcommand{\PlateauRows}{%
Periodic & $6$ ($<1$) & $110$ ($36$) & $130$ ($28$) & $140$ ($100$)\\
Free space & $110$ ($64$) & $710$ ($71$) & $900$ ($400$) & $800$ ($100$)\\
}

%% file: validation_counts.tex
\newcommand{\ValidationPeriodicCount}{$1390$}
\newcommand{\ValidationFreeCount}{$297$}